\documentclass[11pt,letterpaper]{amsart}
\usepackage[margin=1in,headheight=14pt,headsep=18pt]{geometry}
\usepackage[T1]{fontenc}
\usepackage[utf8]{inputenc}
\usepackage{lmodern}
\usepackage[english]{babel}
\usepackage{mathtools,amssymb,amsthm,mathrsfs,esint}
\usepackage{needspace}
\usepackage[shortlabels]{enumitem}
\usepackage[nopatch=footnote]{microtype}
\usepackage[noadjust,nocompress]{cite}
\usepackage[hidelinks,pdfdisplaydoctitle]{hyperref}
\hypersetup{
  pdftitle={A New Approach to Catlin Multitype},
  pdfauthor={Ziming Shi}
}

\numberwithin{equation}{section}
\allowdisplaybreaks[1]
\makeatletter
\renewcommand{\@settitle}{%
  \begin{center}\Large\bfseries\@title\end{center}}
\renewcommand{\l@section}{\@tocline{1}{3.5pt}{1pc}{}{\bfseries}}
\renewcommand{\l@subsection}{\@tocline{2}{0pt}{3pc}{}{}}
\renewcommand{\@defaultbiblabelstyle}[1]{[#1]}
\makeatother

\AddToHook{cmd/bibitem/before}{\setlength{\itemsep}{3pt plus 0.5pt minus 0.5pt}}

\title{A new approach to Catlin multitype}

\author{Ziming Shi}
\thanks{Ziming Shi was supported by SUSTech research start-up grant Y01286157 and Y01286257.}

\address{Department of Mathematics,
Southern University of Science and Technology, Shenzhen, Guangdong, China}
\email{shizm@sustech.edu.cn}


\newcommand{\Span}{\operatorname{span}}

\newcommand{\loc}{\mathrm{loc}}

\newtheorem{thm}{Theorem}[section]
\newtheorem{cor}[thm]{Corollary}
\newtheorem{prop}[thm]{Proposition}
\newtheorem{lemma}[thm]{Lemma}

\theoremstyle{definition}
\newtheorem{defn}[thm]{Definition}
\newtheorem{exmp}[thm]{Example}
\newtheorem{ques}[thm]{Question}

\theoremstyle{remark}
\newtheorem{rem}[thm]{Remark}
\newtheorem*{clm}{Claim}
\newtheorem*{ack}{Acknowledgment}
\newtheorem*{aistatement}{Statement on the use of AI}

\renewcommand{\th}[1]{\begin{thm}\label{#1}}
	\renewcommand{\eth}{\end{thm}}
\newcommand{\co}[1]{\begin{cor}\label{#1}}
	\newcommand{\eco}{\end{cor}}
\newcommand{\pr}[1]{\begin{prop}\label{#1}}
	\newcommand{\epr}{\end{prop}}

\newcommand{\df}[1]{\begin{defn}\label{#1}}
	\newcommand{\edf}{\end{defn}}
\newcommand{\ex}[1]{\begin{exmp}\label{#1}}
	\newcommand{\eex}{\end{exmp}}
\newcommand{\qu}[1]{\begin{ques}\label{#1}}
	\newcommand{\equ}{\end{ques}}
\newcommand{\mk}{\begin{rem}}
	\newcommand{\emk}{\end{rem}}
\newcommand{\cl}{\begin{clm}}
	\newcommand{\ecl}{\end{clm}}
\newcommand{\ac}{\begin{ack}}
	\newcommand{\eac}{\end{ack}}

\newcommand{\ga}{\begin{gather}}
\newcommand{\ega}{\end{gather}}
\newcommand{\gan}{\begin{gather*}}
\newcommand{\egan}{\end{gather*}}
\long\def\al#1\eal{\begin{align}#1\end{align}}
\newcommand{\aln}{\begin{align*}}
\newcommand{\ealn}{\end{align*}}
\newcommand{\eq}[1]{\begin{equation}\label{#1}}
\newcommand{\eeq}{\end{equation}}

\newcommand{\pa}{\partial{}}

\newcommand{\db}{\dbar}

\newcommand{\ra}{\longrightarrow}

\newcommand{\bl}{\bigl(}
\newcommand{\br}{\bigr)}
\newcommand{\Bl}{\Bigl(}
\newcommand{\Br}{\Bigr)}
\newcommand{\bbl}{\biggl(}
\newcommand{\bbr}{\biggr)}
\newcommand{\blb}{\bigl[}
\newcommand{\brb}{\bigr]}
\newcommand{\Blb}{\Bigl[}
\newcommand{\Brb}{\Bigr]}
\newcommand{\bblb}{\biggl[}
\newcommand{\bbrb}{\biggr]}

\newcommand{\blc}{\bigl\{ }
\newcommand{\brc}{\bigr\} }

\newcommand{\sm}{\setminus}

\newcommand{\pp}[2]{\frac{\partial #1}{\partial #2}}

\newcommand{\R}{\mathbb{R}}
\newcommand{\C}{\mathbb{C}}

\newcommand{\N}{\mathbb{N}}

\newcommand{\ms}{\mathscr}
\newcommand{\mrm}{\mathrm}

\newcommand{\mb}{\mathbf}

\newcommand{\0}{\mathbf{0}}

\newcommand{\ov}{\overline}
\newcommand{\ti}{\tilde}
\newcommand{\wti}{\widetilde}
\newcommand{\hht}{\widehat}

\newcommand{\RE}{\operatorname{Re}}
\newcommand{\IM}{\operatorname{Im}}
\newcommand{\dbar}{\overline\partial}

\newcommand{\all}{\alpha}

\newcommand{\del}{\delta}
\newcommand{\Del}{\Delta}
\newcommand{\var}{\varphi}

\newcommand{\ve}{\varepsilon}
\newcommand{\om}{\omega}
\newcommand{\Om}{\Omega}
\newcommand{\thh}{\theta}

\newcommand{\La}{\Lambda}
\newcommand{\la}{\lambda}

\newcommand{\gm}{\gamma}
\newcommand{\Gm}{\Gamma}
\newcommand{\Si}{\Sigma}
\newcommand{\si}{\sigma}
\newcommand{\ka}{\kappa}

\newcommand{\yh}{\frac{1}{2}}

\newcommand{\re}[1]{(\ref{#1})}

\newcommand{\rl}[1]{Lemma~\ref{#1}}
\newcommand{\rc}[1]{Corollary~\ref{#1}}
\newcommand{\rp}[1]{Proposition~\ref{#1}}
\newcommand{\rt}[1]{Theorem~\ref{#1}}

\newcommand{\nn}{\nonumber}

\newcounter{pp}
\newcommand{\bpp}{\begin{list}{$\hspace{-1em}\alph{pp})$}{\usecounter{pp}}}
	\newcommand{\epp}{\end{list}}

\newcounter{ppp}
\newcommand{\bppp}{\begin{list}{$\hspace{-1em}(\roman{ppp})$}{\usecounter{ppp}}}
	\newcommand{\eppp}{\end{list}}

\newcommand{\Ac}{\mathcal{A}}
\newcommand{\As}{\mathscr{A}}
\newcommand{\Cc}{\mathcal{C}}

\newcommand{\Bs}{\mathscr{B}}
\newcommand{\cf}{\mathfrak{c}}
\newcommand{\Cf}{\mathfrak{C}}

\newcommand{\Hc}{\mathcal{H}}

\newcommand{\Lc}{\mathcal{L}}
\newcommand{\Ls}{\mathscr{L}}

\newcommand{\Msc}{\mathscr{M}}
\newcommand{\mf}{\mathfrak{m}}
\newcommand{\Mf}{\mathfrak{M}}
\newcommand{\Nc}{\mathcal{N}}
\newcommand{\Oc}{\mathcal{O}}

\newcommand{\Sc}{\mathcal{S}}

\newcommand{\Ts}{\mathscr{T}}

\newcommand{\Vc}{\mathcal{V}}

\newcommand{\Yc}{\mathcal{Y}}

\begin{document}

\begin{abstract}
In his seminal 1984 paper, Catlin introduced the multitype to study compactness and global regularity for the $\overline \partial$-Neumann problem on smoothly bounded pseudoconvex domains of finite type. The multitype has since found wide application in complex analysis and geometry, from boundary estimates for the Bergman kernel and invariant metrics to the study of CR automorphisms. A cornerstone of his theory is the equivalence of two a priori distinct notions of multitype. Despite the importance of this result, Catlin's original proof is highly intricate, and a more accessible, conceptually simpler proof is therefore desirable. 

In this paper, we give an alternative, constructive proof of the main results of Catlin's multitype theory at smooth pseudoconvex boundary points of Levi corank at most two. Our approach is based on an explicit construction of Catlin's local boundary systems, and brings to light the mechanisms underlying the equivalence of the two multitypes. In particular, we show that the commutator multitype is a local biholomorphic invariant, independent of all choices involved in the construction of a boundary system.

\end{abstract}
\maketitle

\tableofcontents
\clearpage

\section{Introduction}
\subsection{A brief history}
A fundamental problem in several complex variables is to understand
how the geometry of a pseudoconvex domain $\Om \subset \C^n$
influences the existence and boundary regularity of solutions to
the inhomogeneous Cauchy--Riemann equation
\[
  \db u = \var,
\]
where $\var$ is a $\db$-closed $(0,1)$-form on $\Om$.
H\"ormander~\cite{Hormander65} established weighted $L^2$ existence
theorems for this equation on pseudoconvex domains, obtaining
estimates that depend explicitly on lower bounds for the complex
Hessian of a plurisubharmonic weight.

On a smoothly bounded pseudoconvex domain, the $L^2$-minimal
solution for $\var \in L^2$ is given by
\[
  u = \db^\ast \Nc \var,
\]
where $\db^\ast$ is the $L^2$ adjoint of $\db$ and $\Nc$ is the
$\db$-Neumann operator, i.e., the inverse of the complex Laplacian
\[
  \Box = \db \db^\ast + \db^\ast \db
\]
on $(0,1)$-forms subject to the $\db$-Neumann boundary conditions.
Thus, the boundary regularity of the canonical solution is closely
tied to that of the $\db$-Neumann problem.
Although $\Box$ is elliptic in the interior, the
$\db$-Neumann boundary conditions are generally non-elliptic.
The extent to which the geometry of the boundary compensates for
this failure of ellipticity has been a central theme in the field.

One of the most important estimates in this connection is the
local subelliptic estimate of order $\ve>0$ at $z_0 \in b\Om$,
which takes the form
\[
  \|v\|_{H^\ve}^{2}
  \leq C \bigl(
    \|\db v\|_{L^2}^{2}
    + \|\db^\ast v\|_{L^2}^{2}
    + \|v\|_{L^2}^{2}
  \bigr),
\]
for all smooth $(0,1)$-forms
$v \in \operatorname{Dom}(\db^\ast)$ supported in a sufficiently
small neighborhood of $z_0$.
In their fundamental work on non-coercive boundary value problems,
Kohn and Nirenberg~\cite{KohnNirenberg65} developed the method of
elliptic regularization and showed that such an estimate implies
a local gain of $2\ve$ derivatives for $\Nc$ and of $\ve$
derivatives for $\db^\ast \Nc$ in the Sobolev scale.
They also showed that compactness of $\Nc$ on $L^2$ implies
global regularity.

At a strongly pseudoconvex boundary point, positivity of the Levi
form provides control in every complex tangential direction.
Kohn~\cite{Kohn63,Kohn64} established the subelliptic estimate
with the optimal gain $\ve=\yh$ in this setting.
More generally, H\"ormander~\cite{Hormander65} characterized
the validity of the subelliptic estimate of order $\yh$ on
$(0,q)$-forms in terms of the signature of the Levi form.
In the pseudoconvex case, this estimate holds near $z_0$ if and
only if the Levi form at $z_0$ has at least $n-q$ positive
eigenvalues.
Folland and Kohn~\cite{FollandKohn72} gave a systematic account
of how this geometric condition yields the basic boundary estimate
and how the latter leads to existence and regularity results
for the $\db$-Neumann problem.

In particular, for $(0,1)$-forms, a gain of half a derivative
is equivalent to strong pseudoconvexity.
At a weakly pseudoconvex boundary point, a fundamental question
is therefore whether one can still obtain a subelliptic estimate
of some positive order $\ve<\yh$.
Since the Levi form alone provides no control in its null
directions, answering this question requires an understanding
of the higher-order geometry of the boundary.
This naturally leads to the study of notions of finite type.

For smooth pseudoconvex domains in \(\mathbb C^2\), the work of Kohn~\cite{Kohn72} and Greiner~\cite{Greiner74} characterize subellipticity in terms of finite commutator type, which means that some iterated commutator $X$ of finite length of complex tangential vector fields and their conjugates must satisfy $\pa r(X)(z_0)\neq 0$. Since $dr_1(X)=0$ on the boundary,
this means that the $(1,0)$-part of $X$ has a nonzero component in the
complex normal direction, while $X$ itself remains tangent to $b\Om$.
Bloom and Graham subsequently developed the geometry of commutator type in higher
dimensions~\cite{BloomGraham77a,BloomGraham77b}, which we denote by $t_{\mathrm{BG}}$. However, this notion of finite type is far too weak for useful geometry and analysis: it provides little information about the degeneracy of the Levi form in its null directions; and a single
nonzero Levi eigenvalue already gives a nonzero commutator of length two, even if a complex curve lies in the boundary.

To measure contact in all directions, D'Angelo~\cite{DAngelo82,DAngelo93}
defined the $1$-type by
\[
 \Del_1(z_0)= \sup_{\gamma}\frac{\operatorname{ord}_0(r_1\circ\gamma)}{\operatorname{ord}_0(\gamma-z_0)},
\]
where $\gamma:(\C,0)\to(\C^n,z_0)$ ranges over nonconstant holomorphic curve germs. In $\C^2$, the D'Angelo type and the commutator type coincide: $\Del_1 = t_{\mathrm{BG}}$.
For dimensions higher than $2$. Kohn's multiplier algorithm gives subellipticity in the real-analytic pseudoconvex case of finite type~\cite{DF78,Kohn79}.
For smooth pseudoconvex boundaries, Catlin's work~\cite{Catlin83, Catlin87} characterize local subelliptic estimate on $(0,1)$-forms in terms of finite $\Del_1$. 

Despite its analytical significance, D’Angelo’s 1-type gives only a partial description of the local geometry of the boundary.
Indeed, being defined as the supremum of the normalized orders of contact over all germs of holomorphic curves, D’Angelo’s 1-type measures the maximal degeneracy of the boundary at a given point.
In higher dimensions, however, the boundary may exhibit substantially different orders of degeneracy in different complex tangential directions, and the interactions among these directions may give rise to additional geometric structure that is lost in taking the supremum.

These considerations motivate the study of intermediate notions of finite type that distinguish different aspects of boundary degeneracy.
In his seminal paper~\cite{Catlin84}, Catlin introduced a multitype invariant that captures the anisotropic orders of degeneracy of the boundary as well as the interactions among different tangential directions, by assigning distinct weights to the complex tangential variables. A particularly remarkable feature of the multitype is its upper semicontinuity with respect to the lexicographic ordering, a property that fails for D’Angelo’s 1-type in general~\cite[p.~136]{DAngelo93}. This allows one to stratify the boundary according to its multitype and to obtain precise geometric information about the resulting level sets. This stratification plays a central role in Catlin’s proofs of Property
\((P)\) and subelliptic estimates for the \(\bar\partial\)-Neumann problem.

At the heart of Catlin’s theory lies the equivalence of two a priori different constructions of the multitype, one defined in terms of weighted orders of vanishing of a defining function in holomorphic coordinates, and the other through an inductive procedure involving tangential vector fields, commutators and derivatives of the Levi form. It is this equivalence that connects the weighted geometry of the boundary with the differential geometry of Catlin’s boundary systems.

Despite the fundamental importance of Catlin’s equivalence theorem, his original proof is highly intricate, and the geometric mechanisms underlying the equivalence remain difficult to discern.
Indeed, the argument involves weighted estimates, homogeneous truncations, the normalization of polynomial boundary systems, and a simultaneous induction on four interdependent theorems, one of which concerns parameter-dependent families~\cite[\S\S\,3--9]{Catlin84}.
In particular, it is far from evident how the successive choices of vector fields and differential operators in the construction of a boundary system lead to an invariant that coincides with the multitype defined through holomorphic coordinates. In discussing Catlin’s work on the multitype and Property (P), Zaitsev~\cite[\S\,1.1, p.~3]{Zaitsev24} notes that “there seems to be a lack in understanding the original work.” Nicoară~\cite[p.~311]{Nicoara25} describes Catlin’s proof of the equality of the two multitypes as “very intricate” and observes that it “has yet to be fully understood.”
An alternative, explicit approach is therefore desirable, both to make the theory more accessible and to clarify the geometric principles underlying the equivalence, which may in turn facilitate further developments and applications of the theory.

The purpose of this paper is to provide an alternative proof of Catlin's theorem on the equality of these two a priori distinct multitypes when the Levi corank is at most $2$. Our aim is to isolate the underlying ideas, which turn out to be remarkably simple, from the substantial technical machinery of Catlin’s original proof, thereby shedding light on the fundamental mechanisms of the theory.
The case of Levi corank $2$ is particularly illuminating, as it already exhibits many of the essential difficulties of the general problem while still permitting an explicit construction of all the ingredients of the theory. In higher Levi corank, however, substantial obstacles arise, and it is unclear whether a similarly explicit approach is possible at all. We discuss these obstacles in the remark at the end of Section~\ref{sec:outline}.

\subsection{The two multitypes and the main result}\label{sec:mainresult}
Let $M=\{r_1=0\}$ be a smooth real hypersurface near $z_0\in\C^n$,
with $dr_1(z_0)\ne0$. Write $\Lc_{r_1}$ for its Levi form and
\[
 \Nc^{1,0}_{z_0}
 =\{L\in T^{1,0}_{z_0}M:
    \Lc_{r_1}(L,\overline K)=0
    \ \text{for every }K\in T^{1,0}_{z_0}M\}
\]
for the Levi kernel. If the Levi form has rank $p$, then the
\emph{coordinate multitype}, which we also call the \emph{Catlin
multitype}, has the form
\[
 \Mf(z_0)=
 \bigl(1,\underbrace{2,\ldots,2}_{p\ \mathrm{entries}},
    \mf_{p+2}, \ldots,\mf_n\bigr).
\]
The first entry corresponds to the complex normal direction. The
entries after the initial block of twos measure degeneracy in the Levi
kernel.

For an admissible weight $\La=(\la_1,\ldots,\la_n)$, assign weight
$1/\la_j$ to both $z_j$ and $\overline z_j$, with $1/\infty=0$.
The weight is \emph{distinguished} if, in some holomorphic coordinates
centered at $z_0$, the Taylor expansion of $r_1$ contains no term of
weight less than one. The multitype $\Mf(z_0)$ is the least
lexicographic upper bound of the distinguished weights in $\Gm_n$.
We recall the admissibility condition in Section~\ref{sec:coordinate}.

When $\mf_n<\infty$, the weight $\Mf(z_0)$ is itself distinguished
(\rp{prop:distinguished}). In adapted coordinates we can write
\begin{equation}\label{eq:model-expansion}
 r_1(z)=2\RE z_1+P(z',\overline{z'})+R(z),
 \qquad z'=(z_2,\ldots,z_n).
\end{equation}
Here $P$ is weighted homogeneous of weight one, and every Taylor
monomial of $R$ has weight strictly greater than one. The dilations
\begin{equation}\label{eq:dilations}
 \delta_t(z)=\bigl(tz_1,t^{1/\mf_2}z_2,\ldots,t^{1/\mf_n}z_n\bigr),
 \qquad t>0,
\end{equation}
give the scaling limit
\[
 t^{-1}r_1(\delta_t z)\longrightarrow
       2\RE z_1+P(z',\overline{z'})
       \qquad\text{as }t\downarrow0.
\]
By the geometric characterization of type due to Bloom and Graham%
~\cite[Theorem~2.4]{BloomGraham77a} and Catlin's comparison theorem%
~\cite[Main Theorem, part~(4)]{Catlin84}
(see also \cite[p.~217]{DAngeloKohn99}), one has
\[
  t_{BG}(z_0) = \mf_2(z_0) = \Del_{n-1}(z_0),
  \qquad
  \mf_j(z_0) \leq \Del_{n+1-j}(z_0),
  \quad 2 \leq j \leq n.
\]

The starting point for the \emph{commutator multitype} is the identity
\[
 \partial r_1([L,\overline K])=\Lc_{r_1}(L,\overline K)
\]
for $(1,0)$ vector fields $L,K$ tangent to $M$.
One first chooses $p$ tangential fields on which the Levi form is
nondegenerate. In their Levi-orthogonal complement, one seeks a
shortest list formed from a single field $L^{[p+2]}$ and its conjugate for which
the differentiated Levi form is nonzero at $z_0$. Assign the first type entry $\cf_{p+2}$ to be this minimum list length. Deleting the outermost
field from the list yields a function whose real or imaginary part can be chosen
as $r_{p+2}$, with nonzero derivative along the selected field, i.e. $L^{[p+2]} r_{p+2} (z_0) \neq 0$.
The next admissible field $L^{[p+3]}$ must annihilate $r_{p+2}$, and it provides an additional direction to differentiate Levi-form and detect nonzero values.

Among suitable ordered lists generated by $L^{[p+2]}_\ast$ and any admissible new field $L^{[p+3]}$, one seeks a minimizing list in the sense of having the ``fewest " number of new field, when taking account of the weight already assigned. For the selected list, denote by $L^{[p+3]}_\ast$ its associated new field, and let $\cf_{p+3}$ to be the weighted number of this new field in the list.
Deleting the outermost
field from the list yields a function whose real or imaginary part can be chosen
as $r_{p+3}$, with nonzero derivative along the new field, i.e. $L^{[p+3]}_\ast r_{p+3} (z_0) \neq 0$.

The same procedure is then iterated.
At each stage, suitable ordered lists of tangential vector fields are used to differentiate Levi-form expressions and detect nonzero values along new, additional directions.
If no such list exists, the remaining multitype entries are infinite. At its finite stages, the construction produces the following objects: a minimizing list that detects additional non-vanishing directions with the fewest possible number of new admissible field;
the particular new admissible field $L_\ast^{[k]}$ that is used to generate the list; a numerical entry $\cf_k$, which is the minimal weighted number (with respect to all the previous assigned types $\cf_j$) of new admissible field needed to detect additional non-vanishing directions; and a real-valued function $r_k$, whose differentials detect $L_\ast^{[k]}$. Together, they form a local boundary system at $z_0$ (Section~\ref{sec:commutator}):
\[
  \Bs(z_0) = \{ r_{p+2}, \dots, r_n, L_\ast^{[p+2]}, \dots, L_\ast^{[n]}, \Cf_{\Bs}(z_0) \}, \quad
  \Cf_{\Bs}(z_0) = (\cf_{p+2}, \dots, \cf_n).
\]
The functions $r_k$ can be viewed as the coordinate functions on the set of weakly pseudoconvex boundary points. Notice that the the construction involves several auxiliary choices, including the initial nondegenerate Levi block, the tangential fields, and the differentiating lists. For example, altering the choice for $r_k$ at one stage will result in a different subbundle to choose the next vector field $L^{[k+1]}$ from. Understanding why the resulting numerical data are independent of these choices is an essential part of the theory.

The construction of the commutator multitype retains geometric information that is not displayed by the numerics $\cf_k$ alone. In contrast to D'Angelo's $1$ type which grasps only the maximal degeneracy, the multitype captures the distribution of degeneracy.
Sitting in between $t_{\mathrm{BG}}$ and $\Del_1$, it hits a sweet spot in the characterization of boundary degeneracy -- weak enough to exhibit the geometry, while strong enough to have rich analytic properties.

Catlin proved the inequality
$\Mf(z_0)\leq_{\mathrm{lex}}\Cf_{\Bs}(z_0)$ for general smooth
hypersurfaces and equality under pseudoconvexity%
~\cite[Theorems~3.7 and~2.2]{Catlin84}. The distinction is sharp.
For Bloom's example
\[
 r_1(z)=\RE z_1+\bigl(\RE z_2+|z_3|^2\bigr)^2,
\]
the two tuples at the origin are $(1,2,4)$ and $(1,2,\infty)$,
respectively~\cite[Example~1.6]{BNZ18}. We give a constructive proof
of the following case of Catlin's equality theorem.

\begin{thm}\label{Thm::main_thm_intro}
Let $M\subset\C^n$ be a smooth pseudoconvex hypersurface near $z_0$.
Suppose that $\dim_{\C}\Nc^{1,0}_{z_0}\leq2$, or equivalently that
the Levi form at $z_0$ has rank at least $n-3$. Then every maximal
boundary system $\Bs$ obtained by Catlin's minimizing construction
satisfies
\[
                    \Cf_{\Bs}(z_0)=\Mf(z_0),
\]
where the remaining entries are set equal to $\infty$ if the
construction stops. In particular, the commutator multitype is
independent of all auxiliary choices and is a local biholomorphic
invariant. The equality is established directly through an explicit construction of local boundary systems.
\end{thm}
In particular, the theorem applies to every smooth pseudoconvex hypersurface in $\C^3$.

Our proof is completely constructive and self-contained, drawing on
Catlin's original work~\cite{Catlin84} only for the definitions
of the two multitypes. Although the argument involves substantial
calculations, the underlying geometric ideas are remarkably
simple and intuitive. We outline the proof in
Section~\ref{sec:outline}.

\subsection{Boundary systems, property \texorpdfstring{$(P)$}{(P)} and applications to the $\db$-Neumann problem} 
By stratifying the boundary of a pseudoconvex domain of finite type,
Catlin's multitype theory reveals the geometry of Levi degeneracy that
underlies his proofs of compactness and subellipticity for the
$\db$-Neumann problem.

Assume that the D'Angelo $1$ type at a boundary point $z_0$, denoted as $\Del_1(z_0)$, is a finite number $\tau$. By a result of D'Angelo~\cite[Theorem~5.7]{DAngelo82}, $\Del_1$ is bounded uniformly by $B=B(\tau)$ in some boundary neighborhood $U \cap M$ of $z_0$.
By the relation $\mf_{n} \leq \Del_1$, we know that
\[
  1 = \mf_1(z) \leq \mf_2(z) \leq \cdots \leq
  \mf_n(z) \leq B, \quad \forall \: z \in U \cap M.
\]
Consequently, by using the arithmatic condition for admissible weight (see definition in Section~\ref{sec:types}), one can show that there are only finitely many possible multitypes $\Mf^{[0]} \leq_{\mathrm{lex}} \cdots \leq_{\mathrm{lex}} \Mf^{[N]} < \infty$ in $U \cap M$~\cite[Remark~1.2]{Catlin84}. Hence there are only finitely many commutator multitypes $\Cf^{[0]} \leq_{\mathrm{lex}} \cdots \leq_{\mathrm{lex}} \Cf^{[N]} < \infty$ in $U \cap M$.
The multitype is upper-semicontinuous in the lexicographic order~\cite[Main Theorem, part~(1)]{Catlin84}.
One can then organize the boundary into a finite number of relatively closed sub-level sets of $\Cf$: $\Si_i:= \{w \in U \cap M: \Cf(w) \geq_{\mrm{lex}} \Cf^{[i]} \}$, satisfying the filtration relation:
\[
 U \cap M = \Sigma_1 \supset\cdots\supset\Sigma_N
       \supset\Sigma_{N+1} =\varnothing.
\]
At a point $q \in\Sigma_i\setminus\Sigma_{i+1}$ of Levi rank $p$,
choose a boundary system centered at $q$, with corresponding coordinate functions $r_{q,p+2}, \dots, r_{q,n}$. Near $q$, this level set
lies in the smooth submanifold
\[
   W := \{r_1 =r_{q,p+2}=\cdots=r_{q,n}=0\} \subset M,
\]
whose complex tangent space contains no nonzero Levi-null vector~\cite[Proposition~2.1 and Theorem~2.2]{Catlin84}, or
$ T_z^{1,0}W \cap \ker \mathcal L_z = \{0\}, \; z \in W$. Thus the Levi form of $M$ is positive definite when restricted to the complex tangent space of $W$.

This provides the geometric basis for an inductive treatment of boundary degeneracy and plays a fundamental role in Catlin’s approach to the construction of plurisubharmonic weights and the proof of subelliptic estimates.

To illustrate the analytic significance of this condition,
consider the submanifold arising from a full boundary system,
\[
  W = \{r_1 = r_{p+2} = \cdots = r_n = 0\},
\]
and define
\[
  \Phi = r_1 + \sum_{j=p+2}^n r_j^2.
\]
Since
\[
  \partial\bar\partial (r_j^2)
  = 2\partial r_j \wedge \bar\partial r_j
  + 2r_j \partial\bar\partial r_j,
\]
at every $z \in W$ and for every $L \in T_z^{1,0}M$, we have
\[
  \mathcal L_\Phi(L,\overline L)
  =
  \mathcal L_{r_1}(L,\overline L)
  + 2\sum_{j=p+2}^n |Lr_j|^2.
\]
By pseudoconvexity, both terms on the right-hand side are
nonnegative. If their sum vanishes, then
\[
  L \in \ker \mathcal L_z
  \quad \text{and} \quad
  Lr_{p+2} = \cdots = Lr_n = 0.
\]
The latter condition, together with $Lr_1 = 0$, implies that
$L \in T_z^{1,0}W$. Consequently,
\[
  L \in T_z^{1,0}W \cap \ker \mathcal L_z = \{0\}.
\]
It follows that
\[
  \mathcal L_\Phi(L,\overline L) > 0
  \qquad \text{for every }
  0 \neq L \in T_z^{1,0}M.
\]
This calculation illustrates the analytic significance of
the submanifolds arising from Catlin's boundary systems.
Their defining functions compensate for the degeneracy of the Levi form in the Levi-null directions.

Catlin used this description to prove that every compact subset
of the boundary has property $(P)$~\cite{Catlin84Global,Catlin84}. A compact
set $K\subset b\Om$ has this property if for every $A>0$ there is
a $C^2$ function $\lambda_A$ on a neighborhood of $K$ such that
\[
 0\leq\lambda_A\leq1,\qquad
 \sum_{j,k=1}^n(\lambda_A)_{z_j\bar z_k}(z)\,v_j\bar v_k
      \geq A|v|^2\qquad(v\in\C^n).
\]

We say that Property P holds globally if it holds locally near every boundary point.
Global Property $(P)$ on $b\Om$ implies compactness of $\Nc$, which in turn
implies global regularity~\cite{Catlin84Global,KohnNirenberg65}.
Here global regularity means that $\Nc$ maps forms
smooth on $\ov\Om$ to forms smooth on $\ov\Om$. For a survey of applications of property $(P)$ and related conditions, see \cite[\S\,1.3]{Zaitsev19}.
Compactness alone does not imply property $(P)$. In recent preprints, Wang, Yuan and Zhang~\cite{WYZ26} constructed a counterexample in
$\C^3$, and Yuan~\cite{CounterP} constructed one in $\C^2$.

For subellipticity one needs quantitative control of the region where
the Hessian is large. At a point of finite D'Angelo $1$-type, Catlin
constructed uniformly bounded plurisubharmonic weights $\phi_\delta$
whose complex Hessians satisfy
\[
 \sum_{j,k=1}^n(\phi_\delta)_{z_j\bar z_k}(z)\,v_j\bar v_k
   \geq c\,\delta^{-2\ve}|v|^2,\qquad
 z\in V\cap\Om,\quad -\delta<r_1(z)<0,
\]
for all sufficiently small $\delta>0$. The neighborhood $V$ of $z_0$
and the constants $c,\ve>0$ are independent of $\delta$. The dependence on the strip width $\delta$
gives the gain in the subelliptic estimate~\cite{Catlin87}.

\subsection{Broader Applications of the Catlin multitype}

These methods and their subsequent developments also contribute to estimates for invariant metrics, boundary behavior and comparison of the Bergman and Szegő kernels, and the construction of peak functions, pseudoconvex bumpings, and Stein neighborhood bases. Further applications include compactness and regularity questions for the tangential \(\bar\partial_b\)-complex and the complex Green operator, holomorphic Morse inequalities and eigenvalue asymptotics for the \(\bar\partial\)-Neumann Laplacian, and boundary regularity for complex Monge–Ampère equations. Through global regularity of the \(\bar\partial\)-Neumann problem, Catlin’s methods also enter division problems for holomorphic functions with smooth boundary values. An overview of these applications and their references is given by Zaitsev~\cite[\S\,1.3]{Zaitsev19}.

A particularly important application concerns $h$-extendible, also called
semiregular, boundary points. At such finite-type points the Catlin and
D'Angelo multitypes coincide, and the polynomial model admits a positive
weighted homogeneous bumping function $b$, smooth away from the origin, such
that $P-b$ remains plurisubharmonic. This bumping property underlies the
construction of local holomorphic peak functions in Yu's work~\cite{Yu94}.
The geometric framework was developed in the work of
Diederich--Herbort~\cite{DH94} and Yu. The same anisotropic geometry leads to
weighted boundary limits of the Bergman kernel and metric~\cite{BSY95} and
of generalized Kobayashi--Royden metrics~\cite{Yu95}, relating their boundary
behavior to corresponding quantities on the model domain.

On smoothly bounded pseudoconvex domains in $\C^n$, Chen and
Fu~\cite[Theorem~4.2]{ChenFu12} bounded the lower nontangential
growth exponent of the Bergman kernel at $z_0$ from above by
$2\sum_{j=1}^n 1/\mf_j(z_0)$. Equality holds~\cite{BSY95} at
$h$-extendible (or semiregular) points. Hsiao, Huang and Li~\cite{HHL26} used multitype scaling to show that
on a smoothly bounded pseudoconvex domain with K\"ahler--Einstein
Bergman metric, every $h$-extendible boundary point is strongly
pseudoconvex. Hsiao, Huang, Li and Shao~\cite{HHLS26} then showed
that any nonempty weakly pseudoconvex locus would contain an
$h$-extendible point. This reduces the Cheng--Yau conjecture to the
strongly pseudoconvex case, in which Huang and Xiao~\cite{HX21}
proved that the domain is biholomorphic to the unit ball.

Polynomial models also play an important role in CR equivalence and
automorphism problems. For hypersurfaces whose multitype models are
holomorphically nondegenerate, Kol\'a\v r--Meylan--Zaitsev~\cite{KMZ14}
analyze the graded Lie algebra of infinitesimal automorphisms and obtain
precise finite-jet determination results. Their work illustrates how the
multitype weights and the higher-degree polynomial model extend aspects of
the Chern--Moser framework to Levi-degenerate hypersurfaces.

Catlin's multitype~\cite{Catlin84} captures the different orders
of degeneracy of the boundary and the interactions among complex
tangential directions. The theory of regular types offers a complementary approach. The regular $s$-contact type measures the
maximal order of contact of $M$ with smooth $s$-dimensional complex
submanifolds. The $s$-commutator and $s$-Levi types are defined
in terms of iterated commutators and derivatives of the Levi form,
respectively, along rank-$s$ subbundles of $T^{1,0}M$.

Kohn~\cite{Kohn72} proved that these three types coincide in $\C^2$.
The case $s=n-1$ in $\C^n$ follows from work of Bloom and
Graham~\cite{BloomGraham77a,BloomGraham77b} and Bloom~\cite{Bloom78}.
Bloom~\cite{Bloom81} conjectured that on smooth pseudoconvex
hypersurfaces the equality also holds for $1\leq s\leq n-2$.
Huang and Yin~\cite[Theorems~2.3 and~2.4]{HY21} proved the case
$s=n-2$, thereby settling the conjecture in $\C^3$. Their proof
combines normalization of CR vector fields and weighted polynomial
truncation with techniques from CR geometry and the theory of
singular foliations. In a recent preprint, Chen, Huang, Yin and
Yuan~\cite[Theorems~1.1~and~1.3]{CHYY26} give a proof of the
conjecture in all dimensions. They also show that the commutator
and Levi types coincide for each fixed smooth complex subbundle
of $T^{1,0}M$ of positive rank.

Catlin's work on the structure of the weakly pseudoconvex locus
has also inspired several approaches to the $\dbar$-Neumann problem.
Nicoara~\cite{Nicoara12} used Catlin's boundary systems to bound the
order of vanishing of the Levi determinant, which enters the first
step of Kohn's multiplier algorithm~\cite{Kohn79}. Dall'Ara and
Mongodi~\cite[Corollary~3.6 and Theorem~6.7]{DallAraMongodi23}
introduced the Levi core and proved that it is trivial on weakly regular domains in Catlin's sense. On smoothly bounded pseudoconvex domains in $\C^n$, triviality of the Levi core in turn implies exact regularity of the $\dbar$-Neumann problem.
Treuer~\cite[Theorem~1.1]{Treuer24} proved that $b\Omega$ satisfies Catlin's property $(P)$ if and only if $(P)$ holds on the support
of the Levi core, a subset of the points of infinite type.

Zaitsev~\cite[Theorem~1.11 and Proposition~2.8]{Zaitsev24}
introduced the tower multitype using derivatives of the Levi form along nested complex tangential subbundles. On a smoothly bounded pseudoconvex domain, if the tower multitype has fewer than $q$ infinite entries at every boundary point, its level sets yield a countable stratification from which property $(P_q)$ follows.
Neumayer and Zaitsev~\cite{NeumayerZaitsev26} illustrate the computation of the tower multitype through explicit examples.
For a survey of the $q$-types of D'Angelo and Catlin and their relationship, see Nicoara~\cite{Nicoara25}.

We now introduce some notations used throughout the paper. We use $\hat z_l$ to denote a variable that can be either $z_l$ or $\ov z_l$, in situations where distinguishing them is not necessary.
\section{Two notions of multitype}\label{sec:types}
In this section, we recall the notions of coordinate multitype and commutator multitype from \cite[\S\S\,1--2]{Catlin84}, and prove some key properties.

\subsection{The Catlin multitype}\label{sec:coordinate}
Let $\Om$ be a bounded $C^\infty$-smooth pseudoconvex domain in $\C^n$. Let $r$ be a defining function for $\Om$: $\Om = \{ r<0 \}$.

Denote by $\Gm_n$ the set of $n$-tuples $\La= (\la_1,\dots, \la_n)$ satisfying the conditions:
\begin{enumerate}[(i)]
\item
\[
 1 \leq \la_1 \leq \la_2 \leq \cdots \leq \la_n \leq \infty.
\]
\item
For each $k$, either $\la_k =\infty$ or there is a set of nonnegative integers $a_1, \dots, a_k$, with $a_k >0$ such that
\[
  \sum_{i=1}^k \frac{a_i}{\la_i} = 1.
\]
\end{enumerate}
Note that the above algebraic condition implies that $\la_i$ are necessarily rational numbers.

An element of $\Gm_n$ is referred to as a \emph{weight}. The set of weights can be ordered lexicographically: For any $\La, \La' \in \Gm_n$ such that
$\La = (\la_1, \dots, \la_n)$ and
$\La' = (\la_1', \dots, \la_n')$, we say that $\La < \La'$ if there exists $k_0$ such that $\la_k = \la_k'$ for $k < k_0$ and $\la_{k_0} < \la'_{k_0} $. We say that a weight $\La$ is finite, or $\La<\infty$, if $\la_n$ (and thus all the other $\la_i$ with $i < n$) is finite.

Fix $z_0 \in b\Om$. A weight $\La \in \Gm_n$ is called
\emph{distinguished} for $r$ at $z_0$, if there exists a holomorphic coordinate $(z_1, \dots, z_n)$ about $z_0$ such that
\[
 D^\all \overline D^\beta r(z_0) = 0 \quad \text{whenever \; $\sum_{i=1}^n \frac{\all_i + \beta_i}{\la_i} <1$.}
\]
We adopt the following terminology.
\begin{defn}
Given a coordinate system $\{z_\all \}$ and point $p$, we say that \emph{$f \in \Msc(t; \La)$ with respect to $\{z_\all\}$ at $p$} if
 \[
   \pa_{z_1}^{\all_1} \pa_{\ov z_1}^{\beta_1} \cdots  \pa_{z_n}^{\all_n} \pa_{\ov z_n}^{\beta_n} f(p) = 0 \quad \text{whenever} \quad \sum_{i=1}^n
   \frac{\all_i +\beta_i}{\la_i}  < t.
 \]
We say that \emph{$f \in \Msc^+(t; \La)$ with respect to $\{z_\all \}$} if
 \[
   \pa_{z_1}^{\all_1} \pa_{\ov z_1}^{\beta_1} \cdots  \pa_{z_n}^{\all_n} \pa_{\ov z_n}^{\beta_n} f(p) = 0 \quad \text{whenever} \quad \sum_{i=1}^n
   \frac{\all_i +\beta_i}{\la_i} \leq t.
 \]
In particular, when $\La$ is finite, $f \in \Msc^+(0; \La)$ if $f(p) = 0$.
\end{defn}
Thus a weight $\La$ is distinguished if $r \in \Msc(1; \La)$ with respect to \emph{some} holomorphic coordinate $\{z_\all\}$.

We will also adopt the following notation. Let $\nu_\La(f)$ be the vanishing order of $f$ with respect to $\La$:
\[
   \nu_\La (f) \geq t \quad \text{means $f \in \Msc(t; \La)$};
   \qquad
   \nu_\La (f) > t \quad \text{means $f \in \Msc^+(t; \La)$}.
\]
Note that for a monomial $P = \prod_{l=1}^n \hat z_l^{\all_l}$, we define its weighted degree with respect to $\La$:
\[
  |P|_{\La} = \sum_{l=1}^n \frac{\all_l}{\la_l}.
\]
It is clear that $ \nu_\La (P) = |P|_{\La}$. Similarly, for a multiindex $\all =(\all_1, \dots, \all_n)$, its weight $-|\all|_\La$ is defined as
\[
  |\all|_\La = \sum_{l=1}^n \frac{\all_l}{\la_l}.
\]

The \emph{multitype} (in the sense of Catlin) $\Mf (z_0) = (\mf_1, \dots, \mf_n)$ is defined to be the smallest weight in the lexicographic sense $\La = (\la_1, \dots, \la_n)$ in $\Gm_n$ such that $\Mf (z_0) \geq \La$ for every distinguished weight $\La$ in $\Gm_n$.
We say that the multitype is finite, denoted as $\Mf(z_0) < \infty$, if $\mf_n$ (and thus all $\mf_k$) is finite.
\begin{prop}\label{prop:distinguished}
  If $\Mf(z_0) < \infty$, then $\Mf(z_0)$ is a distinguished weight.
\end{prop}
\begin{proof}
We expand $\Mf = \Mf(z_0)$ with the last equal weight block:
\[
  \Mf = (\mf_1, \dots, \mf_{k-1}, \underbrace{m, \dots, m}_{n-k+1}), \quad \mf_{k-1} < m < \infty.
\]
Let $\all$ be a multi-index such that $|\all|_{\Mf} < 1$. We have
\[
  \sum_{i=1}^{k-1} \frac{\all_i}{\mf_i} + \frac{\sum_{i=k}^n \all_i}{\mf} < 1.
\]
Thus, there exists $d_\all < \mf$ such that
\begin{equation} \label{adm_at_k}
 \sum_{i=1}^{k-1} \frac{\all_i}{\mf_i} + \frac{\sum_{i=k}^n \all_i}{d_\all} = 1.
\end{equation}
Since $\mf$ is finite, there are only finite number of $\all$ with $|\all|_\Mf < 1$. Set
\[
  d_\ast := \max \left\{ \mf_{k-1}, \max_{|\all|_\Mf <1} d_\all \right\} < \mf_k.
\]
We claim that $ \Mf' = (\mf_1, \dots, \mf_{k-1}, d_\ast, \infty, \dots, \infty) \in \Gm_n$. Indeed, if $d_\ast = \mf_{k-1}$, admissibility at $k$ follows from admissibility at $k-1$. If $d_\ast  = d_{\all} > \mf_{k-1}$, then \re{adm_at_k} gives admissibility at $k$.

Since $\Mf$ is the smallest admissible weight larger than every distinguished weight. There is a distinguished weight $\La^\ast = (\mf_1, \dots, \mf_{k-1}, \la_k, \dots, \la_n)$ with
\[
  \Mf' < \La^\ast \leq \Mf.
\]
In particular, we see that $d_\ast < \la_k \leq \mf_k$.
For any multi-index $\beta$ with $|\beta|_\Mf <1$ and $\sum_{i=k}^n \beta_i >0$, we have
\begin{align*}
 |\beta|_{\La^\ast} &=  \sum_{i=1}^{k-1} \frac{\beta_i}{\mf_i} + \sum_{i=k}^{n} \frac{\beta_i}{\la_i}
\leq  \sum_{i=1}^{k-1} \frac{\beta_i}{\mf_i} +  \frac{\sum_{i=k}^{n} \beta_i}{\la_k}
\\ &< \sum_{i=1}^{k-1} \frac{\beta_i}{\mf_i} + \frac{\sum_{i=k}^{n} \beta_i}{d_\ast}
\leq \sum_{i=1}^{k-1} \frac{\beta_i}{\mf_i} + \frac{\sum_{i=k}^{n} \beta_i}{d_\beta} = 1.
\end{align*}
If $\sum_{i=k}^n \beta_i = 0$, then $|\beta|_{\La^\ast} = |\beta|_\Mf < 1$. Either case we have
\[
  |\beta|_{\Mf} < 1
  \quad \implies
  \quad |\beta|_{\La^\ast} < 1.
\]
Since $\La$ is distinguished, there exists holomorphic coordinate $\hat z$ such that $D^\beta_{\hat z} r (z_0) = 0$. We have therefore shown that
\[
  D^\beta_{\hat z} r (z_0) = 0, \quad \text{whenever} \quad |\beta|_\Mf < 1.
\]
This shows that $\Mf$ is a distinguished weight.
\end{proof}
The property $r \in \Msc(1; \La)$ is not a biholomorphic invariant.
For a given distinguished weight $\La$, a biholomorphic map $\Psi$ is said to be \emph{weight preserving} with respect to $\La$ if $r \circ \Psi \in \Msc(1; \La)$ whenever $r \in \Msc(1;\La)$. We will say simply that $\Psi$ is \emph{weight preserving} if it is weight preserving with respect to $\Mf$.
\begin{exmp}
    Let $r(z) = \RE z_1 + |z_2|^2
    + 2 |z_3|^6 + 2 \RE (z_2 \overline z_3^3)$ in $\C^3$. The multitype at the origin is $\Mf = (1,2,6)$ and $r \in \Msc(1; \Mf)$ The coordinate map $\Psi: w \mapsto z$ defined by $z_1 = w_1 + w_3^2$, $z_2 = w_2$, $z_3 = w_3$ is not weight-preserving since
\[
  \rho (w) = r \circ \Psi (w) = \RE (w_1) + |w_2|^2 + 2 |w_3|^6  + 2\RE(w_2 \overline w_3^3) + \RE(w_3^2) \notin \Msc(1; \Mf).
\]
\end{exmp}
We now establish some criterion for a map to be weight-preserving.

\begin{prop} \label{Prop::wgt_pres}
   Suppose $r_1 \in \ms M (t; \La)$ and let $\Phi = (\Phi^1,\dots, \Phi^n): U \subset \C^n \to \C^n$ be a local biholomorphism of a neighborhood $U$ of $0$, with $\Phi(0) = 0$. Suppose $\Phi^i \in \ms M(1/\la_i;\La)$ for $i =1,\dots,n$. Then the following statements are true.
\begin{enumerate}[(i)]
\item
 $\Phi$ is weight preserving with respect to $\La$, i.e. $\Phi^\ast r_1 \in \ms M(t;\La)$.
\item
 $\Phi^{-1}$ is weight preserving with respect to $\La$, and $(\Phi^{-1})^i \in \Msc(1/\la_i;\La)$
\end{enumerate}
\end{prop}
\begin{proof}
(i) This follows directly from the chain rule.
\\
(ii) Denote $\Psi = \Phi^{-1}$. We will show that
\[
  \Psi^i \in \Msc(1/\la_i; \La), \quad i = 1, \dots, n.
\]
Set
\[
  A(z) = D \Phi(z), \quad
  B(z) = [b_{jk}]
\]
We first claim that
\begin{equation} \label{b_kl_vord}
 b_{kl} = \Msc \left( \frac{1}{\la_k} - \frac{1}{\la_l}; \La \right).
\end{equation}
Indeed, since $\Phi^i \in \Msc(1 /\la_i; \La)$, we have
\begin{equation} \label{DPhi_entry_vord}
 A_{ij} = \pp{\Phi^i}{z_j} \in \Msc \left( \frac{1}{\la_i} - \frac{1}{\la_j}; \La \right).
\end{equation}
By the cofactor formula,
\[
  b_{kl} = \det(A)^{-1} \Cc_{lk}
\]
Here $\Cc_{lk}$ is the determinant obtained by deleting the $l$-th row and the $k$-th colomn of $A$. By \re{DPhi_entry_vord}, every product in the expansion of $\Cc_{lk}$ has weighted order at least
\[
  \sum_{\all \neq l} \frac{1}{\la_{\all}} - \sum_{\beta \neq k} \frac{1}{\la_\beta} = \frac{1}{\la_k} - \frac{1}{\la_l}.
\]
Since $\det(A)(0) \neq 0$, this proves the claim.

Let $r \in \Msc(t; \La)$. By the chain rule, we have
\[
  \pp{(r \circ \Psi)}{w_l}
  = \sum_{k=1}^n \pp{r}{z_k} \pp{\Psi^k}{w_l}
  = \sum_{k=1}^n \pp{r}{z_k} b_{kl}, \qquad
 \pp{(r \circ \Psi)}{\ov w_l}
  = \sum_{k=1}^n \pp{r}{\ov z_k} \pp{\ov{\Psi^k}}{\ov w_l}
  = \sum_{k=1}^n \pp{r}{\ov z_k} \ov{b_{kl}}.
\]
By \rp{Prop::Msc}, for each $k$ we have
\[
  \nu_\La \left( \pp{r}{z_k} b_{kl} \right), \quad
   \nu_\La \left( \pp{r}{\ov z_k} \ov{b_{kl}} \right)
  \geq \left( t - \frac{1}{\la_k} \right) + \left( \frac{1}{\la_k} - \frac{1}{\la_l} \right)
  = t - \frac{1}{\la_l}.
\]
It follows that for any multi-indices $(\all,\beta)_{\La} < t$, $ \pa_w^\all \pa_{\ov w}^\beta (r \circ \Psi) (0) = 0 $. In other words, $r \circ \Psi \in \Msc (t; \La)$. This shows that $\Psi$ is weight preserving with respect to $\La$.

Finally, by taking $r =z_i$, we see that $\Psi^i = z_i \circ \Psi \in \Msc(1/\la_i; \La)$.
\end{proof}
\begin{prop} \label{Prop::Msc}
The following properties hold for $\Msc(t; \La)$:
\begin{enumerate}[(i)]
   \item
    If $f \in \Msc(t; \La)$, then $\pa f/\pa z_k $ and $\pa f/\pa \ov z_k $ are in $\Msc(t- \frac{1}{\la_k}; \La)$.
   \item\label{item:weighted-product}
   Suppose $f_\nu$, $\nu=1,\dots, N$ satisfy $f_\nu \in \Msc(t_\nu; \La)$. Then
   \[
     \prod_{\nu=1}^N f_\nu \in \Msc(t; \La), \quad t= \sum_{\nu=1}^N t_\nu.
   \]
   In particular, if $f \in \Msc(t; \La)$, since any smooth function $g$ is in $\Msc(0; \La)$, we have $fg \in \Msc(t; \La)$.
\end{enumerate}
\end{prop}
\begin{proof}
The statements can be found in \cite[Lemma~3.1]{Catlin84}. We present the details here for the reader's convenience.
(i) If
\[
  \sum_{i=1}^n \frac{\all_i + \beta_i}{\la_i} < t - \frac{1}{\la_k},
\]
then
\[
  \frac{\all_k+ \beta_k+1}{\la_k} + \sum_{i\neq k} \frac{\all_i + \beta_i}{\la_i}  < t.
\]
Since $f \in \Msc(t;\La)$, we have $\pa_z^\all \pa_{\ov z}^\beta \pa_{z_k} f(0) =  \pa_z^\all \pa_{\ov z}^\beta \pa_{\ov z_k} f(0) = 0$. This shows that $\pa_{z_k} f, \pa_{\ov z_k} f \in \Msc(t-\frac{1}{\la_k}; \La)$.
\\[2pt]
(ii) We have
\begin{equation} \label{der_prod}
  D^\all_{\hat z}  \left( \prod_{\nu=1}^N f_\nu \right)
  = \sum_{\tau_1 + \cdots + \tau_N = \all} \: \left( \prod_{\nu=1}^N D_{\hat z}^{\tau_\nu} f_\nu \right),
\end{equation}
Writing in components, we have
\[
  \all = (\all^1, \dots, \all^n),
  \quad
  \tau_\nu = (\tau_\nu^1, \dots, \tau_\nu^n),
  \quad
  \all^i = \sum_{\nu=1}^N \tau^i_\nu, \quad \text{for each $1 \leq i \leq n$}.
\]

\[
\sum_{\nu=1}^N \left( \sum_{i=1}^n \frac{\tau_\nu^i}{\la_i} \right)
= \sum_{i=1}^n \frac{\sum_{\nu=1}^N \tau^i_\nu }{\la_i}
= \sum_{i=1}^n \frac{\all^i}{\la_i} < t = \sum_{\nu=1}^N t_\nu.
\]
Then there exists at least one index, call it $\nu_\ast$, such that
\[
  \sum_{i=1}^n \frac{\tau_{\nu_\ast}^i}{\la_i}
 < t_{\nu_\ast}.
\]
Since $f_{\nu_\ast} \in \Msc(t_{\nu_\ast}; \La)$, $D_{\hat z}^{\tau_{\nu_\ast}} f_{\nu_\ast} (0) = 0 $. Thus by \re{der_prod},
\[
  D^\all_{\hat z} \left( \prod_{\nu=1}^N f_\nu \right)=0, \quad
  \text{for any $|\all|_\La < t$}.
  \qedhere
\]
\end{proof}

\subsection{The commutator multitype}\label{sec:commutator}
Next, we recall the notion of commutator multitype at a boundary point $z_0$. The number $\cf_1 = \cf_1(z_0)$ is always defined by $\cf_1 = 1$, and we set
$r_1 =r$. Suppose that the Levi form of $b\Om$ at $z_0$ has rank equal to $p$. In this case set $\cf_i(z_0) = 2$ for $i =2, \dots, p+1$. In a neighborhood about the point $z_0$, choose smooth complex tangential vector fields $V_i$, $2 \leq i \leq p+1$, so that $\pa r(V_i) \equiv 0$ and the $p \times p$ Hermitian matrix $[A_{ij}]_{2 \leq i,j \leq p+1}$, $A_{ij} = \pa \db r (V_i, \ov{V_j})(z_0)$ is non-singular.

When $p = n-1$, $b \Om$ is strictly pseudoconvex near $z_0$. We shall assume from now on that the boundary is weakly pseudoconvex at $z_0$ with $0 \leq p < n-1$.
Denote by $\Ts_{p+2}$ the bundle consisting of vectors $L$ of type $(1,0)$ that satisfy $\pa r(L) =0$ and $\pa \db r (L, \ov{V_j}) = 0$, $j=2, \dots, p+1$. Let $l$ denote an integer with $l \geq 3 $. Denote by $\Ls$ a given list of vector fields, $\Ls =
\{ L_1, \dots, L_l \}$ such that each $L_i$ is either $L^\ast$ or $\ov{L^\ast}$, for some fixed $L^\ast \in \Ts_{p+2}$. We call such a list $\Ls$ a $(p+2)$-admissible list, and denote $\Ls \in \Ac^{p+2}$.
We also denote the length of $\Ls$ by $|\Ls|$.
For a given $1$-form $\om$, denote by $\Ls \om$ the function
\[
   \Ls \om(z) = L_1 \cdots L_{l-2} \: \om \bl [L_{l-1}, L_l] \br (z).
\]
If $\Ls \pa r (z_0) = 0$ for every such list $\Ls$, then we set $\cf_i = \infty$ for $i = p+2, \dots,n$.

Otherwise, among all such lists $\Ls$ with $\Ls \pa r (z_0) \neq 0$, there will be at least one for which the length $l$ is the smallest. Set
\[
  \cf_{p+2}(z_0):= \min_{r \in \Ac^{p+2}} \{ |\Ls|: \Ls \pa r (z_0) \neq 0 \}
\]
Let $\Ls_{p+2} = \{ L^\ast_1, \dots, L^\ast_{\cf_{p+2}} \}$ be one of such lists with $\Ls_{p+2} \pa r (z_0) \neq 0$, and let $L^{[p+2]}$ be its constituent vector, i.e. each $L^\ast_i$ is either $L^{[p+2]}$ or $\ov{L^{[p+2]}}$. Note that the choice of $L^{[p+2]}$ is not unique, and we will call it a \emph{$(p+2)$-distinguished vector field}.

Define real-valued functions $f$ and $g$ by
\begin{gather*}
 f(z) = \RE \Bl  L^\ast_2 \cdots L^\ast_{l-2} \pa r_1 \bl [L^\ast_{l-1}, L^\ast_l] \br (z) \Br, \quad l = \cf_{p+2};
\\
 g(z) = \IM \Bl L^\ast_2 \cdots L^\ast_{l-2} \pa r_1 \bl [L^\ast_{l-1}, L^\ast_l] \br (z) \Br
\end{gather*}
Since $l= \cf_{p+2}$ was chosen to be minimal, $f(z_0) = g(z_0) = 0$. Write $L^{[p+2]} = X + iY$. Since $L^\ast_1 (f+ig)(z_0) = L^{[p+2]} (f+ig)(z_0) \neq 0$, at least one of
$Xf(z_0)$, $Xg(z_0)$, $Yf(z_0)$, $Yg(z_0)$ is nonzero. Without loss of generality we may assume that $Xf(z_0) \neq 0$. Set $r_{p+2} = f(z)$.

Now suppose that we have already obtained finite positive numbers $\cf_{p+2}, \dots, \cf_\nu$, distinguished vector fields $L^{[p+2]}, \dots L^{[\nu]}$, and functions $r_1, r_{p+2}, \dots, r_\nu$. Let $\Ts_{\nu+1}$ denote the set of vectors $L$ of type $(1,0)$ such that
\begin{enumerate}
\item
$\pa \db r (L, \ov{V_j}) = 0$, for $j=2, \dots, p+1$;
\item
$L(r_k) = 0$, for $k =1, p+2, \dots, \nu$.
\end{enumerate}
 Suppose that for each $k=p+2, \dots, \nu$, $L_k \in \Ts_k$ and $L_k(r_k)(z_0) \neq 0$. Let $L^\ast$ denote a given vector field in $\Ts_{\nu+1}$. Let $\Ls = \{L_1, \dots, L_l \}$ be a list such that each $L_i$ is one of
\[
 \{L^{[p+2]}, \ov{ L^{[p+2]}}, \dots, L^{[\nu]}, \ov{L^{[\nu]}}, L^\ast, \ov{L^\ast} \}.
\]
For each $p+2 \leq i \leq \nu$, let $l_i$ denote the total number of times $L^{[i]}$ and  $\ov{L^{[i]}}$ occur in $\Ls$. Let $l_{\nu+1}$ be the total number of times $L^\ast$ and $\ov{L^\ast}$ occur in $\Ls$. We say that $\Ls$ is \emph{ordered} if the first $l_{\nu+1}$ vectors, $L_1, \dots, L_{l_{\nu+1}}$, are either $L^\ast$ or $\ov{L^\ast}$, the next $l_{\nu}$ vectors, $L_{l_{\nu+1}+1}, \dots, L_{l_{\nu+1}+l_\nu}$, are either $L^{[\nu]}$ or $\ov{L^{[\nu]}}$, and so forth.

We say that $\Ls$ is \emph{$(\nu+1)$-admissible} if
\[
  l_{\nu+1}>0
  \quad \text{and} \quad \sum_{i=p+2}^\nu \frac{l_i}{\cf_i} < 1.
\]
We denote the set of ordered, $(\nu+1)$-admissible list by $\Ac^{\nu+1}$.
The number $c_{\nu+1}$ is then defined as follows. If $\Ls \pa r_1 (z_0) =0 $ for every $\Ls \in \Ac^{\nu+1}$, then set $\cf_i = +\infty$, $\nu+1 \leq i \leq n$. Otherwise, there exists at least one $\Ls \in \Ac^{\nu+1}$ for which $\Ls \pa r_1 (z_0) \neq 0$. Let $\cf(\Ls)$ denote the solution
\[
  \sum_{i=p+2}^\nu \left( \frac{l_i}{\cf_i} \right)
  + \frac{l_{\nu+1}}{\cf(\Ls)} = 1.
\]
The solution $\cf(\Ls)$ exists and is positive since $\Ls$ is $(\nu+1)$-admissible. Set
\[
  \cf_{\nu+1}(z_0) = \inf_{\Ls \in \Ac^{\nu+1}} \blc \cf(\Ls): \Ls \pa r_1(z_0) \neq 0 \brc.
\]
Let $\Ls_{\nu+1} = \{ L^\ast_1, \dots, L^\ast_l \}$ denote a particular list defining $\cf_{\nu+1}(z_0)$ of the form
\[
\Ls_{\nu+1} = \left\{
\underbrace{L^\ast_1,\ldots,L^\ast_{l_{\nu+1}}}_{l_{\nu+1}},
\underbrace{L^\ast_{l_{\nu+1}+1},
\ldots, L^\ast_{l_{\nu+1}+l_{\nu+2}}}_{l_{\nu+2}}
\cdots
\right\}
\]
Denote by $L^{[\nu+1]}$ be the associated vector field in $\Ts_{\nu+1}$ such that each $L^\ast_1, \dots L^\ast_{l_{\nu+1}}$ in $\Ls_{\nu+1}$ is either $L^{[\nu+1]}$ or $\ov{L^{[\nu+1]}}$. We call $L^{[\nu+1]}$ a \emph{$(\nu+1)$-distinguished vector field}.
Set the shortened list $\Ls'_{\nu+1} = \{ L^\ast_2, \dots, L^\ast_l \}$ and define the functions
\[
  f(z) = \RE \bl \Ls'_{\nu+1}\pa r_1 (z) \br \quad \text{and} \quad
  g(z) = \IM \bl \Ls'_{\nu+1}\pa r_1 (z) \br.
\]
We show that $f(z_0) = g(z_0)= 0$. Suppose one of them, say $f(z_0)$, is non-zero. There are two possibilities. If $l_{\nu+1} > 1$, then the shortened list is still $(\nu+1)$-admissible, with $l'_{\nu+1} = l_{\nu+1}-1>0$. Hence $\cf(\Ls'_{\nu+1}) < \cf(\Ls_{\nu+1}) = \cf_{\nu+1}$, which contradicts with our choice for $\Ls_{\nu+1}$. On the other hand suppose $l_\nu =1$. Let $k < \nu+1$ be the largest index for which $l_k \neq 0$. Then $\Ls'_{\nu+1}$ is a $k$-admissible list with
\[
 \sum_{i=p+2}^k \left( \frac{l_i}{\cf_i} \right) < 1 \implies \exists \, \cf_{}' < \cf_k \; \text{such that}  \sum_{i=p+2}^{k-1} \left( \frac{l_i}{\cf_i} \right) + \frac{l_k}{\cf'} = 1.
\]
This contradicts with the definition of $\cf_k$. Hence $f,g$, and thus $\Lc'_{\nu+1} \pa r_1$ must vanish at $z_0$.

Write $L^\ast_1 = L^{[\nu+1]} = X +iY$. Then we have
\[
  \Ls^\ast_{\nu+1} \pa r_1(z_0)
  = L^{[\nu+1]} \Ls'_{\nu+1} \pa r_1(z_0)
  = (X+iY)(f+ig)(z_0) \neq 0.
\]
Hence at least one of $Xf(z_0)$, $Xg(z_0)$, $Yf(z_0)$, $Yg(z_0)$ is nonzero. Suppose $Xf(z_0) \neq 0$. Then we set $r_{\nu+1} = f$.

In this manner, we have obtained for $\nu \in
\{p+2, \dots, n \}$:
\begin{equation} \label{Bdy_sys}
 \{ r_1, r_{p+2}, \dots, r_\nu;  L^{[p+2]}, \dots, L^{[\nu]} \},
\end{equation}
and
\[
  \Cf^\nu  (z_0) = \{ \cf_{1}(z_0), \dots, \cf_\nu(z_0) \},
\]
where $L^{[j]}r_i \equiv 0$ for $p+2 \leq i < j$, and $L^{[i]}r_i (z_0) \neq 0$.

Following Catlin, we call \re{Bdy_sys} a $\nu$-th \emph{boundary system near $z_0$}, and denote it by $\Bs^\nu(z_0)$, and moreover, we say that $\Bs^\nu(z_0)$ has rank $p$ and codimension $n-\nu$. The $\nu$-tuple $\Cf^\nu (z_0)$ is called the \emph{$\nu$-th commutator type at $z_0$ with respect to $\Bs^\nu(z_0)$}. The $n$-th boundary system or simply the \emph{boundary system at $z_0$} is denoted as $\Bs(z_0) = \Bs^n(z_0)$. We write $\Cf(z_0) = \Cf^n(z_0)$ and call it the \emph{commutator multitype} at $z_0$ with respect to $\Bs(z_0)$.

Notice that the choices for the initial non-degenerate basis $\{ V_j \}_{j=2}^{p+1}$, $r_j$ and $L^{[k]}$ are not unique, and one may as well define a different boundary system $\Bs'(z_0)$ with its associated $\Cf'(z_0)$.
Nevertheless, we will show that in the setting of \rt{Thm::main_thm_intro} that $\Cf(z_0)$ is a well-defined quantity independent of the choice of the boundary system. That is, for any defining boundary system $\Bs(z_0)$ and corresponding $\Cf_{\Bs}(z_0)$, we have
\[
  \Cf_{\Bs}(z_0) = \Mf(z_0).
\]

The following result can be easily checked and we will skip the proof.
\begin{prop}
 Fix a choice of boundary system $\Bs(z_0)$ \re{Bdy_sys}. The $\nu$-th commutator type $\Cf^\nu(z_0)$ is invariant under local biholomorphisms near $z_0$.
\end{prop}

\subsection{Proof outline}\label{sec:outline}
We now give an outline of the proof of \rt{Thm::main_thm_intro} when the Levi rank is $n-2$.

Let $z_0$ be a point on the pseudonconvex hypersurface $M$, and let $r$ be a defining function of $M$ near $z_0$. Assume that the rank of the Levi form is $p=n-2$.
Denote by $\Mf=\Mf(z_0) = (\mf_1, \dots, \mf_n)$ the Catlin multitype of $M$ at $z_0$. Suppose $\Mf$ is finite, that is, $\mf_n < \infty$. By a series of holomorphic changes of coordinates, we can take $z_0 = 0$ and normalize the defining function as
\[
  r_1(z) = 2 \RE(z_1) + \sum_{j=2}^{n-2} |z_j|^2 + Q_{\Mf=1}(w, \ov w) + R_{\Mf>1}, \quad w = (z_{n-1}, z_n).
\]
Here $Q_{\Mf=1}$ is a polynomial consisting of monomials $P$ with $|P|_{\Mf} =1$, and $R$ has $\Mf$-order greater than $1$. In addition, $Q$ contains no pluriharmonic terms. Using pseudoconvexity, we can show that under suitable normalization, $Q$ is a global plurisubharmonic function in the weak variables $(w, \ov w)$. Using the fact that the Catlin multitype is the minimal distinguished weight, we show that $Q$ contains at least one monomial of the form $A_{\all,\beta} z_{n-1}^{\all_\ast} \ov z_{n-1}^{\beta_\ast}$, with $\all_\ast + \beta_\ast = \mf_{n-1}$, and one monomial of the form $B_{\all,\beta} z_{n-1}^{\all_0} \ov z_{n-1}^{\beta_0} z_n^{\all_1} \ov z_n^{\beta_1}$, where $\all_1 + \beta_1>0$.

With the local holomorphic coordinate $\{z_j \}$ fixed, locally near $0$ we can take a maximal basis of Levi-nondegenerate vector fields $\{ V_l \}_{l=2}^{p+1}$:
\[
  V_l = \pp{}{z_l} - \pp{r}{z_l} \left( \pp{r}{z_1} \right)^{-1} \pp{}{z_1}.
\]
The $p \times p$ matrix $[A_{ij}]_{2 \leq i,j \leq p+1} = \Lc_{0}(V_i, \ov{V_j})$ is non-singular at $0$.

We then construct a matrix $U$ and $\wti V_i = U_i^j V_j$ such that the matrix $D_{ij} = \Lc(\wti V_i, \wti V_j)$ is block diagonal with respect to the strong-weak blocks: $D_{ij} \equiv 0$ if $2 \leq i \leq p$ and $p+2 \leq j \leq n$.

The matrix $U$ is smooth near $0$. We prove the key estimates for the weighted vanishing order for the off-block diagonal entries of $U$, which then leads to the estimates for the weighted vanishing order of the coefficients of $\wti V_l$. For $\all = n-1,n$, denote by $b_\all^k$ the coefficient of $\pp{}{z_k}$ in $\wti V_\all$.
We prove that
\begin{equation} \label{outline_ballk_est}
 b_\all^1 \in \Msc \left( 1 - \frac{1}{\la_\all}; \Mf \right);
  \qquad b_\all^j \in \Msc^+ \left( \yh - \frac{1}{\la_\all}; \Mf \right), \quad j = 2, \dots, n-2.
\end{equation}

Consider all the lists of the form
\[
 \Ls \pa r = L_{1} \cdots L_{\all_\ast-1} \ov L_{1} \cdots \ov L_{\beta_\ast-1} \pa r([L_{\all_\ast}, \ov{ L_{\beta_\ast}}]), \quad L_i = L^{[n-1]} \in \Ts_{n-1}.
\]
We show that $\Lc \pa r(0) = 0$ if $|\Lc| < \mf_{n-1}$. Moreover, for the pair $(\all_\ast, \beta_\ast)$ given as above, with $\all_\ast + \beta_\ast = \mf_{n-1}$, we define
\[
 \Ls_\ast \pa r = L_{1} \cdots L_{\all_\ast-1} \ov L_{1} \cdots \ov L_{\beta_\ast-1} \pa r([L_{\all_\ast}, \ov{ L_{\beta_\ast}}]).
\]
We choose each $L_i$ to be a fixed $(n-1)$-distinguished vector field $L_\ast^{[n-1]}$, which can be any field of the form
\[
  L_\ast^{[n-1]} = c_{n-1} \wti V_{n-1} + c_n \wti V_n \in \Ts_{n-1},
\]
where $c_{n-1}$ and $c_n$ are smooth functions, and $c_{n-1}(0) \neq 0$. We show that $\Ls_\ast \pa r(0) \neq 0$. The idea is to use \re{outline_ballk_est} to show that in the expansion of $\Ls_\ast \pa r$, only the principal coordinate vector fields $\pp{}{z_{n-1}}$ for $L^{[n-1]}_\ast$ survive. More specifically, the distinguished vector field has the form
\[
  L_\ast^{[n-1]} = u(z) \pp{}{z_{n-1}} +
  \{ \text{higher order fields} \}, \quad u(0) \neq 0.
\]
We show that
\[
   \Ls_\ast \pa r (0) = b_0 \frac{\pa r_1}{\pa z_{n-1}^{\all_\ast} \pa \ov z_{n-1}^{\beta_\ast}} (0) \neq 0.
\]
Hence $\cf_{n-1} = \mf_{n-1}$. We further show that all the analysis remain the same if we start out with an arbitrary strong frame $\{X_j\}_{j=2}^{n-2}$ instead of
$\{V_j\}_{j=2}^{n-2}$. In particular, the equivalence $\cf_{n-1} = \mf_{n-1}$
is independent of the choice of the initial strong frame.

We now have a list $\Lc_\ast$ that defines $\cf_{n-1}$, with the associated $(n-1)$-distinguished vector field $L^{[n-1]}_\ast$.
Let $\Ls_\ast'$ be the shortened list of length $\mf_{n-1}-1$, and set
\begin{equation} \label{outline_r_n-1}
  r_{n-1} = \RE \; \text{or} \; \IM \bl \Ls'_{\ast}\pa r_1 (z) \br.
\end{equation}
We have $r_{n-1}(z_0) = 0$ and $L^{[n-1]}_\ast r_{n-1} (0) \neq 0$. This completes the construction for the $(n-1)$ phase.

To construct the $n$-distinguished vector field, we need to solve the equation $L^{[n]}_\ast r_{n-1} = 0$. The estimate for $L^{[n]}_\ast$ requires an additional normalization for $r_{n-1}$. Here we use the crucial fact that $\mf_{n-1}$ is an even integer, which in turn follows from pseudoconvexity. We therefore obtain a transformed $\ti r_1$ in the new coordinates. Define $\ti r_{n-1} = \RE \; \text{or} \; \IM \bl \ti{\Ls}'_{\ast}\pa \ti r_1 (z) \br$ by the same formula \re{outline_r_n-1}, where $\ti{\Ls}'_{\ast}$ is obtained from $\Ls'_{\ast}$ by replacing $L^{[n-1]}$ with $\ti L^{[n-1]}$.
Then $\ti r_{n-1}$ takes the form
\begin{equation} \label{intro_r_n-1_nf}
  \ti r_{n-1} = 2 \RE (c_0 z_{n-1}) + g(z),
  \quad g \in \Msc^+(\Mf_0; 1/\la_{n-1}).
\end{equation}
Henceforth, we shall assume that both $r_1$ and $r_{n-1}$ are normalized.
We seek a vector field $L_\ast^{[n]}$ in $\Ts_n$ of the form $L_\ast^{[n]} = \wti V_n + c_{n-1} \wti V_{n-1}$ satisfying the condition $L^{[n]}_\ast r_{n-1} = 0$. The coefficients $a_l$ of $\pp{}{z_l}$ in $L_\ast^{[n]}$ satisfy
\begin{equation} \label{outline_ak_est}
  a_1 \in \Msc \left( 1 - \frac{1}{\la_n} \right),
  \qquad
  a_l \in \Msc^+ \left( \frac{1}{\la_l} - \frac{1}{\la_n} \right), \quad 2 \leq l \leq n.
\end{equation}
Here the strict estimate is important for our purpose. We note that Catlin~\cite[Proposition~3.2]{Catlin84} proves the estimates $a_l \in \Msc \left( \frac{1}{\la_l} - \frac{1}{\la_n} \right)$, which gives the easier direction $\cf_{n-1} \geq \mf_{n-1}$.

Let $(\all_0,\beta_0,\all_1,\beta_1)$ be the index corresponding to $\Mf$-order $1$ monomial $B_{\all,\beta} z_{n-1}^{\all_0} \ov z_{n-1}^{\beta_0} z_n^{\all_1} \ov z_n^{\beta_1}$.
We set
\[
  \Ls_{\all,\beta} \pa r_1(z) =  T_{1} \cdots T_{\all_1} \ov{T_{1}} \cdots \ov{T_{\beta_1}} L_{1} \cdots L_{\all_0-1} \ov L_{1} \cdots \ov L_{\beta_0-1} \pa r_1([L_{\all_0}, \ov{ L_{\beta_0}}]),
\]
where each $T_i$ is some fixed vector field $L^{[n]}$ in $\Ts_n$, and each $L_j$ is the $(n-1)$-distinguished vector field $L^{[n-1]}_\ast \in \Ts_{n-1}$ that we had selected in the previous phase. Note that $L^{[n]}$ must be of the form $u(z) L^{[n]}_\ast$, with $u(0) \neq 0$.
The main estimate is to prove
\[
  \Ls_{\all,\beta} \pa r_1 (0) \neq 0.
\]
The idea is to use \re{outline_ballk_est} and \re{outline_ak_est} to show that, in the expansion of $\Ls_{\all,\beta} \pa r_1$, only the principal coordinate vector fields $\pp{}{z_n}$ for $L^{[n]}_\ast$, and $\pp{}{z_{n-1}}$ for $L^{[n-1]}_\ast $ survive evaluation at $0$. Namely, the distinguished vector fields have the form
\[
  L_\ast^{[n]} = v(z) \pp{}{z_n} + \{ \text{higher order fields} \},
  \quad
  L_\ast^{[n-1]} = u(z) \pp{}{z_{n-1}} +
  \{ \text{higher order fields} \},
\]
where $u(0), v(0) \neq 0$, and we show that
\[
  \Ls_{\all,\beta} \pa r_1 (0)
  = c_0 \frac{\pa r_1}{\pa z_{n-1}^{\all_0} \pa \ov z_{n-1}^{\beta_0} \pa z_n^{\all_1} \pa \ov z_n^{\beta_1} } (0) \neq 0.
\]
Since
\[
  \frac{\all_0+\beta_0}{\mf_{n-1}} + \frac{\all_1 + \beta_1}{\mf_{n}}
  = \frac{\all_0+\beta_0}{\cf_{n-1}} + \frac{\all_1 + \beta_1}{\mf_{n}} =1,
\]
we have $\cf_n \leq \mf_n$. To prove that $\cf_n$ cannot be strictly less than $\mf_n$, we show that $\Ls \pa r_1(0) = 0$ whenever $l_{n-1}/\mf_{n-1} + l_n/\mf_{n} < 1$, where $l_i$ is the total number of $L^{[i]}$ and $\ov{L^{[i]}}$ in $\Ls$. The result then follows easily: Suppose $\cf_n < \mf_n$. There exists an $\cf_n$ defining, $n$-admissible list $\Ls$ such that $\Ls \pa r_1(0) \neq 0$, and
\[
  \frac{l_{n-1}}{\cf_{n-1}} + \frac{l_n}{\cf_{n}} = 1, \quad \cf_n < \mf_n \quad \implies \quad  \frac{l_{n-1}}{\cf_{n-1}} + \frac{l_n}{\mf_{n}} < 1,
\]
which is a contradiction. This shows that $\cf_n = \mf_n$.

The normalization of $r_{n-1}$ is a special case of \cite[Theorem~1.3 and \S\,7]{BNZ18}. In fact, for the general case when the coordinate functions are $r_{p+2}, \dots, r_n$, the authors provide a counterexample showing that in general, one cannot normalize the subsequent functions $r_{p+3},\dots$ in the form
\[
  r_j = 2 \RE z_j + g_j, \quad g_j \in \Msc^+(\Mf_0; 1/\la_j).
  \quad j = p+3,\dots,n,
\]
which they call the \emph{torsion phenomenon}. This poses the main obstacle to directly extending the method of this paper to the case of higher Levi rank. However, although such normalization is essential in the constructive approach of this paper, it is not a necessary condition to prove the equivalence of the two multitypes, and the author believes the method of the present paper can still be modified properly to give a full, alternative proof of multitype equivalence in the general case.
\section{Normalization of the boundary defining function}\label{sec:normalization}

In this section, we normalize the defining function in coordinates adapted to a finite distinguished weight $\La = (\la_1, \dots, \la_n)$, $\La<\infty$. In particular the normalization applies to any finite multitype $\Mf$.

We shall state and prove all the results assuming that the rank of the Levi form at the given point $z_0$ is $p$, and we assume that $\la_1 =1$, $\la_2 = \cdots = \la_{p+1} = 2$, and $3 \leq \la_{p+2} \leq \cdots \leq \la_{n} < \infty $.

Following the notation from the last section, we shall denote by $r_1$ the local defining function of the $C^\infty$-smooth pseudoconvex hypersurface.

For a smooth function $f$, we write $f_{\La>t}$ to mean that $f$ has $\La$-weighted vanishing order greater than $t$, i.e. $\nu_\La(f) >t$, or equivalently, $f \in \Msc^+(t; \La)$.
\begin{prop} \label{Prop::r1_nf}
Let $\La = (\la_1, \dots, \la_n)$ be a distinguished weight with $\la_1 =1$, $\la_2 = \cdots = \la_{p+1} =2$ and $\la_j \geq 3$ for $j \geq p+2$. Then there exists a biholomorphic, weight preserving map $\Phi$ such that
\begin{equation} \label{r1_nf}
  \Phi^\ast r_1 (z) = 2 \RE z_1 + \sum_{j=2}^{p+1} |z_j|^2 + 2 \RE \left( \sum_{j=2}^{p+1} z_j P_j (z_{p+2}, \dots, z_n) \right) + Q(z_{p+2},\dots, z_n) + R_{\La>1}(z),
\end{equation}
where $P_j$ and $Q$ contain no pluriharmonic monomials.
\end{prop}

\begin{proof}
Choose a coordinate such that $r_1 \in \Msc(1;\La)$.
Since $\frac{\pa r_1}{\pa z_1}(0) \neq 0$, we can apply a linear change of coordinate
\[
  \ti z_1 = \sum_{k=1}^n \pp{r_1}{z_k}(0) z_k, \quad
  \ti z_j = z_j, \quad 2 \leq j \leq n.
\]
Then we can write for $z$ near the origin
\[
  r_1(z) = 2 \RE(z_1) + \sum_{i,j=2}^{p+1} 2 \RE (a_{ij} z_i z_j) + c_{ij} z_i \ov{z_j} + O(|z|^3) + R_{\La>1}
\]
Note that in the above normal form, any quadratic term involving either the normal variable $z_1$ or a weak variable $z_k$ for $p+2 \leq k \leq n$ cannot have $\La$-degree $1$, and thus must have $\La$-degree $>1$.

Define $\phi^1: w \mapsto z$ by
\[
  z_1 = w_1 - \sum_{i,j=2}^{p+1} a_{ij} w_i w_j , \quad
  z_j = w_j, \quad 2 \leq j \leq n.
\]
It is clear that $(\phi^1)_i \in \Msc(1/\la_i; \La)$. If either $i$ or $j$ does not belong to $\{2, \dots, p+1\}$, set $b_{ij} = \del_{ij}$. Choose a $p \times p$ matrix $B= [b_{ij}]$, $2 \leq i,j \leq p+1$ so that $B^t C \ov B = I$, where $C = [c_{ij}]$, $2 \leq i,j \leq p+1$. Now define a linear map $\phi^2: \zeta \mapsto w$:
\[
w_i = \sum_{j=1}^n b_{ij} \zeta_j, \quad \text{for $j=1,\dots,n$}.
\]
Then $\phi^\ast r_1 := (\phi^1 \circ \phi^2)^\ast r_1$ can be written in the form
\begin{equation} \label{phi_ast_r1}
 \phi^\ast r_1 (\zeta) = 2 \RE \zeta_1 + \sum_{j=2}^{p+1} |\zeta_j|^2 + O(|\zeta|^3) + R_{\La>1}
\end{equation}
for $\zeta$ near the origin. If $\la_i \neq \la_j$, then $i \neq j$ and either $i$ or $j$ is not in $\{2,\dots,p+1\}$, so
\[
  \pp{w_i}{\zeta_j}  = b_{i,j} = \del_{i,j} = 0.
\]
This shows that $\phi^2_i \in \Msc(1/\la_i; \La)$.

By \rp{Prop::wgt_pres}, we have $\phi^\ast r_1 \in \ms M(1;\La)$.
Finally, we eliminate all pluriharmonic monomials in the weight $1$ polynomial $Q$. Denote
\[
 \zeta'=(\zeta_2, \dots, \zeta_{p+1}), \qquad
  \zeta''=(\zeta_{p+2}, \dots, \zeta_n).
\]
Write $s_1 = \phi^\ast r_1$, so that
\[
 s_1 (u) = 2 \RE[\zeta_1 + h_1(\zeta)]
 + g_1(\zeta'')
 + \sum_{j=2}^{p+1}  \Bl |\zeta_j|^2 + 2 \RE \blb \zeta_j \ov{h_j(\zeta)} + \zeta_j g_j(\zeta) \brb \Br  + R_{\La>1}, \quad s_1 \in \Msc(1;\La),
\]
where $h_j$ are holomorphic functions and $g_j$ contain no pure terms. In view of \re{phi_ast_r1},
\begin{equation} \label{hj_gj_deg}
  h_1, g_1 \in O(|\zeta|^3), \quad
  h_j, g_j \in O(|\zeta|^2), \quad 2 \leq j \leq p+1.
\end{equation}
Define a local biholomorphism $\varphi^{-1}: \zeta \mapsto z$ by
\[
  z_j = \zeta_j + h_j(\zeta), \quad 1 \leq k \leq p+1, \qquad
  z_k = \zeta_k, \quad p+2 \leq k \leq n.
\]
Note that
\begin{equation} \label{hj_vord}
h_1 \in \ms M(1;\La), \quad
h_j \in \ms M(1/\la_j; \La)  = \ms M(1/2; \La), \quad 1 \leq j \leq p+1.
\end{equation}
To see this, let
\[
 \all = (\all_1, \all', \all''), \quad
\all' = (\all_2, \dots, \all_{p+1}), \quad
\all'' = (\all_{p+2}, \dots, \all_{n})
\]
be a multi-index with $|\all|_\La < 1/2$. Then $\all_1 = \all'= 0$ and $\all = \all''$. Since $1/2 + |\all|_{\La} < 1$,
we have
\[
  0 = \pa_{\zeta_j} \pa^\all_{\zeta''} (\zeta_j h_j(\zeta)) (0) = \pa^\all_{\zeta''} h_j(\zeta) (0), \quad |\all|_\La < 1/2.
\]
This proves \re{hj_vord}. By \rp{Prop::wgt_pres}, we have $\var^\ast s_1 \in \Msc(1;\La)$.

We now compute
\begin{align*}
  |\zeta_j|^2 = |z_j - h_j(\zeta)|^2 = |z_j|^2 + |h_j(\zeta)|^2 - 2 \RE[z_j \ov{h_j(\zeta)}],
\end{align*}
and
\begin{align*}
  2 \RE[\zeta_j \ov{h_j(\zeta)}]
&= \zeta_j \ov{h_j(\zeta)} + \ov{\zeta_j} h_j(\zeta)
= [z_j - h_j(\zeta)] \ov{h_j(\zeta)}+ \ov{[z_j-h_j(\zeta)]} h_j(\zeta)
\\ &= 2 \RE[z_j \ov{h_j(\zeta)}] - 2|h_j(\zeta)|^2.
\end{align*}
Hence
\[
 |\zeta_j|^2 + 2 \RE[\zeta_j \ov{h_j(\zeta)}]
 = |z_j|^2 - |h_j(\zeta)|^2.
\]
Note the functions
\[
  \ti g_j(z):= g_j \circ \var(z),
  \quad
  |\ti h_j(z)|^2 := |h_j \circ \var|^2(z)
\]
contain no pure terms. It follows that
\begin{align*}
\var^\ast s_1(z)
= 2 \RE z_1 + \sum_{j=2}^{p+1} \Bl |z_j|^2 \Br + Q(z) + R_{\La>1},
\end{align*}
where
\[
  Q(z) := \ti g_1(z) + \sum_{j=2}^{p+1} 2\RE \blb z_j  \ti g_j(z) - \ti h_j (z) \ti g_j(z) \brb - |\ti h_j(z)|^2
\]
contains no pure terms.
We note that in particular, any monomial in $Q$ depending only on the weak variables $z''$ is not pluriharmonic. To complete our normal form, we need to show that $Q$ contains no monomials of the form
\begin{equation} \label{zj_f_form}
 z_j f(z), \quad \La \bl z_j f(z) \br = 1, \quad \text{$f$ is anti-holomorphic}, \quad j =2, \dots, p+1.
\end{equation}
We make the following observations:
\begin{enumerate}
\item This is clear for any monomials in $z_j \ti g_j(z)$;
\item
 If a monomial of the form $z_j f$ is in $\ti h_j \ti g_j$, then $z_j$ must come from $\ti h_j$. Since $\ti g_j$ contains no pure terms, $f$ cannot be pluriharmonic.
 \item
Suppose a monomial of the form $z_j f$ is in $|\ti h_j|^2$. Since $h_j \in O(|z|^2)$, $f$ must contain factors from both $h_j$ and $\ti h_j$, and thus $f$ is not pluriharmonic.
 \item
No monomial in $\ti g_1$ can take the form \re{zj_f_form}. Indeed, $\ti g_1(z) = g_1(\var (z))$. Since $g_1$ depends only $\zeta'' = z''$, $\ti g_1$ depends only on $z''$.
\end{enumerate}
Combining all the facts, we can find a weight-preserving local biholomorphism $\Phi$ such that
$\ti r_1 := r_1 \circ \Phi$ takes the form
\[
 \ti r_1(z) =  2 \RE z_1 + \sum_{j=2}^{p+1} |z_j|^2 + 2\RE[z_j P_j(w, \ov w)] + Q(w,\ov w) + R_{\La>1},
 \quad \ti r_1 \in \Msc(1; \La),
\]
where $P_j$ and $Q$ are polynomials of the weak variables $w = (z_{p+2}, \dots, z_n)$ with no pluriharmonic terms.
\end{proof}
\begin{prop} \label{Prop::P_glb_psh}
Let $r_1$ be a defining function of a pseudoconvex domain near $0$. Denote $z' = (z_2, \dots, z_n)$ and write $r_1$ in the form
\[
  r_1(z) = 2 \RE z_1 + P(z', \ov z') + R_{\La>1}(z),
\]
where
\[
 \La = (1, \la_2, \dots, \la_n), \quad 2 \leq \la_2 \leq \cdots \leq \la_n < \infty,
\]
and $P$ consists of all the monomials of $\La$-weighted order $1$. Then $P$ is a globally plurisubharmonic function in $\C^{n-1}$.
\end{prop}
\begin{proof}
We will prove
\begin{equation} \label{P_psh}
 \sum_{j,k=2}^n P_{z_j \ov z_k} \xi_j \ov{\xi_k} \geq 0, \quad \text{for every $\xi \in \C^{n-1}$}.
\end{equation}
For $t>0$, consider the anisotropic dilation
\[
  \del_t(z) = (tz_1, t^{\frac{1}{\la_2}} z_2, \dots, t^{\frac{1}{\la_n}} z_n).
\]
By weighted homogeneity,
\[
  r_t(w):= t^{-1} r_1(\del_t w)
 = 2 \RE w_1 + P(w', \ov{w'}) + t^{-1} R (\del_t w).
\]
Thus,
\begin{equation} \label{r_t_C2_cvg}
  r_t \ra r_0:= 2 \RE w_1 + P(w',\ov{w'}) \quad \text{in $C^2_\loc(\C^n)$}.
\end{equation}
Now fix arbitrary
\[
  \zeta = (\zeta_2, \dots, \zeta_n),  \quad
  \xi = (\xi_2, \dots, \xi_n) \in \C^{n-1}.
\]
The point
\[
  q = \left( -\yh P(\zeta, \ov \zeta), \zeta \right)
\]
lies on $\{ r_0 = 0 \}$.
Since $\pp{r_0}{\RE w_1} = 2$, convergence gives nearby points
\[
  q_t = q + (s_t, 0, \dots, 0), \quad s_t \in \R, \quad s_t \to 0, \quad r_t(q_t) = 0.
\]
Indeed, along this real normal line, the derivative of $r_t$ converges uniformly to $2$, while $r_t(q) \to 0$.
At $q_t$, define
\[
  V_t = - \frac{\sum_{j=2}^n (r_t)_{w_j}(q_t) \xi_j }{(r_t)_{w_1}(q_t)} \pp{}{w_1} + \sum_{j=2}^n \xi_j \pp{}{w_j}.
\]
$V_t$ satisfies $\pa r_t(q_t)(V_t) = 0$. Hence $V_t$ is a complex tangent vector to the rescaled boundary. The corresponding point $\del_t q_t$ lies on the original boundary and tends to $0$. Moreover,
\[
  \pa r_1(\del_t q_t)(D \del_t V_t) = t \pa r_t(q_t) (V_t) = 0.
\]
Pseudoconvexity of $r_1$ at $\del_t q_t$ thus implies
\begin{equation} \label{rt_Levi_form}
  0 \leq t^{-1} \Lc_{r_1} (\del_t q_t; D \del_t V_t) = \Lc_{r_t} (q_t; V_t).
\end{equation}
By \re{r_t_C2_cvg},
\[
  V_t \to V_0 = \sum_{j=2}^n \xi_j \pp{}{w_j} - \left(\sum_{j=2}^n P_{w_j} \xi_j \right) \pp{}{w_1}.
\]
Passing to the limit in \re{rt_Levi_form} gives
\[
  \Lc_{r_0}(q; V_0) \geq 0.
\]
Finally, since every mixed second derivative involving $w_1$ or $\ov w_1$ vanishes,
\[
  \Lc_{r_0}(q; V_0) = \sum_{j,k=2}^n P_{z_j \ov z_k} \xi_j \ov{\xi_k}.
\]
This proves \re{P_psh}. Note that the estimate holds globally for arbitrary $\zeta$. For every fixed $\zeta$, however large, $\del_t q_t \to 0$ where the pseudoconvexity assumption of the original boundary applies.
\end{proof}

\begin{prop} \label{Prop::no_wgt1}
  In the normal form \re{r1_nf}, there does not exist a weight $1$ term involving both the strong and weak variables, in other words, no term of the form
  \[
    \RE \left[ z_j \prod_{l=p+2}^{n} \hat z_l^{b_l} \right], \quad j = 2, \dots, p+1 \quad \text{with} \quad
    \yh + \sum_{l=p+2}^n \frac{b_l}{\la_l} = 1.
  \]
\end{prop}
\begin{proof}
  Let $P$ denote the weight $1$ polynomial. We can write
  \[
    P(z') = \sum_{j=2}^{p+1} |z_j|^2 + 2 \sum_{j=2}^{p+1} \RE[z_j F_j(w,\ov w)] + G(w,\ov w), \quad w = (z_{p+2}, \dots, z_n).
  \]
  By \rp{Prop::P_glb_psh}, $P$ is a globally plurisubharmonic polynomial. Fix $w$ and a vector $v$ in the weak $w$ variables. Evaluate the Levi form in the direction $V= (0,\dots, 0, v)$, so there is no $\mb{z} = (z_2, \dots, z_{p+1})$-component.
  Since
  \[
    2 \RE[z_j F_j] = z_j F_j + \ov{z_j} \ov F_j,
  \]
  we obtain
  \[
    \Ls_P ((\mathbf{z},w); (\0,v)) =  \Ls_G (w; v) + \sum_{j=2}^{p+1} z_j \Ls_{F_j} (w; v) + \ov{z_j} \ov{\Ls_{F_j} (w; v)}.
  \]
  Set
  \[
    A_j(w,v) = \Ls_{F_j} (w; v) = \sum_{p+2 \leq k,l \leq n} \frac{\pa^2 F_j}{\pa w_k \pa \ov w_l} (w) v_k \ov{v_l}.
  \]
  Then
  \[
   \Ls_P ((\mathbf{z},w); (\0,v)) = \Ls_G (w; v) +
   2 \sum_{j=2}^{p+1} \RE[z_j A_j(w,v)].
  \]
  Plurisubharmonicity requires that
  \[
    \Ls_G (w; v) + 2 \sum_{j=2}^{p+1} \RE[z_j A_j(w,v)] \geq 0
  \]
  for every $(z_2, \dots, z_{p+1}) \in \C^p$. Fix $j_0$ and suppose $A_{j_0} (w,v) \neq 0$. Choose
  \[
    z_{j_0} = -t \frac{\ov{A_{j_0} (w,v)}}{|A_{j_0} (w,v)|}, \quad t>0, \quad z_j = 0, \; \text{for $j \neq j_0$}.
  \]
  Then
  \[
    \RE[z_{j_0} A_{j_0}(w,v)] = -t |A_{j_0} (w,v)|,
  \]
  and thus
 \[
   \Ls_P ((\mathbf{z},w); (\0,v)) = \Ls_G (w; v) -t |A_{j_0} (w,v)|.
 \]
 For large $t$, this is negative, contradicting plurisubharmonicity. Thus
 \[
   A_{j_0}(w,v) = \sum_{p+2 \leq k,l \leq n} \frac{\pa^2 F_{j_0}}{\pa w_k \pa \ov w_l} (w) v_k \ov{v_l} = 0 \quad \text{for every $w$ and $v$}.
 \]
 By polarization,
 \[
 \frac{\pa^2 F_{j_0}}{\pa w_k \pa \ov w_l} (w) =0 \quad \text{for all $p+2 \leq k,l \leq n $}.
\]
Equivalently, $\pa \db F_{j_0} = 0$ and $F_{j_0}$ is pluriharmonic. As $j_0$ is arbitrary, this shows that $F_j$ is pluriharmonic for all $2 \leq j \leq p+1$. But by construction, $F_j$ contains no pluriharmonic monomials. Hence $F_j$ must be zero.
\end{proof}
\begin{cor} \label{Cor::r1_nf_s-w}
Let $\La = (\la_1, \dots, \la_n)$ be a distinguished weight with $\la_1 =1$, $\la_2 = \cdots \la_{p+1} =2$ and $\la_j \geq 3$ for $j \geq p+2$. Suppose $r_1 \in \Msc(1;\La)$. Then $r_1$ has the normal form
\[
 r_1(z) = 2 \RE z_1 + \sum_{j=2}^{p+1} |z_j|^2 + Q(w, \ov w) + R_{\La>1}(z), \quad w = (z_{p+2}, \dots, z_n),
\]
where $Q$ is a globally plurisubharmonic function of weighted order $1$ with no pluriharmonic terms.
\end{cor}
\begin{proof}
 The result follows immediately from \rp{Prop::r1_nf}, \rp{Prop::P_glb_psh} and \rp{Prop::no_wgt1}
\end{proof}
The result below assumes that $r_1$ takes the normal form with respect to the Catlin multitype, in other words, $r_1 \in \Msc(1; \Mf)$.
\begin{prop} \label{Prop::p+2_block_term}
 Let $\Mf = (\mf_1, \dots \mf _n)$ be the Catlin multitype at $0$. Assume that $r_1$ takes the normal form \re{r1_nf}, and suppose $\mf _{p+2} = \cdots = \mf _k < \mf _{k+1} \leq \cdots \leq \mf _n$. Then
\[
  Q(z_{p+2}, \cdots z_k, 0, \dots, 0) \not\equiv 0.
\]
In other words, $r_1$ contains at least one monomial of weight $1$ in the equal weight block $z_{p+2}, \ov z_{p+2}$, $\dots, z_k, \ov z_k$.
\end{prop}
\begin{proof}
Seeking contradiction, suppose
\begin{equation} \label{no_wgt_1_p+2_block}
    Q(z_{p+2}, \cdots z_k, 0, \dots, 0) \equiv 0.
\end{equation}

Let
\[
   d = \lfloor \mf _{p+2} \rfloor + 1.
\]
We will show that
\[
  \Mf' = (1, 2, \dots, 2, d, \dots, d)
\]
is a distinguished weight.

Consider any non-zero monomial in $r_1$ involving no $z_1, \ov z_1$. Let $s$ be the total degree in the strong variables $z_2, \dots, z_{p+1}$.
Let $b_k$ be its total degree in $z_k$ and $\ov z_k$. \par\smallskip\noindent
\textit{Case 1:} $s =0$.
Since $\mf _{p+2} < \mf _{k}$, for some $k>p+2$, we have
\[
 \frac{\sum_{l=p+2}^n b_l}{\mf _{p+2}}
 \geq \sum_{l=p+2}^n \frac{b_l}{\mf _l}
 \geq 1, \quad \text{or}
 \quad \sum_{l=p+2}^n b_l \geq \mf _{p+2}.
\]
Here, equality holds if and only if
\[
  b_l =0 \quad \forall \; l >k, \quad \text{and} \quad
  \sum_{l=p+2}^k \frac{b_l}{\mf _l}
 = 1.
\]
But this is not possible because of \re{no_wgt_1_p+2_block}. Hence $\sum_{l=p+2}^n b_l > \mf _{p+2}$. Since $b_l$ are integers, one must have
\[
  \sum_{l=p+2}^n b_l \geq d= \lfloor \mf _{p+2} \rfloor + 1, \quad \text{or}
  \quad \sum_{l=p+2}^n  \frac{b_l}{d} \geq 1.
\]
\par\smallskip\noindent \textit{Case 2:} $s=1$.
By \rp{Prop::no_wgt1}, any monomial involving exactly one strong variable must have weight strictly larger than $1$. Thus,
\[
  \frac{1}{2} + \frac{\sum_{l=p+2}^n b_l}{\mf _{p+2}} \geq \yh + \sum_{l=p+2}^n \frac{b_l}{\mf _l} > 1,
\]
which implies that
\[
  2 \sum_{l=p+2}^n b_l > \mf _{p+2}.
\]
The left-hand-side is an integer, so $2 \sum_{l=p+2}^n b_l \geq d$. Consequently,
\[
  \frac{1}{\mf _\all} + \frac{\sum_{l=p+2}^n b_l}{d}
  \geq \yh + \yh =1, \quad 2 \leq \all \leq p+1.
\]
\par\smallskip\noindent \textit{Case 3:} $s \geq 2$.
In this case the weight is always greater than $1$.
\[
  \frac{s}{2} + \frac{\sum_{l=p+2}^n b_l}{d}
  \geq 1.
\]
The above estimates show that $\Mf'$ is a distinguished weight that is strictly larger than $\Mf$, which is a contradiction.
\end{proof}
\begin{cor} \label{Cor::z_p+2_term}
 By another weight-preserving holomorphic change of variable in the equal weight block, we may assume that $r_1$ contains at least one monomial in $z_{p+2}, \ov z_{p+2}$ of weight $1$.
\end{cor}
\begin{proof}
  By the last proposition, there exists a point $v = (v_{p+2}, \dots, \dots, v_k)$ such that
\[
  \xi_{p+2} \neq 0, \quad
  Q(\xi_{p+2}, \dots, \xi_k, 0, \dots, 0) \neq 0.
\]
Consider the weight-preserving, linear change of coordinate:
\[
 \ti z_{\all}= z_\all
 - \frac{\xi_\all}{\xi_{p+2}} z_{p+2}, \quad \all = p+3, \dots,k,
 \qquad \ti z_\beta = z_\beta, \quad \text{for any other $\beta$}.
\]
Let $\wti Q(\ti z) = Q(z)$. Then
\[
  \wti Q (\xi_{p+2}, 0, \dots, 0)
  = Q(\xi_{p+2}, \dots, \xi_k, 0, \dots, 0) \neq 0.
\]
Hence, after a weight-preserving change of coordinates, we may assume that $r_1$ contains at least one monomial of weight \(1\) involving only \(z_{p+2}\) and \(\overline z_{p+2}\).
\end{proof}
\begin{prop} \label{Prop::la_p+2_even}
Let $M$ be a $C^\infty$-smooth pseudoconvex hypersurface with finite Catlin
multitype at $0 \in M$:
\[
\Mf =
\left(
1,\underbrace{2,\ldots,2}_{p},
\underbrace{A,\ldots,A}_{k-p-1},
\mf_{k+1},\ldots,\mf_n
\right),
\]
where $A>2$ and, if $k<n$,
\[
A<\mf_{k+1}\leq\cdots\leq \mf_n<\infty.
\]
Then $A$ is an even integer. In particular,
\[
\mf_{p+2}=\cdots=\mf_k
\in\{4,6,8,\ldots\}.
\]
\end{prop}
\begin{proof}
Write
\[
\hat z =(z_2,\ldots,z_{p+1}),\qquad
w' =(z_{p+2},\ldots,z_k),\qquad
w'' =(z_{k+1},\ldots,z_n).
\]
In coordinates adapted to the multitype, write the defining function as
\begin{equation}\label{eq:defining-function}
r_1
=
2\operatorname{Re}z_1+P(\hat z, w', w'') + R_{\La>1},
\end{equation}
where $P$ is the full weighted homogeneous polynomial of weight $1$.
By \rp{Prop::P_glb_psh}, $P$ is globally plurisubharmonic.

First, $A$ is an integer. Indeed, admissibility of $\Lambda$ at
index $p+2$ gives nonnegative integers $a_1,\ldots,a_{p+2}$, with
$a_{p+2}>0$, such that
\[
a_1+\frac12\sum_{j=2}^{p+1}a_j+\frac{a_{p+2}}{A}=1.
\]
Since $a_{p+2}/A>0$, necessarily $a_1=0$ and
\[
\sum_{j=2}^{p+1}a_j\in\{0,1\}.
\]
Consequently,
\[
A=a_{p+2}
\qquad\text{or}\qquad
A=2a_{p+2},
\]
and hence $A\in\mathbb N$.

In view of the earlier normalization, we may assume that $P$
contains no purely holomorphic or antiholomorphic monomials.

Suppose, toward a contradiction, that $A$ is odd.
Restrict $P$ to the entire equal-weight block:
\begin{equation}\label{eq:block-restriction}
f(w', \bar w'):= P(0,w',0).
\end{equation}
The polynomial $f$ is plurisubharmonic.
Let
\[
 H_f(w') = \left(f_{w_i' \bar w_j'}(w') \right)_{i,j}
\]
be its complex Hessian. Since its entries are homogeneous of degree
$A-2$, which is odd,
\[
 H_f(-w') = -H_f(w').
\]
Both $H_f(w)$ and $H_f(-w)$ are positive semidefinite.
It follows that $H_f \equiv 0$, so $f$ is pluriharmonic.
But we had assumed that $f$ has no purely holomorphic or antiholomorphic monomials. Hence
\begin{equation}\label{eq:q-zero}
f \equiv 0.
\end{equation}
This contradicts with \rp{Prop::p+2_block_term}.
\end{proof}

\section{Construction of the vector fields}
All the results in this section apply to any distinguished weight, and in particular to Catlin's multitype $\Mf$ in the case $\Mf<\infty$. Following the procedures in the last section, we assume that $r_1$ takes the following normal form where the coordinates are adapted to a distinguished weight $\La = (\la_1, \dots, \la_n)$ at $0$.
\[
  r_1(z) = 2 \RE z_1 + \sum_{j=2}^{p+1} |z_j|^2 + Q_{\La=1}(w, \ov w) + R_{\La>1}(z), \quad w = (z_{p+2}, \dots, z_n),
\]
We write $\om_\all = \la_\all^{-1}$.

Near $0$, the bundle $\Ts^{1,0}$ has local basis $\{ V_\all \}_{\all =2}^n$, given by
\[
  V_\all = \pp{}{z_\all} - \pp{r_1}{z_\all} \left( \pp{r_1}{z_1} \right)^{-1} \pp{}{z_1}.
\]

We now modify the vector fields to make them orthogonal with respect to the Levi form.
Let $[A(z)]_{\all,\ov \beta} = \Ls r(V_\all, \ov {V_\beta})$ be the tangential Levi matrix. Then we have
\begin{equation} \label{tan_levi_mtrx}
[A]_{\all \ov \beta} = \sum_{i,j=1}^n \frac{\pa^2 r }{\pa z_i \pa \ov z_j} (V_\all)_i (\ov{V_\beta})_j
= \frac{\pa^2 r }{\pa z_\all \pa \ov z_\beta}
- \frac{r_{z_\all}}{r_{z_1}} \frac{\pa^2 r}{\pa z_1 \pa \ov z_\beta}
- \frac{r_{\ov z_\beta}}{r_{\ov z_1}} \frac{\pa^2 r}{\pa z_\all \pa \ov z_1}
+ \frac{r_{z_\all} r_{\ov z_\beta}}{|r_{z_1}|^2} \frac{\pa^2 r}{\pa z_1 \pa \ov z_1}.
\end{equation}
At $z =0$, we have
\[
  A(0) = \left[ \frac{\pa^2 r_1 }{\pa z_\all \pa \ov z_\beta} (0) \right]_{2 \leq \all, \beta \leq n}
  = \begin{pmatrix}
 \begin{array}{c|c}
I_{p \times p} & 0 \\ \hline
0 & 0
\end{array}
  \end{pmatrix}
\]
Write $A$ as
\[
  A(z) =
 \begin{pmatrix}
  B_{p \times p}  & E_{p \times (n-1-p)} \\
  E^\ast_{(n-1-p) \times p} & C_{(n-1-p) \times (n-1-p)}
 \end{pmatrix},
\]
Since $B(0)$ is positive definite, $B^{-1}$ is smooth near $0$. Choose
\begin{equation} \label{bl_diag_U}
 U(z) =
 \begin{pmatrix}
  I_p & 0 \\
  F(z) & I_{n-1-p}
 \end{pmatrix}, \quad F(z) = - E(z)^\ast B(z)^{-1}.
\end{equation}
A direct computation gives
\[
  UAU^\ast =
  \begin{pmatrix}
  B & 0 \\
  0 & D
 \end{pmatrix}, \quad D = C - E^\ast B^{-1} E.
\]
We have the following estimate for the entries of the submatrix $D$:
\begin{lemma} \label{Lem::norm_Levi_wk_bl_est}
Let $p+2 \leq \all,\beta \leq n$. We have
\[
  D_{\all \ov \beta} \in \Msc \left(1- \om_\all - \om_\beta; \La \right).
\]
\end{lemma}
\begin{proof}
 In view of \re{tan_levi_mtrx} and \rp{Prop::Msc} we get
\[
 C_{\all \ov \beta} \in \Msc \left( 1- \om_\all - \om_\beta; \La \right),
 \qquad
E_{j \all} \in \Msc^+ \left( 1/2 - \om_\all; \La \right).
\]
Expanding the correction term
\[
  \blb E^\ast B^{-1} E \brb_{\all \ov \beta}
  = \sum_{j,k=2}^{p+1} \ov{E_{j \ov \all}} (B^{-1})_{jk} E_{k \ov \beta}
\]
Applying \rp{Prop::Msc} to
\[
  E_{j,\ov \all} \in
  \Msc^+(1/2 - \om_\all; \La), \qquad  E_{k,\ov \beta} \in
  \Msc^+(1/2 - \om_\beta; \La),
\]
we get $\blb E^\ast B^{-1} E \brb_{\all \ov \beta} \in  \Msc^+(1 - \om_\all - \om_\beta)$.
\end{proof}

Note that $ U(0) = I_{n-1}$, $U_{ii}= 1$ for $1 \leq i \leq n$, and we write
\[
 U_{\all j}(z) = O_\all^j(z), \quad O_\all^j(0) = 0,
 \quad p+2 \leq \all \leq n, \quad 2 \leq j \leq p+1.
\]

We define the normalized complex tangential vector as
\begin{equation} \label{tiV_def}
 \wti V_i = \sum_{j=2}^n U_{ij} V_j,
 \qquad V_j = \pp{}{z_j} - \pp{r_1}{z_j} \left( \pp{r_1}{z_1} \right)^{-1} \pp{}{z_1}.
\end{equation}
In view of \re{bl_diag_U}, we have
\begin{equation} \label{wti_V_expan}
 \wti V_j = V_j, \quad 2 \leq j \leq p+1, \qquad
  \wti V_\all = V_\all + \sum_{j=2}^{p+1} O_\all^j V_j,
  \quad p+2 \leq \all \leq n.
\end{equation}
\begin{prop}
The following are true near $0$.
\begin{enumerate}[(i)]
\item
The $p \times p$ matrix
$[\Ls r (\wti V_i, \wti V_j)]_{2 \leq i,j \leq p+1}$ is non-singular.
\item
For each $\all = p+2, \dots, n$,
\begin{equation} \label{tiV_st_wk_ortho}
 \Ls r (\wti V_\all, \wti V_j) = 0, \quad j = 2 \dots, p+1.
\end{equation}
\end{enumerate}
\end{prop}
\begin{proof}
\begin{align*}
 \Ls r (\wti V_\all, \wti V_j)
 &=  \Ls r \left( \sum_{k=2}^n U_\all^k V_k, \sum_{l=2}^n \ov {U_j^l} \ov{V_l} \right)
 = \sum_{k,l=2}^n U_\all^k \ov{U_j^l}  \Ls r (V_k, \ov{V_l})
 \\ &= \sum_{k,l=2}^n U_\all^k A_{k \ov l} \ov{U_j^l}  = [UAU^\ast]_{\all j}.
\end{align*}
At $0$, the submatrix $[UAU^\ast]_{2 \leq i,j \leq p+1} = I_{p \times p}$, so it is non-singular near $0$.
Since $UAU^\ast$ is block diagonal, the last quantity is $0$ for $\all \in \{p+2, \dots, n\}$.
\end{proof}
\begin{lemma}
Suppose $r$ is a local defining function of a smooth pseudoconvex hypersurface near $0$, and the Levi form of $r$ has rank $p$ at $0$. Let $A$ be the Levi matrix in the basis $\{ V_j \}_{j=2}^n$, and $U$ be its block diagonalizing matrix given by \re{bl_diag_U}. Set $ \wti V_i = \sum_{j=2}^n U_{ij} V_j$. Then for $p+2 \leq i \leq n$, $\wti V_i$ has the following form.
\begin{equation} \label{til_Vi_exp}
   \wti V_i = \pp{}{z_i} - \Blb \frac{r_{z_i}}{r_{z_1}} + \sum_{2 \leq j \leq p+1} O^j_i (z) \frac{r_{z_j}}{r_{z_1}} \Brb \pp{}{z_1} + \sum_{2 \leq j \leq p+1} O^j_i (z) \pp{}{z_j}.
\end{equation}
\end{lemma}
\begin{proof}
This follows straight from the definition of $V_j$.
\end{proof}
We now derive an estimate for the vanishing order of the off-diagonal entries of $U^j_{\all} = O^j_\all$.
\begin{lemma} \label{Lem::O^j_all_vord}
  Let $\all \in \{p+2, \dots, n \}$. Then
\[
  O^j_\all \in \Msc^+ \left(\yh - \frac{1}{\la_\all}; \La \right), \quad j = 2, \dots, p+1.
\]
\end{lemma}
\begin{proof}
 Note the identity
 \[
   O^j_\all = U^j_\all = - \blb E^\ast B^{-1} \brb^j_\all = - \sum_{k=2}^{p+1} \blb E^\ast \brb^k_\all \blb B^{-1} \brb_{k}^j.
 \]
But we know that $\blb E^\ast \brb^k_\all = \Ls r(V_\all, \ov{V_k})$, with vanishing order
\[
  \nu_\La \left( \frac{\pa^2 r}{\pa z_\all \pa \ov z_k}\right) > \yh - \frac{1}{\la_\all}.
\]
Here we note that the strict inequality is a consequence of \rp{Prop::no_wgt1}, since any monomial involving both the strong and weak variables must have weight greater than $1$.
\end{proof}
\begin{lemma} \label{Lem::z1_coef_vord}
The following statements are true.
\begin{enumerate}[(i)]
\item\label{item:normal-coefficient}
Assume that $M$ has rank $p \leq n-2$ at $0$. For $p+2 \leq \all \leq n$, let $b_\all^1$ be the coefficient of $\pp{}{z_1}$ in $\wti V_\all$, given by
\[
  b^1_\all = u^{-1} \bblb - \pp{r_1}{z_{\all}} - \sum_{2 \leq j \leq p+1} O^j_\all (z) \pp{r_1}{z_j} \bbrb, \quad u(0) \neq 0.
\]
Then
\[
  b^1_\all \in
  \Msc\left( 1 - \frac{1}{\la_\all}; \La \right).
\]
\item\label{item:strong-coefficient}
Assume that $M$ has rank $p \leq n-2$ at $0$.
For $p+2 \leq \all \leq n$ and $2 \leq j \leq p+1$, let $b_\all^j$ be the coefficient of $\pp{}{z_j}$ in $\wti V_\all$.
Then
\[
  b_\all^j \in \Msc^+ \left( \yh - \frac{1}{\la_\all}; \La \right).
\]
\end{enumerate}
\end{lemma}
\begin{proof}
(i)
The vanishing order of $e_\all$ is given by that of
\[
 \pp{r_1}{z_\all} + \sum_{2 \leq j \leq p+1} O^j_\all \pp{r_1}{z_j}.
\]
The first term is clearly in
$\Msc(1-\frac{1}{\la_\all}; \La)$. For the second term, we note that by \rl{Lem::O^j_all_vord}
\[
  O^j_n \in \Msc^+ \left( \yh-\frac{1}{\la_\all}; \La \right), \quad \frac{\pa r_1}{\pa z_j} = \Msc \left( \yh; \La \right), \quad 2 \leq j \leq p+1.
\]
The estimate then follows from \rp{Prop::Msc}~\ref{item:weighted-product}.
\par\smallskip
\noindent (ii)
The result follows immediately from \rl{Lem::O^j_all_vord}.
\end{proof}
\begin{lemma} \label{Lem::pa_rk_lin_ind}
  Let $\Bs_\nu = \{ r_1, r_{p+2}, \dots, r_\nu; L_2,\dots, L_\nu\}$ be a boundary system of rank $p$ and codimension $n-\nu$ defined near the origin in $\C^n$. Then the differentials at the origin
\[
  \pa r_i(0) = \sum_{j=1}^n a_i^j d z_j, \quad k =p+2, \dots, \nu,
\]
are linearly independent.
\end{lemma}
\begin{proof}
  This follows from
\[
   \left[\pa r_i \bl L^{[j]} \br \right]_{p+2 \leq i,j \leq \nu}
   = \left[ \pp{r_i}{z_k}\right]_{\substack{p+2 \leq i \leq \nu \\ 1 \leq k \leq n} } \left[ \bl L^{[j]} \br_k \right]_{\substack{1 \leq k \leq n \\ p +2 \leq j \leq \nu}}.
\]
the fact that $ \left[\pa r_i \bl L^{[j]} \br \right]_{p+2 \leq i,j \leq \nu} (0)$ is upper triangular.
\end{proof}

We now show that the estimates are independent of the initial choice of the Levi non-degenerate frame
$\{ V_i \}_{i=1}^{p+1}$. Write $\om_\all = \la_\all^{-1}$.
\begin{prop} \label{Prop::alt_compl_basis}
 For an arbitrary strong frame $\Hc = (X_1, \dots, X_p)$ such that $\Lc(\Hc, \ov \Hc)(0)$ is invertible, let
\[
  E_{\Hc} = \{ L \in T^{1,0} M: \Lc_r(L, \ov X_i) \equiv 0, \; 2 \leq i \leq p+1 \}
\]
be its orthogonal subbundle in $T^{1,0}M$. Then there exists a basis of $E_{\Hc}$, $\{ Y_{p+2}, \dots, Y_n \}$ of the form
\[
  Y_\all = V_\all + \sum_{j=2}^{p+1} h_{\all j} V_j, \qquad h_{\all j}
  \in \Msc^+ \left( \yh - \frac{1}{\la_\all} \right).
\]
The coefficients $b_l$ of $\pp{}{z_l}$ in $Y_\all$ satisfy the estimates
\begin{equation} \label{Yall_coeff_est}
b_j \in \Msc^+ \left( \yh - \frac{1}{\la_\all}; \La \right), \quad 2 \leq j \leq p+1; \qquad
  b_1 \in \Msc\left( 1 - \frac{1}{\la_{\all}}; \La \right).
\end{equation}
\end{prop}
\begin{proof}
First, we observe that by \re{bl_diag_U}, the particular vector fields $\wti V_i$ differ only from $V_i$ in the weak blocks: $\wti V_j  = \wti V_j$ for $2 \leq j \leq p+1$.
Let
\[
  S = (V_2, \dots, V_{p+1})^t,
  \qquad
  W = (\wti V_{p+2}, \dots, \wti V_n)^t.
\]
Their Levi matrix has the block form
\[
  \Lc(S,W) = \begin{pmatrix}
      B & 0
      \\
      0 & D
  \end{pmatrix},
  \quad B(0) >0, \quad D(0) = 0.
\]
Fix an arbitrary strong frame $H = (X_2, \dots, X_p)$ such that $\Lc(H, \ov H)(0)$ is invertible.
Since $(S,W)$ spans $T^{1,0}M$, we can write
\[
  H = AS + CW.
\]
At $0$,
\[
  \Lc(H, \ov H) (0) = A(0) B(0) A(0)^\ast.
\]
Its non-degeneracy implies that $A(0)$ is invertible.
By changing basis within the same strong subbundle, we may replace $H$ by
\[
  H' = A^{-1} H = S + G W, \quad G = A^{-1}C.
\]
Define
\begin{equation} \label{weak_blk_corr2}
  Y = W - D G^\ast B^{-1} S
\end{equation}
Hence $(H',Y)$ is a local frame for
$T^{1,0} M$ and
\[
  \Lc(Y, \ov{H'})
  = D G^\ast - D G^\ast B^{-1} B = 0.
\]
Since $H$ and $H'$ spans the same subbundle, $Y$ is the Levi-orthogonal frame for $H$ as well.

Recall from \re{wti_V_expan} that $W_\all = \wti V_{\all}$ has the form
\begin{equation} \label{weak_blk_corr1}
 W_\all = V_\all + \sum_{j=2}^{p+1} O^j_\all V_j, \quad \all = p+2, \dots, n.
\end{equation}
By \rl{Lem::O^j_all_vord},
\begin{equation}
O^j_\all \in \Msc^+ \left( \yh - \om_\all \right).
\end{equation}
We show that the coefficient of $\pp{}{z_j}$ in $Y_\all$ satisfies the same estimates as $W_\all = \wti V_\all$. By \rl{Lem::norm_Levi_wk_bl_est},
\[
  D_{\all \ov \beta} \in \Msc (1 - \om_\all - \om_\beta), \quad \all,\beta \geq p+2.
\]
Since every weak weight satisfies
$\om_\beta<1/2$, and $G^\ast B^{-1}$ is smooth,
\[
 \blb DG^\ast B^{-1} \brb_{\all \ov j} \in \Msc^+ \left( \yh - \om_\all \right), \quad \all,\beta \geq p+2.
\]
By \re{weak_blk_corr1} and \re{weak_blk_corr2}, we can write the new weak vector field as
\[
  Y_\all = V_\all + \sum_{j=2}^{p+1} h_\all^j  V_j, \qquad h_\all^j
  \in \Msc^+ \left( \yh - \frac{1}{\la_\all} \right).
\]
The coefficient of $\pp{}{z_j}$ in $Y_\all$ is $h_\all^j $ and the $\pp{}{z_1}$ coefficient is
\[
  - \frac{r_{z_\all} + \sum_{j=2}^{p+1} h_\all^j  r_{z_j}}{r_{z_1}} \in \Msc \left(1-\frac{1}{\la_\all} \right).
\]
These estimates are identical to the ones for the coefficient of $\pp{}{z_j}$ in $\wti V_\all$ in \rl{Lem::z1_coef_vord}.
\end{proof}

\section{Normalizing \texorpdfstring{$r_{n-1}$}{r\_(n-1)}}
In this subsection, we make a further normalization of the defining function, in the case the Levi rank is $n-3$. The coordinate function $r_{n-1}$ under this new coordinate will take the form
\[
  r_{n-1}(z) = 2 \RE z_{n-1} + g(z), \quad g \in \Msc^+ (1/\la_{n-1}; \La).
\]
As before, we denote a distinguished weight by
\[
  \La = (\la_1, \dots, \la_n).
\]
\begin{prop} \label{Prop::brak_norm_comp}
Let $L$ be a tangential vector field of the form
\[
  L = \sum_{l=1}^n b_l \pp{}{z_l},
\]
then
\[
\pa r_1 \left( \blb L, \ov{L} \brb \right)
= \sum_{1 \leq k,l \leq n} b_k \ov{b_l} \frac{\pa^2 r_1}{\pa z_k \pa \ov z_l}.
\]
\end{prop}
\begin{proof}
The commutator is
\[
  [L, \ov L]
  = \sum_l L(\ov b_l) \pp{}{z_l}
  - \sum_k \ov L (b_k) \pp{}{z_k}.
\]
It follows that
\begin{equation} \label{pa_r1_comm}
\pa r_1 \left( [L, \ov L] \right)
  =  - \sum_k \ov L (b_k) \pp{r_1}{z_k}
  = - \sum_{k,l} \ov{b_l} \pp{b_k}{\ov z_l} \pp{r_1}{z_k}.
\end{equation}
Tangency gives
\[
  Lr = \sum_k b_k \pp{r}{z_k} \equiv 0.
\]
Differentiating along $\ov L$,
\[
  0 = \ov L (Lr) = \sum_{k,l} \ov{b_l} \pp{b_k}{\ov z_l} \pp{r_1}{z_k} + \sum_{k,l} b_k \ov{b_l} \frac{\pa^2 r_1}{\pa z_k \pa \ov z_l}.
\]
Hence
\[
  - \sum_{k,l} \ov{b_l} \pp{b_k}{\ov z_l} \pp{r_1}{z_k}
  = \sum_{k,l} b_k \ov{b_l} \frac{\pa^2 r_1}{\pa z_k \pa \ov z_l}.
\]
Substituting this into \re{pa_r1_comm} we get the desired formula.
\end{proof}
\begin{prop} \label{Prop::r_n-1}
Let $r_{n-1}$ be given by
\[
  r_{n-1} =  \RE \; \text{or} \; \IM \blb \Ls_{p,q} \pa r_1 \brb, \quad
\Ls_{p, q} \pa r_1
= L_1 \cdots L_{p-1} \ov L_1 \cdots \ov L_{q-1} \pa r_1([L_p, \ov L_q]),
\]
where each $L_i = \wti V_{n-1}$ and $p + q = \la_{n-1}-1$. Then
\begin{equation} \label{r_n-1_est}
  \Ls_{p, q} \pa r_1, \quad r_{n-1} \in \Msc \left( \frac{1}{\la_{n-1}}; \La \right).
\end{equation}
In other words,
\begin{equation} \label{r_n-1_zn_der=0}
  \frac{\pa^t }{\pa z_n^{t_1} \pa \ov z_n^{t_2}} \Ls_{p, q} \pa r_1 (0) = \frac{\pa^t r_{n-1}}{\pa z_n^{t_1} \pa \ov z_n^{t_2}} (0) = 0, \quad \text{if \: $\frac{t_1 + t_2}{\la_n} < \frac{1}{\la_{n-1}}$ }.
\end{equation}
Furthermore, $ \Ls_{p,q} \pa r_1$ can be written as the sum of the critical weight terms plus higher order terms:
\begin{equation} \label{Ls'_r_n-1_decomp}
 \Ls_{p,q} \pa r_1
 = \frac{\pa^{p+q} r_1}{\pa z_{n-1}^p \pa \ov z_{n-1}^q} + f_{ \{\La>\frac{1}{\la_{n-1}} \} }.
\end{equation}
Let $Q = Q(z_{n-1},z_n)$ be the weight $1$ part of $r_1$.
The critical $1 / \la_{n-1}$ weight term is given by
\[
 \frac{\pa^{\la_{n-1}-1} Q}{\pa z_{n-1}^p \pa \ov z_{n-1}^q}
   = \begin{cases}
\displaystyle \sum_{t_1+t_2 = \frac{\la_n}{\la_{n-1}}} c_{t_1,t_2} z_n^{t_1} \ov z_n^{t_2} + d_0 z_{n-1} + \ov{d_1} \ov z_{n-1}, & \text{if $\frac{\la_n}{\la_{n-1}} \in \N$};
\\[8pt]
d_0 z_{n-1} + \ov{d_1} \ov z_{n-1},   & \text{if $\frac{\la_n}{\la_{n-1}} \notin \N$}.
   \end{cases}
\]
\end{prop}
\begin{proof}
Let $(t,m)$ satisfy
\[
  \frac{t}{\la_n} + \frac{m}{\la_{n-1}} \leq \frac{1}{\la_{n-1}}.
\]
Applying formula in \rp{Prop::brak_norm_comp} to
\[
  \wti V_{n-1} = \sum_{l=1}^n b_l \pp{}{z_l}
  = \pp{}{z_{n-1}} + \sum_{l=1}^{n-2} b_l \pp{}{z_l},
\]
we can write
\begin{equation} \label{r_n-1_der_expan_1}
\frac{\pa^{t}}{\pa \hat z_n^t} \pp{^m}{\hat z_{n-1}^m} \Ls_{p,q} \pa r_1
= \sum
O^{\mu,\mu'}_{n-1}
\left( \prod^{\gm} D b_{[J]} \right)
\left( \prod^{s} D b_1 \right)
\frac{\pa r_1}{\pa \hat z_n^{\tau''} \pa \hat z_{n-1}^{m'+m''} \pa \hat z_j^\gm \pa \hat z_1^s},
\end{equation}
\begin{gather*}
\prod^{\gm} D b_{[J]}
= \pp{b_{j_1}}{\hat z_n^{\tau_1} \pa \hat z_{n-1} ^{\nu_1+\eta_1} \pa \hat z_{l_1}^{\mu_1} }
\cdots \pp{b_{j_\gm}}{\hat z_n^{\tau_\gm} \pa \hat z_{n-1}^{\nu_\gm + \eta_\gm} \pa \hat z_{l_\gm}^{\mu_\gm}}, \quad
b_{j_i} = O^{j_i}_{n-1}.
\\
\prod^{s} D b_1 = \pp{b_1}{\hat z_n^{\tau_1'} \pa \hat z_{n-1} ^{\nu_1'+\eta_1'} \pa \hat z_{e_1}^{\mu_1'} } \cdots \pp{b_1}{\hat z_n^{\tau_s'} \pa \hat z_{n-1}^{\nu_s' + \eta_s'} \pa \hat z_{e_s}^{\mu_s'}},
\end{gather*}
where
\[
  j_1, \dots, j_\gm \in \{ 2,\dots, n-2 \}, \quad
  l_1, \dots, l_\gm, \;
  e_1, \dots, e_s
  \in \{ 1, \dots, n-2 \}.
\]
The indices satisfy
\begin{equation} \label{r_n-1_der_index}
\begin{gathered}
 m' + \gm + s +  \sum_{i=1}^\gm (\nu_i + \mu_i)
 + \sum_{i=1}^s (\nu_i' + \mu_i')  = \la_{n-1} - 1,
\\
\tau''
+ \sum_{i=1}^\gm \tau_i
+ \sum_{i=1}^s \tau_i' = t,
\quad
m''
+ \sum_{i=1}^\gm \eta_i
+ \sum_{i=1}^s \eta_i' = m,
\quad
 \frac{t}{\la_{n}} + \frac{m}{\la_{n-1}} \leq \frac{1}{\la_{n-1}}.
\end{gathered}
\end{equation}
Note that $m'' \leq m \leq 1$.

By \rl{Lem::z1_coef_vord} applied to $\wti V_{n-1}$:
\[
  \nu_\La (b_1) \geq 1 - \frac{1}{\la_{n-1}}, \qquad
  \nu_\La (b_j) > \yh - \frac{1}{\la_{n-1}}, \quad j= 2, \dots, n-2.
\]
We may without of generality assume that $\mu_i = \mu_i'= 0$, and thus no $O^{\mu,\mu'}_{n-1}$ term appears.
It is easy to see this is true when $k=1,\dots, n-2$ and $l= 2, \dots,n-2$, since in this case
\begin{gather*}
  \nu_\La \left( b_1 \pp{b_l}{z_k} \right) \geq \nu_\La (b_1)
  \geq 1 - \frac{1}{\la_{n-1}} > \frac{1}{2} - \frac{1}{\la_{n-1}}.
\end{gather*}
or for $j = 2, \dots, n-2$:
\[
 \nu_\La \left( b_j \pp{b_l}{z_k} \right)
 \geq \nu_\La (b_j)
 > \frac{1}{2} - \frac{1}{\la_{n-1}}.
\]
Suppose $k=2,\dots,n-2$ and $l=1$, and assume further that $s=1$, $\mu_1'=1$ and $\gm = 0$, the term contains the factor
\begin{equation} \label{Obr_prod}
    D^\all(O^k_{n-1}) \frac{\pa b_1}{\pa \hat z_n^{\tau_1'} \pa \hat z_{n-1}^{\nu_1'+\eta_1'} \pa z_k} \frac{\pa r_1}{\pa \hat z_n^{\tau''} \pa \hat z_{n-1}^{m'+m''} \pa \hat z_j^\gm \pa \hat z_1}
\end{equation}
Let $\all_{n-1}$ be the respective number of $\hat z_{n-1}$ derivatives in $D^\all$ coming from $\Ls_{p,q}$, and $\beta_{n-1}, \beta_n$ be the number of $z_{n-1}$ derivatives in $D^\all$ coming from $\pp{^m}{\hat z_{n-1}^m}$ and $\frac{\pa^{t}}{\pa \hat z_n^t}$, respectively. In addition, we may assume that $D^\all$ contains no $z_1, \dots z_{n-2}$. Indeed, each such derivative would introduce additional order of vanishing coming from $\nu_\La (b_j) \geq \frac{1}{\la_j} - \frac{1}{\la_{n-1}}$, as well as an extra $1/\la_{n-1}$ order of vanishing coming from one less $z_{n-1}$ derivative on $O^k_{n-1}$, $b_1$ or $r_1$. Taking into account the decrease in the vanishing order by $1/\la_j$ coming from differentiation $\pa_{\hat z_j}$, the action of $ b_j \pa_{\hat z_j}$ would result in a total increase in the order of vanishing
\[
  D^\all(O^k_{n-1}) \pa b_1 \pa r_1
\]
by at least $0 = \frac{1}{\la_j} - \frac{1}{\la_{n-1}} + \frac{1}{\la_{n-1}} - \frac{1}{\la_j}$. We can therefore reduce \re{Obr_prod} to
\begin{equation} \label{Obr_prod_reduced}
 \pa_{\hat z_{n-1}}^{\all_{n-1}}(O^k_{n-1}) \frac{\pa b_1}{\pa \hat z_n^{\tau_1'} \pa \hat z_{n-1}^{\nu_1'+\eta_1'} \pa z_k} \frac{\pa r_1}{\pa \hat z_n^{\tau''} \pa \hat z_{n-1}^{m'+m''} \pa \hat z_1}, \quad k=2, \dots, n-2.
\end{equation}

By \re{r_n-1_der_index}, we have
\[
  \all_{n-1} + m' + \nu_1' + 1 + 1 \leq \la_{n-1}-1, \quad \text{or} \quad \all_{n-1} + m' + \nu_1' \leq \la_{n-1} -3,
\]
and
\[
  \beta_{n-1} + m''+\eta_1' \leq m, \qquad
  \beta_n + \tau'' + \tau_1' \leq t.
\]
Therefore the differentation in \re{Obr_prod} has total order
\[
 |\all|_\La + \frac{\tau''+\tau_1'}{\la_n}
 + \frac{m'+\nu_1'+ m''+\eta_1'}{\la_{n-1}} + \yh + 1
 \leq \frac{t}{\la_n} + \frac{m}{\la_{n-1}} + 1- \frac{3}{\la_{n-1}} + \frac{3}{2}
 \leq \frac52 - \frac{2}{\la_{n-1}}.
\]
On the other hand, the order of vanishing $\nu_\La
\bl O^k_{n-1} b_1 r_1 \br$ is strictly larger than
\[
  \yh - \frac{1}{\la_{n-1}}
  + 1 - \frac{1}{\la_{n-1}} + 1 = \frac52 - \frac{2}{\la_{n-1}}.
\]
Hence, the expression \re{Obr_prod} is $0$ when evaluated at $0$. This proves the reduction to $\mu_i = \mu_i' = 0$.

Next, we show that
\begin{equation} \label{r_n-1_der_s=0}
\left( \prod^{s} D b_1 \right)
\frac{\pa r_1}{\pa \hat z_n^{\tau''} \pa \hat z_{n-1}^{m'+m''} \pa \hat z_j^\gm \pa \hat z_1^s}(0) \neq 0 \quad \implies s =0.
\end{equation}
Seeking contradiction, suppose $s \geq 1$. Then \rl{Lem::z1_coef_vord}~\ref{item:normal-coefficient} gives
\begin{equation} \label{r_n-1_a1_nv_cond}
   \pp{b_1}{\hat z_n^{\tau'} \pa \hat z_{n-1}^{\nu'+\eta'}}(0) \neq 0 \quad \implies \quad
  \frac{\tau'}{\la_n} + \frac{\nu' + \eta'}{\la_{n-1}} \geq 1 - \frac{1}{\la_{n-1}}.
\end{equation}
Moreover,
\begin{align*}
   \frac{\pa r_1}{\pa \hat z_n^{\tau''} \pa \hat z_{n-1}^{m'+m''} \pa \hat z_j^\gm \pa \hat z_1^s}(0) \neq 0 &\implies  \tau'' + m'+m''+ \gm + s \geq 3
   \\ &\implies \tau'' + m'+ \gm + s \geq 2
\end{align*}
where in the last inequality we used $m'' \leq m \leq 1$. Without loss of generality, we can take $\tau''=1$ and $m'=\gm=0$.
Now, since $\tau \leq t - \tau'' =t-1$, $\eta' \leq m$, and
\[
  \nu \leq \la_{n-1}-1-m'-\gm -s
  \leq \la_{n-1}-2,
\]
we also get
\[
  \frac{\tau}{\la_n}
  + \frac{\nu+\eta}{\la_{n-1}} \leq \frac{t-1}{\la_n} + \frac{m}{ \la_{n-1}} + \frac{\la_{n-1}-2}{\la_{n-1}}
  = 1 + \left( \frac{t}{\la_n} + \frac{m}{\la_{n-1}} \right) - \frac{2}{\la_{n-1}} - \frac{1}{\la_n},
\]
By assumption,
\[
  \frac{t}{\la_n} + \frac{m}{\la_{n-1}} \leq \frac{1}{\la_{n-1}}.
\]
Therefore,
\[
   \frac{\tau}{\la_n}
  + \frac{\nu+\eta}{\la_{n-1}}
  \leq 1- \frac{1}{\la_{n-1}}
- \frac{1}{\la_n} < 1- \frac{1}{\la_{n-1}}.
\]
This contradicts with \re{r_n-1_a1_nv_cond}. Hence we have proved \re{r_n-1_der_s=0}.

We can now reduce expression \re{r_n-1_der_expan_1} to
\begin{equation} \label{r_n-1_der_expan_2}
 \frac{\pa^{t}}{\pa \hat z_n^t} \pp{^m}{\hat z_{n-1}^m} \Ls_{p, q}
= \sum
\left( \prod^{\gm} D b_{[J]} \right)
\frac{\pa r_1}{\pa \hat z_n^{\tau''} \pa \hat z_{n-1}^{m'+m''} \pa \hat z_j^\gm} + R_{\La>0},
\end{equation}
where
\begin{gather*}
  \prod^\gm D b_{[J]} = \pp{O^{j_1}_{n-1}}{\hat z_n^{\tau_1} \pa \hat z_{n-1} ^{\nu_1+\eta_1}} \cdots \pp{O^{j_\gm}_{n-1}}{\hat z_n^{\tau_\gm} \pa \hat z_{n-1}^{\nu_\gm + \eta_\gm}},
\end{gather*}
The indices satisfy
\begin{gather} \label{r_n-1_der_ind_2.1}
   m' + \gm + \sum_{i=1}^\gm \nu_i = \la_{n-1} - 1, \quad
 \tau'' + \sum_{i=1}^{\gm} \tau_i
 = t;
 \\ \label{r_n-1_der_ind_2.2}
m''
+ \sum_{i=1}^\gm \eta_i
= m, \quad \frac{t}{\la_{n}} + \frac{m}{\la_{n-1}} \leq \frac{1}{\la_{n-1}}.
\end{gather}
We now show that
\begin{equation} \label{r_n-1_der_gm=0}
\left( \prod^{\gm} D b_{[J]} \right)
\frac{\pa r_1}{\pa \hat z_n^{\tau''} \pa \hat z_{n-1}^{m'+m''} \pa \hat z_j^\gm}(0) \neq 0 \quad \implies \gm = 0.
\end{equation}
By \rl{Lem::O^j_all_vord}, we have
\begin{equation} \label{Oj_zn_zn-1_van_ord}
  \prod^\gm D b_{[J]}(0) \neq 0
  \implies \frac{\pa}{ \pa \hat z_n^{\tau_i} \hat z_{n-1}^{\nu_i +\eta_i} } O^j_{n-1} (0) \neq 0
  \implies \frac{\tau_i}{\la_n} + \frac{\nu_i + \eta_i +1}{\la_{n-1}} > \yh \; \text{for $1 \leq i \leq \gm$}.
  \end{equation}
Moreover, the weight condition gives
\[
  \frac{\pa r_1}{\pa \hat z_n^{\tau''} \pa \hat z_{n-1}^{m'+m''} \pa \hat z_j^\gm}(0) \neq 0 \implies \frac{\tau''}{\la_n} + \frac{m'+m''}{\la_{n-1}} +  \frac{\gm}{2} \geq 1.
\]
Hence for the nonvanishing of \re{r_n-1_der_gm=0} to hold, we need
\begin{equation} \label{r_n-1_gm>0_nv}
\frac{\sum_{i=1}^\gm \tau_i}{\la_n} +  \frac{\sum_{i=1}^\gm (\nu_i+\eta_i)}{\la_{n-1}}
  + \frac{\gm}{\la_{n-1}}
+ \frac{\tau''}{\la_n} + \frac{m'+m''}{\la_{n-1}} +  \frac{\gm}{2}
> \frac{\gm}{2} + 1.
\end{equation}
On the other hand, from \re{r_n-1_der_ind_2.1}-\re{r_n-1_der_ind_2.2}, the left hand side above is bounded by
\begin{align*}
 &\frac{\tau'' + \sum_{i=1}^\gm \tau_i}{\la_n}
 + \frac{\gm + m'+ \sum_{i=1}^\gm \nu_i}{\la_{n-1}}
  + \frac{m''+\sum_{i=1}^\gm \eta_i}{\la_{n-1}}
  + \frac{\gm}{2}
\\ &\quad \leq \frac{\tau'' + \sum_{i=1}^\gm \tau_i}{\la_n}
  + \frac{\gm + m'+ \sum_{i=1}^\gm \nu_i}{\la_{n-1}} + \frac{m''+\sum_{i=1}^\gm \eta_i}{\la_{n-1}} + \frac{\gm}{2}
\\ &\quad \leq \frac{t}{\la_n} + \frac{m}{\la_{n-1}} + \frac{\la_{n-1}-1}{\la_{n-1}} + \frac{\gm}{2}
\leq 1 + \frac{\gm}{2},
\end{align*}
which contradicts with \re{r_n-1_gm>0_nv}. This proves \re{r_n-1_der_gm=0}.
Consequently,
\[
  \frac{\pa^{t}}{\pa \hat z_n^t} \pp{^m}{\hat z_{n-1}^m} \Ls'_{\all,\beta} \pa r_1
 = \frac{\pa r_1}{\pa \hat z_n^{t} \pa \hat z_{n-1}^{\la_{n-1}+m}} + R_{\La>0}
 = \frac{\pa r_1}{\pa \hat z_n^{t} \pa \hat z_{n-1}^m \pa z_{n-1}^{p} \pa \ov z_{n-1}^q} + R_{\La>0},
\]
where $t,m$ satisfy
\[
  \frac{t}{\la_{n}} + \frac{m}{\la_{n-1}} \leq \frac{1}{\la_{n-1}}.
\]
Put it differently,
\[
  \Ls_{p, q} \pa r_1
   = \frac{\pa r_1}{\pa z_{n-1}^p \pa \ov z_{n-1}^q} + \ti R(z), \quad \ti R \in \Msc^+\left( \frac{1}{\la_{n-1}}; \La \right),
\]
which is \re{Ls'_r_n-1_decomp}.
Since
\[
 \frac{\pa r_1}{\pa z_{n-1}^p \pa \ov z_{n-1}^q}
 \in \Msc \left( \frac{1}{\la_{n-1}}; \La \right),
\]
the above gives
\[
  \Ls_{p, q} \pa r_1
   \in \Msc \left( \frac{1}{\la_{n-1}}; \La \right).
\]
The proof is now complete.
\end{proof}
A version of the above proposition holds with $\wti V_{n-1}$ replaced by an arbitrary vector field in $\Ts_{n-1}$.
\begin{prop} \label{Prop::r_n-1_mix}
Let $r_{n-1}$ be given by
\[
  r_{n-1} = \RE \; \text{or} \; \IM \blb \Ls_{p,q} \pa r_1 \brb, \quad
\Ls_{p, q} \pa r_1
= L_1 \cdots L_{p-1} \ov L_1 \cdots \ov L_{q-1} \pa r_1([L_p, \ov L_q]),
\]
where each $L_i$ is some fixed vector in $\Ts_{n-1}$ of the form $c_{n-1} \wti V_{n-1} + c_n \wti V_n$, and $p + q = \la_{n-1}-1$. Then
\[
  \Ls_{p,q} \pa r_1, \; r_{n-1} \in \Msc \left( \frac{1}{\la_{n-1}}; \La \right).
\]
Furthermore, $ \Ls_{p,q} \pa r_1$, $r_{n-1}$ can be written as
\[
 \Ls_{p,q} \pa r_1
 = \sum_{\substack{p_1 + p_2= p \\ q_1 + q_2= q}} C_{p,q} \frac{\pa^{p+q} r_1}{\pa z_{n-1}^{p_1} \pa \ov z_{n-1}^{q_1} \pa z_n^{p_2} \pa \ov z_n^{q_2} }
 + R_{ \{ \La>\frac{1}{\la_{n-1}} \} }.
\]
Let $Q = Q(z_{n-1},z_n)$ be the weight $1$ part of $r_1$. Then the critical $1 / \la_{n-1}$ weight term takes the form
\[
 \frac{\pa^{p+q} Q}{\pa z_{n-1}^{p_1} \pa \ov z_{n-1}^{q_1} \pa z_n^{p_2} \pa \ov z_n^{q_2}}
   = \begin{cases}
\displaystyle d_0 z_{n-1} + d_1 \ov z_{n-1} +
\sum_{t_1+t_2
= \frac{\la_n}{\la_{n-1}}} c_{t_1,t_2} z_n^{t_1} \ov z_n^{t_2} , & \text{if $\frac{\la_n}{\la_{n-1}} \in \N$};
\\[8pt]
d_0 z_{n-1} + d_1 \ov z_{n-1},   & \text{if $\frac{\la_n}{\la_{n-1}} \notin \N$}.
\end{cases}
\]
Here $p_2 = q_2 = 0$ if $\la_n > \la_{n-1}$.
\end{prop}
\begin{proof}
The proof is similar to that of \rp{Prop::r_n-1}.
Let $(t,m)$ satisfy
\[
  \frac{t}{\la_n} + \frac{m}{\la_{n-1}} \leq \frac{1}{\la_{n-1}}.
\]
We denote $A = \la_{n-1}. $
Write
\[
  \wti V_{n-1} = \sum_{l=1}^n b_l \pp{}{z_l};
  \quad \quad
  \wti V_n = \sum_{l=1}^n d_l \pp{}{z_l},
\]
where the coefficients $b_l, e_l$ are given by \re{til_Vi_exp}.
Similar to \re{r_n-1_der_expan_1}, we get
\begin{align*}
&\frac{\pa^{t}}{\pa \hat z_n^t} \pp{^m}{\hat z_{n-1}^m} \Ls_{p,q} \pa r_1
= \frac{\pa^{t}}{\pa \hat z_n^t} \pp{^m}{\hat z_{n-1}^m} \bbl  \sum_{\substack{\iota_{n-1} + \iota_n = p+q \\ \#\{i: T_i=\wti V_\all \} = \iota_\all }} c_{\iota_{n-1}, \iota_n} T_1 \cdots T_{p-1} \ov T_1 \cdots \ov T_{q-1} \pa r_1([T_p, \ov T_q])  \bbr
\\ &= \sum_{\iota_{n-1} + \iota_n = p+q} c_{\iota_{n-1}, \iota_n}
\sum O^{\mu,\mu'}_{n-1}
\left( \prod^{\gm_1} D b_{[J]} \right)
\left( \prod^{s_1} D b_1 \right)
\\ &\quad \times
\left( \prod^{\gm_2} D d_{[J]} \right)
\left( \prod^{s_2} D d_1 \right)
\frac{\pa r_1}{\pa \hat z_n^{o_2 + \tau''} \pa \hat z_{n-1}^{o_1 +m''} \pa \hat z_j^{\gm_1 + \gm_2} \pa \hat z_1^{s_1+s_2}},
\end{align*}
\begin{gather}
\label{prod_Dbn}
\prod^{\gm_1} D b_{[J]}
= \pp{O^{j_1}_{n-1}}{\hat z_n^{\tau_1} \pa \hat z_{n-1} ^{\nu_1+\eta_1} \pa \hat z_{l_1}^{\mu_1} }\cdots \pp{O^{j_{\gm_1}}_{n-1}}{\hat z_n^{\tau_{\gm_1}} \pa \hat z_{n-1}^{\nu_{\gm_1} + \eta_{\gm_1}} \pa \hat z_{l_{\gm_1}}^{\mu_{\gm_1}}} ;
\\ \nn
\prod^{s_1} D b_1 = \pp{b_1}{\hat z_n^{\tau_1'} \pa \hat z_{n-1} ^{\nu_1'+\eta_1'} \pa \hat z_{e_1}^{\mu_1'} } \cdots \pp{b_1}{\hat z_n^{\tau'_{s_1}} \pa \hat z_{n-1}^{\nu'_{s_1} + \eta'_{s_1}} \pa \hat z_{e'_{s_1}}^{\mu'_{s_1}}},
\end{gather}
\begin{gather}
\label{prod_D_dn-1}
\prod^{\gm_2} D d_{[J]}
= \pp{O^{\ell_1}_n}{\hat z_n^{\si_1 + \ka_1} \pa \hat z_{n-1} ^{\xi_1} \pa \hat z_{p_1}^{\thh_1} }\cdots \pp{O^{\ell_{\gm_2}}_n}{\hat z_n^{\si_{\gm_2}+\ka_{\gm_2}} \pa \hat z_{n-1}^{ \xi_{\gm_2}} \pa \hat z_{p_{\gm_2}}^{\thh_{\gm_2}}};
\\ \nn
\prod^{s_2} D d_1 = \pp{e_1}{\hat z_n^{\si_1' + \ka_1'} \pa \hat z_{n-1} ^{\xi_1'} \pa \hat z_{q_1}^{\thh_1'} } \cdots \pp{e_1}{\hat z_n^{\si_{s_2}' + \ka_{s_2}'} \pa \hat z_{n-1}^{\xi_{s_2}'} \pa \hat z_{q_{s_2}}^{\thh_{s_2}'}},
\end{gather}
where
\begin{gather*}
 j_1, \dots, j_{\gm_1} \in \{ 2,\dots, n-2 \}, \quad
  l_1, \dots, l_{\gm_1}, \;
  e_1, \dots, e_{s_1}
  \in \{ 1, \dots, n-2 \};
\\
 \ell_1, \dots, \ell_{\gm_2} \in \{ 2,\dots, n-2 \}, \quad
  p_1, \dots, p_{\gm_2}, \;
  q_1, \dots, q_{s_2}
  \in \{ 1, \dots, n-2 \}.
\end{gather*}
The indices satisfy
\begin{gather*}
o_1 + \gm_1 + s_1
+ \sum_{i=1}^{\gm_1} (\nu_i + \mu_i)
+ \sum_{i=1}^{s_1} (\nu_i' + \mu_i')  = \iota_{n-1},
\\
 o_2 + \gm_2 + s_2
 + \sum_{i=1}^{\gm_2} (\si_i + \thh_i)
 + \sum_{i=1}^{s_2} (\si_i' + \thh_i')  = \iota_n,
\\
\tau''
+ \sum_{i=1}^{\gm_1} \tau_i
+ \sum_{i=1}^{s_1} \tau_i'
+ \sum_{i=1}^{\gm_2} \ka_i
+ \sum_{i=1}^{s_2} \ka_i' = t,
\\
m''
+ \sum_{i=1}^{\gm_1} \eta_i
+ \sum_{i=1}^{s_1} \eta_i'
+ \sum_{i=1}^{\gm_2} \xi_i
+ \sum_{i=1}^{s_2} \xi_i' = m,
\\
 \frac{t}{\la_{n}} + \frac{m}{\la_{n-1}} \leq \frac{1}{\la_{n-1}}, \quad \iota_{n-1} + \iota_n = \la_{n-1}-1.
\end{gather*}
As in the proof of \rp{Prop::r_n-1}, we can assume that all the $\mu_i, \mu_i', \thh_i, \thh_i'$ are zero.
Since $d_1$ and $d_j$ are the respective coefficients of $\pp{}{z_1}$ and $\pp{}{z_j}$, $2 \leq j \leq n-2$ in $\wti V_n$, by \rl{Lem::O^j_all_vord} and \rl{Lem::z1_coef_vord}~\ref{item:normal-coefficient}--\ref{item:strong-coefficient},
\begin{gather*}
\nu_\La(d_1) \geq 1 - \frac{1}{\la_n} \geq 1- \frac{1}{\la_{n-1}}, \quad
\nu_\La(d_j) > \yh - \frac{1}{\la_n} \geq \yh - \frac{1}{\la_{n-1}}, \quad 2 \leq d \leq n-2,
\end{gather*}
By the same argument used to show \re{r_n-1_der_s=0} and \re{r_n-1_der_gm=0}, we can show that for the term in the sum to be non-zero, one must have
\[
 \gm_1 = \gm_2 = s_1 = s_2 = 0,
\]
and the only nonzero term in the sum is when $o_1 = \iota_{n-1}$, $o_2 = \iota_n$, $\tau'' = t $, and $m'' =m$.
\[
  \frac{\pa^{t}}{\pa \hat z_n^t} \pp{^m}{\hat z_{n-1}^m} \Ls_{p,q} \pa r_1
  = \sum_{\iota_{n-1} + \iota_n = A-1} c_{\iota_{n-1}, \iota_n} \frac{\pa r_1}{\pa \hat z_{n-1}^{\iota_{n-1} + m} \pa \hat z_n^{\iota_n + t} } + R_{\La>0}, \quad
\]
Equivalently, the critical $1/\la_{n-1}$-weight part of $\Ls_{p,q} \pa r_1 $ is
\[
 \sum_{\iota_1 + \iota_2 =A-1}
  c_{\iota_{n-1}, \iota_n} \frac{\pa^{A-1} Q}{\pa \hat z_{n-1}^{\iota_{n-1}} \pa \hat z_n^{\iota_n} }, \quad A = \la_{n-1}. \qedhere
\]
\end{proof}
\begin{rem}
Let $\{ Y_\all \}_{\all=p+2}^n$ be a basis for the orthogonal frame $E_H$ corresponding to an arbitrary strong frame $H$, as given by \rp{Prop::alt_compl_basis}.
Define
\[
  r_{n-1} = \RE \; \text{or} \; \IM \blb \Ls_{p,q} \pa r_1 \brb, \quad
\Ls_{p, q} \pa r_1
= L_1 \cdots L_{p-1} \ov L_1 \cdots \ov L_{q-1} \pa r_1([L_p, \ov L_q]),
\]
where each $L_i$ is some fixed vector in $\Ts_{n-1}$ of the form $c_{n-1} \wti Y_{n-1} + c_n \wti Y_n$, and $p + q = \la_{n-1}-1$.   In view of estimates \re{Yall_coeff_est}, \rp{Prop::r_n-1_mix} hold for such $r_{n-1}$.
\end{rem}

We write $r_1$ in the adapted coordinate with respect to the multitype.
\[
  r_1 = 2 \RE z_1 + \sum_{j=2}^{n-2} |z_j|^2 + Q(z_{n-1}, z_n) + R_{\Mf>1}(z),
\]
where $Q$ is a globally plurisubharmonic polynomial of weight 1.
To simplify notation we will write $w_1 = z_{n-1}$, $w_2 = z_n$, $A = \mf_{n-1}$ and $B = \mf_n$. Decompose $Q$ as
\[
  Q(z_{n-1}, z_n) = Q_{A}(w_1) + H(w_1, w_2) + Q_{\leq A-2} (w_1, w_2).
\]
Here $Q_A$ consists of terms of total $w_1, \ov w_1$ degree $A$, $H$ collects all the terms of total $w_1, \ov w_1$ degree $A-1$, and $Q_{\leq A-2}$ consists of terms with $w_1, \ov w_1$-degree at most $A-2$.

We now make a further normalization of the defining function. For fixed $w_1, w_2$, we have
\[
 \pa_{w_2 \ov w_2} Q (tw_1, w_2)= t^{A-1} \pa_{w_2 \ov w_2} H (w_1, w_2) + O(t^{A-2}).
\]
Since $\pa_{w_2 \ov w_2} Q (tw_1, w_2) \geq 0$, we see by taking $t \to \infty$ that $\pa_{w_2 \ov w_2} H (w_1, w_2) \geq 0$. But $H$ is of odd degree $A-1$ in $w_1$. Hence
\[
  \pa_{w_2 \ov w_2} H(-w_1, w_2)
= - \pa_{w_2 \ov w_2} H (w_1, w_2).
\]
Consequently,
\[
 \pa_{w_2 \ov w_2} H (w_1, w_2) = 0,
\]
and we can write
\[
  H (w_1,w_2) = \sum_{\all'+\beta'=A-1} h_{\all',\beta'} (w_2, \ov w_2) w_1^{\all'} \ov w_1^{\beta'}, \quad \text{$h_{\all',\beta'}$ is harmonic in $w_2$}.
\]
Let $(p,q)$ be a pair such that $p + q = A-1$. We let
\begin{equation} \label{r_n-1_form}
 r_{n-1} =  \RE \blb \Ls_{p,q} \pa r_1 \brb, \quad
\Ls_{p,q} \pa r_1
= L_1 \cdots L_{p-1} \ov L_1 \cdots \ov{L_{q-1}} \pa r_1([L_p, \ov L_q]),
\end{equation}
where each $L_i$ is some fixed vector in $\Ts_{n-1}$ of the form  $c_{n-1} \wti V_{n-1} + c_n \wti V_n$.

By \rp{Prop::r_n-1_mix}, the critical $1/A$ part of $r_{n-1}$ is
\begin{equation} \label{r_n-1_cri_part}
 S = \RE \left[ \sum_{\substack{p_1 + p_2= p \\ q_1 + q_2= q}} C_{p,q}  \frac{\pa^{p+q} Q}{\pa z_{n-1}^{p_1} \pa \ov z_{n-1}^{q_1} \pa z_n^{p_2} \pa \ov z_n^{q_2} } \right], \quad p+q= A-1.
\end{equation}
We split into two cases.
\par\smallskip\noindent
\textit{Case 1: $\mf_{n-1}< \mf_n$}.
The critical $(1/A)$ part of $r_{n-1}$ reduces to
\[
  S = \RE \left[ C_{pq} \frac{\pa^{p+q} Q}{\pa w_1^p \pa \ov w_1^q}  \right], \quad p+q= A-1.
\]
Denote $ D^{p,q}_{w_1} = \pa_{w_1}^p \pa_{\ov w_1}^q$. Then only $Q_A$ and $H$ survive $D^{p,q}_{w_1}$:
\begin{align*}
  S &= \RE \left[C_{pq} D^{p,q}_{w_1} Q \right]
  \\ &= \RE[C_{pq}D^{p,q}_{w_1} Q_A + C_{pq} D^{p,q}_{w_1} H]
  \\ &= \RE \left[ c' w_1 + c'' \ov w_1 + h(w_2) \right], \quad  h(w_2) = \sum_{t= B/A>1} c_t w_2^t.
\end{align*}
Write the linear term as
\begin{align*}
 \RE \left[ c' w_1 + c'' \ov w_1 \right] &= c' w_1 + \ov{c'w_1} + c'' \ov w_1 + \ov{c''} w_1
\\ &= (c'+ \ov{c''}) w_1 + (\ov{c'}+ c'') \ov w_1.
\\ &= \RE[c_0 w_1], \quad c_0 := (c' + \ov{c''})/2.
\end{align*}
Hence
\[
  S = \RE \left[ c_0 w_1 + h(w_2) \right].
\]
We now make a weight-preserving, holomorphic change of coordinate
$z = \Psi(Z)$, where $Z= (Z_1, \dots, Z_{n-2}, Z_{n-1} := W_1, Z_{n-2}:=W_2)$:
\[
  W_1 = w_1 + c_0^{-1} h(w_2), \quad W_2 = w_2, \quad Z_k = z_k, \quad 1 \leq k \leq n-2.
\]
This is an invertible, weight preserving holomorphic change. The inverse is
\[
  w_1 = W_1 - c_0^{-1} h(W_2), \qquad w_2 = W_2, \quad z_k = Z_k, \quad 1 \leq k \leq n-2.
\]
In particular,
\begin{equation} \label{r1_final_nf}
  \ti r_1 (Z) = r_1 \circ \Psi
  = 2 \RE \: Z_1 + \sum_{j=1}^{n-2} |Z_j|^2
  + \ti Q(W_1, W_2) + \ti R_{\La>1},
\end{equation}
where $\ti Q = Q \circ \Psi$.
We calculate
\[
  \RE \blb C_{p,q} D^{p,q}_{W_1} \ti Q \brb = \RE \blb C_{p,q} \pa_{W_1}^p \pa_{\ov W_1}^q
  \ti Q \brb = \RE \blb
  C_{p,q} \bl D^{p,q}_{w_1}Q \circ \Psi \br \brb = \RE[c_0 W_1]
\]
Let $\Vc_l$ be the basis of vector fields defined in the new coordinates $W$:
\[
  \Vc_l = \pp{}{Z_l} - \pp{\ti r_1}{Z_l} \left( \pp{\ti r_1}{Z_1} \right)^{-1} \pp{}{Z_1}, \quad
  l = 2, \dots, n.
\]
Let $\wti \Vc_j = \Vc_j$ for $j =2, \dots, n-2$. Let $\wti \Vc_\all$, $\all = n-1,n$ be the unique vectors of the form
\[
  \wti \Vc_\all = \Vc_\all + \sum_{j=2}^{p+1} \Oc_\all^j \wti \Vc_j, \quad \text{such that $\Lc \ti r_1(\wti V_\all, V_j) \equiv 0$}.
\]
Define $\ti r_{n-1}$ in the exact same way as $r_{n-1}$. That is, if $r_{n-1}$ is given by \re{r_n-1_form}, then define
\[
  \ti r_{n-1} =  \RE \blb \Ls_{p,q} \pa r_1 \brb, \quad
\Ls_{p,q} \pa r_1
= L_1 \cdots L_{p-1} \ov L_1 \cdots \ov{L_{q-1}} \pa r_1([L_p, \ov L_q]).
\]
where each $L_i$ is the vector  $c_{n-1} \wti \Vc_{n-1} + c_n \wti \Vc_n$. Apply \rp{Prop::r_n-1_mix} to $\ti r_{n-1}$,
Then the critical $A^{-1}$ weight term of $\ti r_{n-1}$ is
\[
  \ti S = \RE[C_{p,q} D^{p,q}_{W_1} \ti Q]
  = \RE[c_0 W_1].
\]
Hence
\begin{equation} \label{r_n-1_new_cd}
  \ti r_{n-1}(Z) = 2 \RE (c_0 W_1) + g(Z), \quad g \in \Msc^+ (1/\la_{n-1}; \La).
\end{equation}
\par\smallskip\noindent \textit{Case 2: $\la_{n-1}=\la_n$}.
In view of \re{r_n-1_cri_part}, the critical part is
\[
  S = 2 \RE \blb c' w_1 + c'' \ov w_1 + d' w_2 + d'' \ov w_2 \brb
  = 2 \RE[c_0 w_1 + d_0 w_2],
\]
where $c_0 = c' + \ov{c''}$ and $d_0 = d' + \ov{d''}$. After a linear change of coordinate $\Psi: W \mapsto w$:
\[
 W_1 = c_0 w_1 + d_0 w_2, \quad W_2 = w_2, \quad W_k = z_k, \quad 1 \leq k \leq n-2,
\]
the function $\ti r_1 = r_1 \circ \Psi$ satisfies \re{r_n-1_new_cd}.

\begin{prop} \label{Prop::r_n-1_zn_der_vord}
 Assume $r_1$ takes the normal form \re{r1_final_nf}, and let $r_{n-1}$ be given by
\begin{equation}
\label{r_n-1_unnorm}
  r_{n-1} =  \RE \; \text{or} \; \IM  \blb \Ls_{p,q} \pa r_1 \brb, \quad
\Ls_{p,q} \pa r_1
= L_1 \cdots L_{p-1} \ov L_1 \cdots \ov{L_{q-1}} \pa r_1([L_p, \ov L_q]),
\end{equation}
where $L_i$ is some fixed vector field in $\Ts_{n-1}$ of the form $c_{n-1} \wti V_{n-1} + c_n \wti V_n$. Then after a holomorphic change of coordinate, if we define $\ti r_{n-1}(Z)$ in the new coordinate by the same formula
\re{r_n-1_unnorm}, with $\ti r_1$ replacing $r_1$, and each $L_i$ equal to $c_{n-1} \wti \Vc_{n-1} + c_n \wti \Vc_n$. Then
\[
  \pp{\ti r_{n-1}}{Z_n} \in \Msc^+ \left( \frac{1}{\mf_{n-1}}- \frac{1}{\mf_n}; \Mf \right).
\]
Moreover, the same estimates hold with $\wti \Vc_{n-1}, \wti \Vc_n$ replaced by $\Yc_{n-1}, \Yc_n$, where $\Yc_\all$ is the basis for the orthogonal complement to an arbitrary strong frame $\Hc$ in the new coordinates, given by \rp{Prop::alt_compl_basis}.
\end{prop}
\begin{proof}
   In view of \re{r_n-1_new_cd}, we can write $r_{n-1}$
\[
  \ti r_{n-1} = 2 \RE (c_0 Z_{n-1}) + g(Z), \quad g \in \Msc^+ (1/\mf_{n-1}; \Mf).
\]
The conclusion follows easily from \rp{Prop::Msc}.
\end{proof}

We shall introduce the following  notations to indicate the formal dependence of the boundary system on the initial strong frame $\Sc$.

For a fixed choice of initial strong frame $\Sc = \{V_2, \dots, V_{p+1} \}$ at $0$ and the special Levi orthogonal frame $\{\wti V_{p+2}, \dots, \wti V_n \}$ given by \re{wti_V_expan}, we denote $\Ts^{\Sc}_{p+2} = \Span \{\wti V_{p+2}, \dots, \wti V_n \}$.
We have
\[
  \wti V_\all = V_\all + \sum_{j=2}^{p+1} O_\all^j V_j,
  \quad p+2 \leq \all \leq n.
\]
Let
\[
  r^{\Sc}_{n-1} =  \RE \; \text{or} \; \IM \blb \Ls_{p,q} \pa r_1 \brb, \quad
\Ls_{p, q} \pa r_1
= L_1 \cdots L_{p-1} \ov L_1 \cdots \ov L_{q-1} \pa r_1([L_p, \ov L_q]),
\]
where each $L_i$ is chosen to be some fixed vector $L^\ast$ in $\Ts^{\Sc}_{n-1}$, so that $\Ls_{p, q}$ has the shortest length among all such lists satisfying $\Ls_{p, q} \pa r_1(0) = 0$, and either $L^\ast \Ls_{p, q} \pa r_1(0)$ or $\ov{L^\ast} \Ls_{p, q} \pa r_1(0)$ is non-zero.
Denote by $\Ts^{\Sc}_n \subset \Ts^{\Sc}_{n-1}$ the tangent subbundle consisting of vector fields $L$ in $\Ts^{\Sc}_{n-1}$ satisfying $L(r^{\Sc}_{n-1})= 0$.

\begin{prop} \label{Prop::L^[n]}
Let $r$ be a local defining function of a smooth pseudoconvex hypersurface near $0$, and suppose the Levi form of $r$ has rank $n-3$ at $0$. There exists a vector field $L^{[n]}_\ast \in \Ts^{\Sc}_n$ of the form
\[
  L^{[n]}_\ast = \sum_{j=1}^n a_j \pp{}{z_j},
\]
where the coefficients are given by
\[
a_1 = \left( - a_{n-1}(z) \pp{r_1}{z_{n-1}} - \pp{r_1}{z_n} \right)
[u_1(0)]^{-1},
\quad
a_j(z) = a_{n-1}(z) O^j_{n-1} + O^j_n, \quad 2 \leq j \leq n-2.
\]
\[
a_{n-1} (z)= \left[
 -\pp{r_{n-1}}{z_n} - a_1(z) \pp{r_{n-1}}{z_1} - S_n(r_{n-1}) \right] [u_0(z)]^{-1}, \qquad a_n = 1.
\]
The functions $u_0, u_1$ are non-zero near $0$ and $S_n := \sum_{j=2}^{n-2} O^j_n V_j$. An analogous statement holds for an arbitrary initial strong frame $\Hc$.
\end{prop}
\begin{proof}
Let $\{\wti V_i\}_{i=2}^n$ be the strong-weak orthogonal basis defined in \re{tiV_def}. We can write
\[
  \wti V_\all = V_\all  + \sum_{j=2}^{n-2} O_\all^j V_j(z), \quad \all = n-1, n.
\]
Let
\[
  L^{[n]}_\ast = c_{n-1} \wti V_{n-1} + c_n \wti V_n
\]
where $c_{n-1}, c_n$ are suitable constants to be determined. Note that by \re{tiV_st_wk_ortho}
\[
  \pa \db r[L^{[n]}_\ast, \wti V_j] = 0.
\]
Expand using definition of $V_l$, we get
\begin{align*}
 L^{[n]}_\ast
= a_{n-1} \pp{}{z_{n-1}} + a_n \pp{}{z_n}  + a_1 \pp{}{z_1} + S_{n-1} + S_n, \quad S_\all := \sum_{j=2}^{n-2} a_\all^j \pp{}{z_j}.
\end{align*}
with $a_{n-1} = c_{n-1}$, $a_n = c_n $ and
\begin{gather*}
  \qquad a_\all = c_\all O^j_\all, \quad 2 \leq j \leq n-2, \qquad
  a_1= - \sum_{k=2}^n a_k r_{1, z_k} / r_{1, z_1}.
\end{gather*}
The condition
\[
  L^{[n]}_\ast r_{n-1} = 0
\]
becomes
\[
  c_{n-1} (z)
  = \left[ - c_n (z) \pp{r_{n-1}}{z_n} - a_1(z) \pp{r_{n-1}}{z_1} - c_{n-1} \sum_{j=2}^{n-2} O^j_{n-1} \pp{r_{n-1}}{z_j}
  - S_n(r_{n-1}) \right] \left( \pp{r_{n-1}}{z_{n-1}} \right)^{-1}.
\]
Setting $a_n = c_n \equiv 1$, we solve for $c_{n-1}$:
\begin{align*}
 c_{n-1} (z) &= \left[ 1 + \sum_{j=2}^{n-2} O^j_{n-1} \pp{r_{n-1}}{z_j} \left( \pp{r_{n-1}}{z_{n-1}} \right)^{-1} \right]^{-1} \left[
 -\pp{r_{n-1}}{z_n} - a_1(z) \pp{r_{n-1}}{z_1} - S_n(r_{n-1}) \right]
 \left( \pp{r_{n-1}}{z_{n-1}} \right)^{-1}
 \\ &= u_0^{-1} \left[
 -\pp{r_{n-1}}{z_n} - a_1(z) \pp{r_{n-1}}{z_1} - S_n(r_{n-1}) \right].
\end{align*}
Finally, $a_1$ satisfies
\begin{align*}
 a_1(z) = \left( - c_{n-1}(z) \pp{r_1}{z_{n-1}} - \pp{r_1}{z_n} \right) u_1^{-1}
= \left( - a_{n-1}(z) \pp{r_1}{z_{n-1}} - \pp{r_1}{z_n} \right) u_1^{-1}, \quad u_1 = \pp{r_1}{z_1}.
\end{align*}
Suppose now that we have selected a different initial strong frame $\Hc = \Span\{X_2, \dots, X_{n-2} \}$ at $0$, and let $\{Y_{n-1}, Y_n\}$ be the special Levi orthogonal frame given by \rp{Prop::alt_compl_basis}. Let
\[
r^{\Hc}_{n-1} = \RE \, \text{or} \, \IM\blb \Ls_{p,q} \pa r_1 \brb, \quad
\Ls_{p, q} \pa r_1
= L_1 \cdots L_{p-1} \ov L_1 \cdots \ov L_{q-1} \pa r_1([L_p, \ov L_q]),
\]
where each $L_i$ is some fixed vector of the form $\xi_{n-1} Y_{n-1} + \xi_n Y_n \in E_{\Hc}$. Let
\begin{equation} \label{Tn_ast}
 T^{[n]}_\ast = d_{n-1} Y_{n-1} + Y_n, \qquad d_{n-1} =
   - \frac{Y_n r_{n-1}}{Y_{n-1} r_{n-1}}.
\end{equation}
Then $T^{[n]}_\ast \in \Ts^{\Hc}_n$. Now, suppose $Y_\all$ takes the form
\[
  Y_\all =  V_\all + \sum_{j=2}^{p+1} h_\all^j  V_j.
\]
Then the coefficients of $\pp{}{z_j}$ in $T^{[n]}_\ast$ are given by the same formula for $a_l$, with $O_\all^j$ replaced by $h_\all^j$.
\end{proof}
\begin{prop} \label{Prop::Ln_coef_vord}
 Let $a_l$ be the coefficient of $\pp{}{z_l}$ in $L_\ast^{[n]}$, given as in \rp{Prop::L^[n]}.
Then the following are true.
\begin{gather*}
  a_1 \in \Msc \left( 1 - \frac{1}{\mf_n}; \Mf \right); \quad a_j \in \Msc^+ \left( \yh - \frac{1}{\mf_n}; \Mf \right), \quad 2 \leq j \leq n-2; \\
  a_{n-1} \in \Msc^+ \left( \frac{1}{\mf_{n-1}} - \frac{1}{\mf_n}; \Mf \right).
\end{gather*}
For an arbitrary fixed initial strong frame $\Hc$, let $T_\ast^{[n]} \in \Ts_n^\Hc$ be given by \re{Tn_ast}. Then the same estimates hold for the coefficients of $\pp{}{z_l}$ in $T_\ast^{[n]}$.
\end{prop}
\begin{rem}
The estimates above are stronger than the ones given by \cite[Proposition~3.2]{Catlin84}, which proves only that $a_l \in \Msc \left(\frac{1}{\la_l} - \frac{1}{\la_n} \right)$, for $1 \leq l \leq n$.
\end{rem}
\begin{proof}
  Recall that $L_\ast^{[n]} = c_{n-1} \wti V_{n-1} + \wti V_n$. The condition $L^{[n]}_\ast r_{n-1} =0$ gives
\[
  c_{n-1} = - \frac{\wti V_n r_{n-1}}{\wti V_{n-1} r_{n-1}}.
\]
The denominator is a smooth unit. Expand the numerator
\[
  \wti V_n r_{n-1} = V_n r_{n-1} + \sum_{j=2}^{n-2} O^j_n V_j(r_{n-1}).
\]
By \rp{Prop::r_n-1_zn_der_vord}, we have
\[
\pp{r_{n-1}}{\hat z_n} \in \Msc^+ \left( \frac{1}{\mf_{n-1}} - \frac{1}{\mf_n}; \Mf \right).
\]
Hence
\[
  V_n r_{n-1} \in \Msc^+ \left( \frac{1}{\mf_{n-1}} - \frac{1}{\mf_n}; \La \right), \quad
\left( \text{Recall $V_n = \pp{}{z_n} - \pp{r_1}{z_n} \left( \pp{r_1}{z_1} \right)^{-1} \pp{}{z_1} $} \right).
\]
By \rl{Lem::O^j_all_vord}, $\nu(O^j_n) > \yh - \frac{1}{\mf_n}$, while $V_j r_{n-1}$ is smooth. Hence we get
\[
 \nu_\La \left( O^j_n V_j (r_{n-1}) \right) > \yh - \frac{1}{\mf_n} >  \frac{1}{\mf_{n-1}} - \frac{1}{\mf_n}.
\]
Thus $\wti V_n r_{n-1} \in \Msc^+ (\frac{1}{\la_{n-1}} - \frac{1}{\la_n}; \Mf) $. Division by $\wti V_{n-1} r_{n-1}$ gives
\[
  c_{n-1} \in \Msc^+ \left( \frac{1}{\mf_{n-1}} - \frac{1}{\mf_n}; \Mf \right).
\]
By \rl{Lem::O^j_all_vord}, $\nu(O^j_{n-1}) > \yh - \frac{1}{\mf_{n-1}}$. Hence
\[
  c_{n-1} O^j_{n-1} \in \Msc^+ \left( \yh - \frac{1}{\mf_n}; \Mf \right).
\]
Since $O^j_n \in \Msc^+(\yh - \frac{1}{\mf_n})$, we have shown that
\[
  a_j \in \Msc^+ \left( \yh - \frac{1}{\mf_n}; \Mf \right),  \quad 2 \leq j \leq n-2.
\]

By \rp{Prop::r_n-1_zn_der_vord} the above estimate for $a_j$, we have
\[
  \nu_\Mf \left( \pp{r_{n-1}}{z_n} \right) > \frac{1}{\mf_{n-1}} - \frac{1}{\mf_n}; \quad \nu_\Mf \left( a_j V_j (r_{n-1}) \right)
  > \yh - \frac{1}{\mf_n} > \frac{1}{\mf_{n-1}} - \frac{1}{\mf_n}, \quad 2 \leq j \leq n-2.
\]
Hence
\[
  a_{n-1} \in \Msc^+ \left( \frac{1}{\mf_{n-1}} - \frac{1}{\mf_n}; \Mf \right).
\]
Finally, we estimate the vanishing order of $a_1$.
 \[
a_1 (z)= -a_n (z) \pp{r_1}{z_n} - a_{n-1} (z) \pp{r_1}{z_{n-1}} - \sum_{j=2}^{n-2} a_j(z) \left( \pp{r_1}{z_j} \right)\left( \pp{r_1}{z_1} \right)^{-1}.
\]
Now,
\begin{gather*}
  \nu_\Mf \left(a_n (z) \pp{r_1}{z_n} \right)
\geq 1 - \frac{1}{\mf_n};
  \\
  \nu_\Mf \left( a_{n-1} (z) \pp{r_1}{z_{n-1}} \right) = \nu_\Mf (a_{n-1}) + \nu_\Mf \left( \pp{r_1}{z_{n-1}}\right)
  > \frac{1}{\mf_{n-1}} - \frac{1}{\mf_n} + 1 - \frac{1}{\mf_{n-1}} = 1 - \frac{1}{\mf_n};
  \\
  \nu_\Mf \left( a_j(z) \pp{r_1}{z_j} \right)
  =\nu_\Mf(a_j) + \nu_\Mf \left( \pp{r_1}{z_j} \right) > \yh - \frac{1}{\mf_n} + \yh = 1- \frac{1}{\mf_n}, \quad 2 \leq j \leq n-2.
\end{gather*}
Hence
\[
  a_1 \in \Msc \left( 1 - \frac{1}{\mf_n}; \Mf \right).
\]
\end{proof}

\Needspace{10\baselineskip}
\section{Proof of the multitype equivalence}
In this section, we assume that the Catlin multitype and the commutator multitype are finite. We write $\Mf = (\mf_1, \dots, \mf_n) = \Mf_0$ for the multitype of the defining function at $0$. We shall fix an initial strong frame $\Sc=\{ V_2, \dots, V_{p+1}\}$ for the boundary system. All the results nevertheless hold for an arbitrary initial strong frame. In particular, we show that for any boundary system $\Bs$ used to define the commutator multitype $\Cf_{\Bs}$, we have $\Cf_{\Bs} = \Mf$.
\subsection{Levi rank \texorpdfstring{$=n-2$}{= n-2}}
By \rc{Cor::r1_nf_s-w}, we have normalized defining function
\begin{equation} \label{rank_n-2_r1_nf}
 r_1(z) = 2 \RE z_1 + \sum_{j=2}^{n-1} |z_j|^2
  + Q(z_n, \ov z_n) + R_{\Mf>1}(z).
\end{equation}
Here $Q$ has weight $1$ and has no pluriharmonic terms.
By \rp{Prop::p+2_block_term} and \rp{Prop::la_p+2_even}, $r_1$ contains at least one monomial of the form
\[
  c_{\all,\beta} z_n^\all \ov z_n^\beta, \quad \all + \beta = \mf_n = 2 \ell.
\]
We call $(\all,\beta)$ an \emph{$\mf_{n}$-minimal pair}. For example, we can take $\all = \beta = \ell$ from a balanced monomial $c |z_n|^{2\ell}$ (cf.~\cite[Corollary~1.2]{BNZ18}).

\begin{prop} \label{Prop::ti_Vn_ser}
Let $r_1$ be of the normal form \re{rank_n-2_r1_nf}. Let $(\all,\beta)$ be a $\mf_n$-minimal pair. Let
\[
  \Ls_{\all,\beta} \pa r_1
 := L_1 \cdots L_{\all-1} \ov L_1 \cdots \ov{L_{\beta-1}} \pa r_1([L_\all, \ov L_\beta]),
\]
where each $L_i$ is an arbitrary fixed vector field in $\Ts_n$. Then
\[
   \Ls_{\all,\beta} \pa r_1 = u_{\all,\beta}(z) \frac{\pa r_1}{\pa z_n^{\all} \ov z_n^\beta} + R_{\Mf >0 }, \quad u_{\all,\beta}(0) \neq 0.
\]
In particular,
\begin{equation} \label{tiVn_list_reduc_der}
 \Ls_{\all,\beta} \pa r_1 (0) = C_{\all,\beta} \frac{\pa r_1}{\pa z_n^{\all} \ov z_n^\beta}(0) \neq 0
\end{equation}
Moreover, $\Ls \pa r_1 (0) =0 $, for any such list with length less than $\mf _n$.
\end{prop}
\begin{proof}
The proof is similar to that of \rp{Prop::r_n-1} but simpler. A vector field in $\Ts_n$ can be written as $u \wti V_n$, where $u$ is a non-vanishing smooth function near $0$.
Recall from \re{til_Vi_exp} that
\begin{equation}
 \wti V_n = \sum_{l=1}^n e_l \pp{}{z_l},
\end{equation}
where
\begin{gather}
\nn
e_{n} = 1 + O_{n}(z),
\qquad
e_l = O^l_n (z), \quad l \in \{2, \dots, n -1 \};
\\ \label{ti_Vn_e1}
e_1 = u^{-1} \bblb - \bl 1 + O_{n}(z) \br \pp{r_1}{z_{n}} - \sum_{2 \leq j \leq n-1} O^j_{n} (z) \pp{r_1}{z_j} \bbrb, \quad u(z) = \pp{r_1}{z_1}.
\end{gather}
Using formula in \rp{Prop::brak_norm_comp} with $\all=n$, we can write
\begin{equation} \label{ti_Vn_ser_exp1}
\Ls_{\all,\beta} \pa r_1
= \sum
O^{\mu,\mu'}_{n}
\left( \prod^{\gm} D e_{[J]} \right)
\left( \prod^{s} D e_1 \right)
\frac{\pa r_1}{\pa \hat z_n^{m} \pa \hat z_j^\gm \pa \hat z_1^s},
\end{equation}
\begin{gather*}
\prod^{\gm} D e_{[J]}
= \pp{O^{j_1}_{n}}{\hat z_n^{\nu_1} \pa \hat z_{k_1}^{\mu_1} } \cdots \pp{O^{j_\gm}_{n}}{\hat z_n^{\nu_\gm} \pa \hat z_{k_\gm}^{\mu_\gm}} ;
\qquad
\prod^{s} D e_1 = \pp{e_1}{\hat z_{n} ^{\nu_1'} \pa \hat z_{l_1}^{\mu_1'} } \cdots \pp{e_1}{\hat z_n^{\nu_s'} \pa \hat z_{l_s}^{\mu_s'}},
\end{gather*}
where
\[
  j_1, \dots, j_\gm \in \{ 2,\dots, n-1 \}, \qquad
  k_1, \dots, k_{\gm}, \;
  l_1, \dots, l_s
  \in \{ 1, \dots, n \} \sm \{n \}.
\]
The indices satisfy
\begin{equation} \label{ti_Vn_ser_ind}
 m + \gm + s + \sum_{i=1}^\gm (\nu_i+\mu_i)
 + \sum_{i=1}^s (\nu_i' + \mu_i')  = \mf _{n}.
\end{equation}

As in the proof of \rp{Prop::r_n-1}, we may assume that all $\mu_i,\mu_i'$ are zero and there is no factor $O^{\mu,\mu'}_{n-1}$.
We first show that
\begin{equation} \label{ti_Vn_ser_s=0}
\prod^{s} D e_1
 \frac{\pa r_1}{\pa \hat z_n^{m} \pa \hat z_j^\gm \pa \hat z_1^s}(0) \neq 0 \quad \implies s =0.
\end{equation}
Assume for contradiction that $s \geq 1$. By \rl{Lem::z1_coef_vord}~\ref{item:normal-coefficient},
\begin{equation} \label{e1_zn_der_nv}
   \pp{e_1}{\hat z_n^{\nu'}}(0) \neq 0 \quad \implies \quad
  \frac{\nu'+1}{\mf _n} \geq 1.
\end{equation}
Moreover,
\begin{align*}
  \frac{\pa r_1}{\pa \hat z_n^{m} \pa \hat z_j^\gm \pa \hat z_1^s}(0) \neq 0 &\implies m + \gm + s \geq 3.
\end{align*}
The last condition, together with \re{ti_Vn_ser_ind} gives
\[
  \nu' \leq \mf _n - 3,
\]
and hence
\[
  \frac{\nu'+1}{\mf _n} < 1
\]
which contradicts \re{e1_zn_der_nv}. This proves \re{ti_Vn_ser_s=0} and expression \re{ti_Vn_ser_exp1} reduces to
\[
  \Ls_{\all,\beta} \pa r_1
= \sum
\left( \prod^{\gm} D e_{[J]} \right)
\frac{\pa r_1}{\pa \hat z_n^{m} \pa \hat z_j^\gm} + R_{\Mf >0 },
\quad
\prod^{\gm} D e_{[J]}
= \pp{O^{j_1}_{n}}{\hat z_n^{\nu_1}} \cdots \pp{O^{j_\gm}_{n}}{\hat z_n^{\nu_\gm} },
\]
where the indices satisfy
\begin{equation} \label{ti_Vn_ser_ind2}
 m + \gm + \sum_{i=1}^\gm \nu_i
 = \mf _{n}.
\end{equation}
Next, we show that
\begin{equation} \label{ti_Vn_ser_gm=0}
\prod^{\gm} D e_{[J]}
 \frac{\pa r_1}{\pa \hat z_n^{m} \pa \hat z_j^\gm}(0) \neq 0 \quad \implies \gm =0.
\end{equation}
Assume for contradiction that $\gm \geq 1$. In view of \rl{Lem::O^j_all_vord} applied for $p=n-2$ and $\all=n$, we have
\[
  \prod^{\gm} D e_{[J]}(0) \neq 0
  \implies
  \pp{O^{j_i}_{n}}{\hat z_n^{\nu_i}} (0) \neq 0 \implies
  \frac{\nu_i}{\mf _n} > \yh - \frac{1}{\mf _n}, \quad \text{for each $1 \leq i \leq \gm$}.
\]
The weight condition (for $\gm>0$) gives
\[
  \frac{\pa r_1}{\pa \hat z_n^{m} \pa \hat z_j^\gm}(0) \neq 0 \implies
  \frac{m}{\mf _n} + \frac{\gm}{2} \geq 1.
\]
Thus non-vanishing of the quantity in \re{ti_Vn_ser_gm=0} implies that
\[
  \frac{m+\gm+\sum_{i=1}^\gm \nu_i}{\mf _n}
  + \frac{\gm}{2} > \frac{\gm}{2} + 1
  \implies \frac{m+\gm+\sum_{i=1}^\gm \nu_i}{\mf _n} > 1.
\]
On the other hand, by \re{ti_Vn_ser_ind2}
\[
  \frac{m+\gm+\sum_{i=1}^\gm \nu_i}{\mf _n}
  \leq \frac{\mf _n}{\mf _n} = 1,
\]
which is a contradiction. This proves \re{ti_Vn_ser_gm=0}. Consequently, we have
\[
 \Ls_{\all,\beta} \pa r_1 =
 \frac{\pa r_1}{\pa \hat z_n^{m}} + R_{\Mf >0 }
 = \frac{\pa Q}{\pa z_n^{\all} \ov z_n^\beta} + \ti R_{\Mf >0}.
 \qedhere
\]
\end{proof}
\begin{prop}\label{prop:corank-one}
 Let $M \subset \C^n$ be a $C^\infty$-smooth pseudoconvex hypersurface near $0$, with locally defining function $r_1$. Assume that the rank of the Levi form $\Lc r_1$ at $0$ is $n-2$. Suppose either $\cf_n(0)$ or $\mf_n(0)$ is finite, then so is the other, and $\cf_n(0) = \mf_n(0)$.
\end{prop}
\begin{proof}
Let $\hat L$ be a vector field in $\ms T^n$, then $\hat L = u \wti V_n$ for some smooth, non-vanishing function $u$. We have
\[
 \hat L = \sum_{k=2}^n c_k \wti V_k, \quad
\pa \db r(\hat L,\ov{\wti V_j}) \equiv 0, \quad 2 \leq j \leq n-1.
\]
Using $ \pa \db r(\wti V_j, \wti V_n) \equiv 0$ for $2 \leq j \leq n-1$, we get
\[
  0 = \sum_{k=2}^n c_k \pa \db r(\wti V_k, \ov{\wti V_j})
  = \sum_{k=2}^{n-1} c_k \pa \db r(\wti V_k, \ov{\wti V_j})
  = \sum_{k=2}^{n-1} c_k \pa \db r(V_k, \ov{V_j}), \quad 2 \leq j \leq n-1.
\]
Since the matrix $A_{k,\ov j} = \pa \db r(V_k, \ov{V_j})$ is invertible near $0$, $c_k \equiv 0$ for $2 \leq k \leq n-1$. Thus $\hat L = c_n \wti V_n$.
Set
\[
  \hat \Ls_{\all,\beta} \pa r_1
 := L_1 \cdots L_{\all-1} \ov L_1 \cdots \ov{L_{\beta-1}} \pa r_1([L_\all, \ov L_\beta]), \quad L_i = \hat L \quad \text{or} \quad \ov{\hat L}.
\]
Then the proofs of \rp{Prop::r_n-1} and \rp{Prop::ti_Vn_ser} show that
\[
   \hat \Ls_{\all,\beta} \pa r_1 (0) \neq 0
  \quad
   \text{whenever $(\all,\beta)$ is an $\mf_n$-minimal pair}
\]
and
\[
   \hat \Ls_{\all',\beta'} \pa r_1(0) = 0 \quad \text{for all $\all',\beta'$ with $\all'+\beta' < \mf_n$. }
\]
Since this holds for arbitrary $\hat L \in \Ts_n$, we see that  we have $\cf_n(0) = \mf _n(0)$.
\end{proof}

\subsection{Levi rank \texorpdfstring{$=n-3$}{= n-3}}
By \rc{Cor::r1_nf_s-w}, there exists a  normal form for $r_1$ compatible with the multitype $\Mf = (\mf _1, \dots, \mf _n)$:
\begin{equation} \label{rank_n-3_r1_nf}
 r_1(z) = 2 \RE z_1 + \sum_{j=2}^{n-2} |z_j|^2
  + Q(w, \ov w) + R_{\Mf>1}(z), \quad w=(z_{n-1},z_n).
\end{equation}
By \rc{Cor::z_p+2_term}, $r_1$ contains at least one monomial of the form
\[
  c_{\all,\beta} z_{n-1}^{\all} \ov z_{n-1}^\beta, \quad \all + \beta = \mf_{n-1}.
\]
We say that $(\all,\beta)$ is an $\mf_{n-1}$-minimal pair.

\begin{prop} \label{Prop::L_[n-1]_ser}
Let $r_1$ be of the form \re{rank_n-3_r1_nf}, and let $(\all,\beta)$ be an $\mf_{n-1}$-minimal pair.
\begin{enumerate}[(i)]
\item
Let
\[
  \Ls^{[n-1]}_{\all,\beta} \pa r_1
 := L_1 \cdots L_{\all-1} \ov L_1 \cdots \ov{L_{\beta-1}} \pa r_1([L_\all, \ov L_\beta]),
\]
where each $L_i = \wti V_{n-1} \in \Ts_{n-1}$. Then
\begin{equation} \label{tiV_n-1_list_reduc_der}
  \Ls^{[n-1]}_{\all,\beta} \pa r_1 (0) = \frac{\pa^{\all+\beta} r_1}{\pa z_{n-1}^{\all} \pa \ov z_{n-1}^{\beta}}(0).
\end{equation}
\item
Let
\[
  \Ls \pa r_1
 := L_1 \cdots L_{\ell-2} \pa r_1([L_{\ell-1}, \ov L_{\ell}]),
\]
where each $L_i$ is either $L_\ast$ or $\ov L_\ast$ for some fixed vector field $L_\ast$ in $\Ts_{n-1}$.
Then $\Ls \pa r_1 (0) =0$, if $\ell =
\left| \Ls \right| < \mf _{n-1}$.
\end{enumerate}
\end{prop}
\begin{proof}
(i) Observe that
\[
  \Ls_{\all,\beta} \pa r_1
  = \wti V_{n-1} \Ls_{\all-1,\beta} \pa r_1
\]
By \re{Ls'_r_n-1_decomp}, we have
\[
  \wti V_{n-1} \Ls_{\all-1,\beta} \pa r_1 = \left( \pp{}{z_{n-1}}
  + O(z)D^1 \right) \left( \frac{\pa^{\all+\beta-1} r_1}{\pa z_{n-1}^{\all-1} \pa \ov z_{n-1}^{\beta}} + R_ {\La >\frac{1}{\mf_{n-1}} } \right)
\]
Hence
\[
  \Ls_{\all,\beta} \pa r_1(0)
  = \frac{\pa^{\all+\beta} r_1}{\pa z_{n-1}^{\all} \pa \ov z_{n-1}^{\beta}} (0) \neq 0.
\]
(ii) Note that a vector $L_\ast$ in $\Ts^{n-1}$ takes the form
\[
  L_\ast = c_{n-1} \wti V_{n-1} + c_n \wti V_n.
\]
Define the list $\Ls_{\all,\beta} \pa r_1$ using $L_\ast$ and $\ov{L_\ast}$.
By \rp{Prop::r_n-1_mix},
\[
  \Ls_{p,q} \pa r_1 (0)
  = \sum_{\substack{p_1 + p_2= p \\ q_1 + q_2= q}} \frac{\pa^{p+q} r_1}{\pa z_{n-1}^{p_1} \pa \ov z_{n-1}^{q_1} \pa z_n^{p_2} \pa \ov z_n^{q_2} }(0).
\]
If $p+q< \mf_{n-1}$, then
\[
  \frac{p_1 + q_1}{\mf_{n-1}}
  + \frac{p_2 + q_2}{\mf_n} \leq \frac{p+q}{\mf_{n-1}} < 1.
\]
Hence, all the terms in the sum vanish and $\Ls^{[n-1,n]}_{p,q} \pa r_1 (0) = 0$. \qedhere
\end{proof}
From the above result, we immediately obtain the following.
\begin{prop} \label{Prop::rank=n-3_n-1_type}
 Let $M \subset \C^n$ be a $C^\infty$-smooth pseudoconvex hypersurface near $0$, with locally defining function $r_1$. Assume that the rank of the Levi form $\Lc r_1$ at $0$ is $n-3$. Then $\cf_{n-1}(0) = \mf_{n-1}(0)$.
\end{prop}
From now on, we shall fix a vector field $\hat L^{[n-1]} \in \Ts_{n-1}$ and a non-vanishing list of length $\mf_{n-1}$:
\[
\Ls_{\all_0,\beta_0} \pa r_1
= L_1 \cdots L_{\all_0-1} \ov L_1 \cdots \ov{L_{\beta_0-1}} \pa r_1([L_{\all_0}, \ov L_{\beta_0}]), \quad L_i = \hat L^{[n-1]},
\]
where $\all_0 + \beta_0 =\mf_{n-1}$ and $\Ls_{\all_0,\beta_0} \pa r_1(0) \neq 0$.
\begin{defn} \label{def:minimal-tuple}
 We call $(\all_0, \beta_0, \all_1, \beta_1)$ an \emph{$(\mf_{n-1}, \mf_n)$-minimal tuple} if $r_1$ contains a $\Mf$ weight $1$ monomial of the form
\[
  c z_{n-1}^{\all_0} \ov z_{n-1}^{\beta_0}  z_{n}^{\all_1} \ov z_{n}^{\beta_1},
  \quad
  \frac{\all_0 + \beta_0}{\mf_{n-1}}
+ \frac{\all_1 + \beta_1}{\mf _n}
= 1, \quad \all_1 + \beta_1 >0.
\]
When $\all_0, \beta_0 \geq 1$, we set the corresponding list as
\[
  \Ls \pa r_1(z) =  T_{1} \cdots T_{\all_1} \ov{T_{1}} \cdots \ov{T_{\beta_1}} L_{1} \cdots L_{\all_0-1} \ov L_{1} \cdots \ov L_{\beta_0-1} \pa r([L_{\all_0}, \ov{ L_{\beta_0}}]),
\]
where each $T_i$ is some fixed vector field $L^{[n]}$ in $\Ts_n$, and each $L_j = \hat L^{[n-1]} \in \Ts_{n-1}$.
When $\all_0 = \beta_0 = 0$, we set
\[
  \Ls \pa r_1(z) =  T_{1} \cdots T_{\all_1-1} \ov{T_{1}} \cdots \ov{T_{\beta_1-1}} L_{1} \pa r([L_{\all_1}, \ov{ L_{\beta_1}}]),
\]
We call $\Ls$ an \emph{$(\mf_{n-1}, \mf_n)$-minimal list}.
\end{defn}

\begin{lemma} \label{Lem::n-adm_tuple}
Let $r_1$ be of the form \re{rank_n-3_r1_nf}. There exists at least one $(\mf_{n-1}, \mf_n)$-minimal tuple $(\all_0, \beta_0, \all_1, \beta_1)$.
\end{lemma}
\begin{proof}
Assume to the contrary that no such tuple exists. Denote by $\As_n$ the set of monomials $P$ involving $z_n$ or $\ov z_n$, such that the weighted order of the first $n-1$ variables in $P$ is less than $1$.
By assumption, every monomial $P$ in $\As_n$ satisfies $|P|_\Mf > 1$, and therefore can be written as
\[
  P(z) = \prod_{j=1}^n \hat z_j^{l_j}, \qquad \sum_{j=1}^{n-1} \frac{l_j}{\mf_j} < 1,
  \quad \sum_{j=1}^n \frac{l_j}{\mf_j} > 1, \quad l_n >0.
\]
Consider $|P|_{\Mf}$ as a function of $\mf_n$, while fixing all the other variables. Denote this function by $\La_P(t)$. Then $\La_P$ is a continuous, strictly decreasing function of $t$, and it satisfies
\[
  \La_P(\mf_n) > 1, \quad \La_P(\infty) < 1.
\]
Choose a monomial $P_\ast$ in $\As_n$ with the smallest weighted order in the first $n-1$ variables , that is, the smallest $ \sum_{j=1}^{n-1} \frac{l_j}{\mf_j}$, and set $B = |P_\ast|_{\Mf}$.

Let $\As^{[1,B]}_n$ be the set of all such polynomials $P$ in $\As_n$ with $|P|_\Mf \in [1,B]$. In particular, $P_\ast \in \As^{[1,B]}_n$. The cardinality of $\As^{[1,B]}_n$ is finite. For each $P \in \As^{[1,B]}_n$, there exists a $\del(P) >0$ such that $\La_P \bl \mf _n + \del(P) \br = 1$. Let $\del_0 = \min_{P \in \As^{[1,B]}_n} \del(P)$. Since $\La_P$ is decreasing function for each $P$, we have
\begin{equation} \label{LaP_>1}
 \La_P \bl \mf _n + \del_0 \br  \geq 1, \quad \forall \; P \in \As^{[1,B]}_n.
\end{equation}
Let $\hht \mf_n := \mf_n + \del_0$. Then
\[
  \hht \Mf = (\mf_1, \dots, \mf_{n-1}, \hht \mf_n) \in \Gm_n.
\]
In view of \re{LaP_>1}, we have $|P|_{\hht \Mf} \geq 1$ for all $P \in \As^{[1,B]}_n$.

On the other hand, if $\ti P \in \As_n \sm \As^{[1,B]}_n$, then $|\ti P|_\Mf > |P_\ast|_\Mf = B $. Let $\ti l_n$ (resp. $l^\ast_n$) be the total power of $z_n$ and $\ov z_n$ in $\ti P$ (resp. $P_\ast$).
Consider two cases. If $\ti l_n \leq l^\ast_n$, then
\[
  \ti \Del = \frac{\ti l_n}{\mf_n} - \frac{\ti l_n}{\hht \mf_n} \leq  \frac{l^\ast_n}{\mf_n} - \frac{l^\ast_n}{\hht \mf_n} = \Del_\ast.
\]
which implies $|\ti P|_{\hht \Mf}
= |\ti P|_{\Mf} - \ti \Del > |P_\ast|_{\Mf} - \Del_\ast = |P_\ast|_{\hht \Mf} \geq 1$.
Alternatively, suppose $\ti l_n > l_n^\ast$. Let $\del_\ast = \del(P_\ast)$. By our choice of $P_\ast$ and the fact that $P_\ast \in \As^{[1,B]}_n$, we get
\[
 |\ti P|_{\hht \Mf} = \sum_{j=1}^{n-1} \left( \frac{\ti l_j}{\mf_j} \right) + \frac{\ti l_n}{\mf_n + \del_0} \geq \sum_{j=1}^{n-1} \left( \frac{\ti l_j}{\mf_j} \right) + \frac{\ti l_n}{\mf_n + \del_\ast}
  > \sum_{j=1}^{n-1} \left( \frac{l^\ast_j}{\mf_j} \right) + \frac{l_n}{\mf_n + \del_\ast} = 1.
\]
Hence we have shown that $|P|_{\hht \Mf} \geq 1$ for all $P \in \As_n$.

If $P \notin \As_n$, then
\[
  \text{Either} \quad \sum_{j=1}^{n-1} \frac{l_j}{\mf_j} \geq 1, \quad \text{or} \quad l_n = 0.
\]
In the first case $|P|_{\hht \Mf} \geq 1$. In the second case $|P|_{\hht \Mf} = |P|_{\Mf} \geq 1$.

In summary, we have shown that every monomial  has order at least $1$ with respect to the weight
\[
  \hht \Mf = (1, 2, \dots, 2, \mf _{n-1}, \hht \mf_n) > \Mf =  (1, 2, \dots, 2, \mf _{n-1}, \mf_n)
\]
which means $\hht \Mf$ is a distinguished weight larger than $\Mf$, a contradiction.
\end{proof}
\begin{lemma} \label{Lem::wgt1_n-adm_bal_term}
 In the normal form \re{rank_n-3_r1_nf} of $r_1$, there exists one monomial in the weight $1$ block $Q$ that takes the form
\begin{equation} \label{balanced_ab_term}
  c_{ab} |z_{n-1}|^{2a} |z_{n}|^{2b}, \quad c>0, a \geq 0, b \geq 1.
\end{equation}
\end{lemma}
\begin{proof}
 To simplify notation we denote $u = z_{n-1}$ and $v = z_n$. By \rl{Lem::n-adm_tuple}, $Q(u,v)$ depends genuinely on $v$. By \rc{Cor::r1_nf_s-w}, $Q$ is plurisubharmonic and contains no pluriharmonic terms. Hence
 its complex Hessian
 \[
\begin{pmatrix}
  Q_{u \ov u} & Q_{u \ov v}
\\
  Q_{v \ov u} & Q_{v \ov v}
\end{pmatrix}
\]
is positive semi-definite at every point. In particular,
\[
  H(u,v) = \frac{\pa^2 Q}{\pa v \pa \ov v} \geq 0.
\]
We claim that $H \not\equiv 0$. Suppose $Q_{v \ov v}\equiv 0$. Nonnegativity of the determinant gives
\[
  0 \leq Q_{u \ov u} Q_{v\ov v} - |Q_{u \ov v}|^2
  = - |Q_{u \ov v}|^2.
\]
Therefore $Q_{u \ov v} \equiv 0$ and $Q_{v \ov u} \equiv 0$. This implies that $Q_v$ is a holomorphic polynomial. Let
\[
  G (u,v) = \int_0^v Q_v (x,w) \, dw.
\]
It is clear that $G$ is holomorphic in $(u,v)$, and moreover
\[
  G_v = Q_v, \qquad G(u,0) = 0.
\]
Consider $ E = Q - G - \ov G$.
Because $G$ is holomorphic,
\[
  E_v = Q_v - G_v = 0.
\]
Also $E$ is real-valued, so $E_{\ov v} = 0$. Hence $E$ is independent of $v, \ov v$. Evaluating at $v=0$ gives $E(u,0) = Q(u,0)$, and we can write
\begin{equation} \label{QG_decomp}
   Q(u,v) = Q(u,0) + 2 \RE G(u,v).
\end{equation}
We now use the fact that $Q$ contains no purely holomorphic or anti-holomorphic monomials. Every monomial in $G$ is purely holomorphic and contains $v$, since $G(u,0) = 0$. Such monomials cannot cancel against $Q(u,0)$, which is independent of $v$. Hence equation \re{QG_decomp} forces $G \equiv 0$, and
\[
  Q(u,v) = Q(u,0).
\]
But this contradicts with the fact that $Q$ genuinely depends on $v$. This proves that $Q_{v \ov v} \not\equiv 0$.

Let $c_{aa'bb'}$ denote the coefficient of
\[
  u^{a} \ov u^{a'} v^b \ov v^{b'} \quad \text{in $Q$}, \quad \frac{a+a'}{\mf_{n-1}} + \frac{b+b'}{\mf_{n}} = 1.
\]
Averaging $H$ over independent rotations of $u$ and $v$:
\begin{align*}
&\frac{1}{(2\pi)^2} \int_0^{2 \pi} \int_0^{2 \pi} H \bl re^{i \thh}, se^{i \phi} \br \, d \thh \, d \phi
\\ \qquad &=
\sum_{a, a' \geq 0; \, b, b' \geq 1}
c_{aa'bb'} b b'
\left( \frac{1}{2\pi} \int_0^{2 \pi} r^{a+a'} e^{i \thh(a-a')} d \thh \right)
\left(\frac{1}{2\pi} \int_0^{2 \pi} s^{b+b'-2} e^{i \thh(b-b')} d \thh  \right)
\\ \qquad &= \sum_{a \geq 0; \, b \geq 1} c_{ab} b^2 r^{2a} s^{2b-2},
\end{align*}
Because $H \geq 0$ and $H \not\equiv 0$, this average is strictly positive for some $r,s >0$. Hence at least one coefficient $c_{ab}$ is positive. The corresponding monomial is exactly \re{balanced_ab_term}.
\end{proof}

\begin{lemma} \label{Lem::F_van_ord}
  Let
 \[
  F:= L_{1} \cdots L_{\all_0-1} \ov L_{1} \cdots \ov L_{\beta_0-1}
  \pa r_1([L_{\all_0}, \ov{ L_{\beta_0}}]),
  \] where each $L_i$ is $L^{[n-1]} = \wti V_{n-1}$.
Set $m_0 = \all_0 +\beta_0$.
Let $\La = (\la_1, \dots, \la_n)$ be a distinguished weight in the normal form of $r_1$. Suppose $t, m_1, \gm$ satisfy
\begin{equation} \label{t_m1_gm_ass}
 \frac{t}{\la_n} + \frac{m_0+m_1}{\la_{n-1}} + \frac{\gm}{2} \leq 1.
\end{equation}
Then
\begin{equation} \label{F_der=r1_der}
  \frac{\pa F}{\pa \hat z_n^t \pa \hat z_{n-1}^{m_1} \pa \hat z_j^\gm}(0)
  = \frac{\pa r_1}{\pa \hat z_n^t \pa \hat z_{n-1}^{m_1+m_0} \pa \hat z_j^\gm}(0).
\end{equation}
In particular,
\[
  \frac{\pa F}{\pa \hat z_n^t \pa \hat z_{n-1}^{m_1} \pa \hat z_j^\gm}(0) \neq 0
   \quad \implies \frac{t}{\la_n} + \frac{m_0+m_1}{\la_{n-1}} + \frac{\gm}{2} \geq 1 \;  (\text{$> 1$ if $\gm >0$}).
\]

\end{lemma}
\begin{proof}

Recall that
\[
   L^{[n-1]} = \wti V_{n-1}
   = \pp{}{z_{n-1}} + b_1 \pp{}{z_1} + \sum_{2 \leq j \leq n-2 } b_j \pp{}{z_j} ,
\]
where
\[
b_j =  O^j_{n-1} (z),
\quad
b_1 = u^{-1} \bblb - \pp{r_1}{z_{n-1}} - \sum_{2 \leq j \leq n-2} O^k_{n-1} (z) \pp{r_1}{z_j} \bbrb.
\]
By \rp{Prop::brak_norm_comp} and the expression for $\wti V_{n-1}$, we can write
\begin{equation} \label{F_der_expan}
  \frac{\pa F}{\pa \hat z_n^t \pa \hat z_{n-1}^{m_1} \pa \hat z_j^\gm}
= \sum O^{[\mu,\mu']}_{n-1} \left( \prod^{\gm'} Db_J \right) \left( \prod^s Db_1 \right)
 \frac{\pa r_1}{\hat z_n^{\tau''} \pa \hat z_{n-1}^{m'+m''} \pa \hat z_j^{\gm'+\gm''} \pa \hat z_1^s},
\end{equation}
\begin{gather}
\prod^{\gm'} Db_J = \pp{O^{j_1}_{n-1}}{\hat z_n^{\tau_1}
\pa \hat z_{n-1}^{\nu_1+\eta_1} \pa \hat z_{p_1}^{\si_1}
\pa \hat z_{l_1}^{\mu_1} }
\cdots \pp{O^{j_{\gm'}}_{n-1}}{\hat z_n^{\tau_{\gm'}} \pa \hat z_{n-1}^{\nu_{\gm'} + \eta_{\gm'}} \pa \hat z_{p_{\gm'}}^{\si_{\gm'}} \pa \hat z_{l_{\gm'}}^{\mu_{\gm'}}};
\\
\prod^s Db_1 =
 \frac{\pa b_1}{\pa \hat z_n^{\tau_1'} \pa \hat z_{n-1}^{\nu_1'+ \eta_1'} \pa \hat z_{q_1}^{\si_1'} \pa \hat z^{\mu_1'}_{e_1}}
 \cdots
\frac{\pa b_1}{\pa \hat z_n^{\tau_s'} \pa \hat z_{n-1}^{\nu_s' + \eta_s'}
\pa \hat z_{q_s}^{\si_s'}
\pa \hat z^{\mu_s'}_{e_s}},
\end{gather}
where
\[
   p_1, \dots, p_{\gm'},
   \; q_1, \dots, q_s,
   \; j_1, \dots, j_{\gm'}
   \in \{ 2,\dots, n-2 \},
\]
and
\[
 l_1, \dots, l_{\gm'}, \; e_1, \dots, e_s \in \{ 1, \dots, n-2 \}.
\]
As before, we may assume $\mu_i = \mu_i'= 0$, and there is no $O^{\mu,\mu'}_{n-1}$ term.
The indices satisfy
\begin{equation} \label{F_der_ind_cnt}
\begin{aligned}
 m' + \gm' + s
 + \sum_{i=1}^{\gm'} \nu_i
 + \sum_{i=1}^s \nu_i' = m_0,
\quad
m'' + \sum_{i=1}^{\gm'} \eta_i + \sum_{i=1}^s \eta'_i = m_1,
\\
\tau''
+ \sum_{i=1}^{\gm'} \tau_i
+ \sum_{i=1}^s \tau_i' = t,
\quad
\gm''
+ \sum_{i=1}^{\gm'} \si_i
+ \sum_{i=1}^{s} \si_i' = \gm.
\end{aligned}
\end{equation}
We first show that
\begin{equation} \label{F_der_s=0}
\left( \prod^s Db_1 \right)
 \frac{\pa r_1}{\hat z_n^{\tau''} \pa \hat z_{n-1}^{m'+m''} \pa \hat z_j^{\gm'+\gm''} \pa \hat z_1^s} (0) \neq 0 \quad \implies \quad s = 0.
\end{equation}
Suppose $s > 0$. Then we need at least one $a_1$ derivative term to be non-zero. By \rl{Lem::z1_coef_vord},
\[
 \frac{\pa b_1}{\pa \hat z_n^{\tau_1''} \pa \hat z_{n-1}^{\nu_1'' + \eta_1''} \pa \hat z_{w}^{\si_1''}}(0) \neq 0
\quad \implies
\quad \frac{\tau_1''}{\la_n} + \frac{\nu_1''+\eta_1''+1}{\la_{n-1}} + \frac{\si_1''}{2} \geq 1.
\]
The weight condition (for $s>0$) gives
\[
   \frac{\pa r_1}{\hat z_n^{\tau''} \pa \hat z_{n-1}^{m'+m''} \pa \hat z_j^{\gm'+\gm''} \pa \hat z_1^s}(0) \neq 0 \quad \implies \quad
   \tau''+m'+m''+\gm'+\gm''+s \geq 3.
\]
Without loss of generality, we can assume the last condition holds with $\tau'' \geq 2$. Now,
\[
  \tau_1'' \leq t-\tau'' \leq t-2, \qquad \nu_1'' \leq m_0-s \leq m_0 -1,
  \qquad \eta_1'' \leq m_1,
  \qquad \si_1'' \leq \gm,
\]
Together with the assumption \re{t_m1_gm_ass}, this implies
\[
  \frac{\tau_1''}{\la_n} + \frac{\nu_1''+\eta_1''+1}{\la_{n-1}} + \frac{\si_1''}{2}
  \leq \frac{t-2}{\la_n} + \frac{m_0+m_1}{\la_{n-1}} + \frac{\gm}{2} < 1
\]
which is a contradiction. This proves \re{F_der_s=0}, and \re{F_der_ind_cnt} reduces to
\begin{equation}\label{F_der_ind_2}
\begin{aligned}
 m'
    &+ \gm'
 + \sum_{i=1}^{\gm'} \nu_i' = m_0,
\quad
 m'' + \sum_{i=1}^{\gm'} \eta'_i = m_1,
\\
&\tau''
+ \sum_{i=1}^{\gm'} \tau_i'= t,
\qquad
\gm''
+ \sum_{i=1}^{\gm'} \si_i' = \gm.
\end{aligned}
\end{equation}
Next, we show that
\begin{equation} \label{F_der_gm'=0}
 \left( \prod^{\gm'} Db_J \right)
 \frac{\pa r_1}{\hat z_n^{\tau''} \pa \hat z_{n-1}^{m'+m''} \pa \hat z_j^{\gm'+\gm''}}(0) \neq 0 \quad
 \implies \quad \gm' = 0.
\end{equation}
By \rl{Lem::O^j_all_vord}, for $j = 2, \dots, n-2$, we have
\[
\prod^{\gm'} Db_J (0)  \neq 0 \quad \implies \frac{\tau_i'}{\la_n} + \frac{\nu_i'+\eta'_i+1}{\la_{n-1}}
+ \frac{\si'_i}{2} > \yh, \quad
1 \leq i \leq \gm'.
\]
Summing over $\gm'>0$, we get
\[
  \frac{\sum_{i=1}^{\gm'} \tau_i'}{\la_n} + \frac{\sum_{i=1}^{\gm'} (\nu_i' +\eta_i')}{\la_{n-1}} + \frac{\gm'}{\la_{n-1}} + \frac{\sum_{i=1}^{\gm'} \si_i'}{2}
  > \frac{\gm'}{2}.
\]
The weight condition gives
\begin{equation} \label{F_exp_r1_der_nv}
  \frac{\pa r_1}{\hat z_n^{\tau''} \pa \hat z_{n-1}^{m'+m''} \pa \hat z_j^{\gm'+\gm''} }(0) \neq 0 \quad
  \implies
  \frac{\tau''}{\la_n} + \frac{m'+m''}{\la_{n-1}} +
  \frac{\gm'+\gm''}{2} \geq 1.
\end{equation}
Hence
\[
  \frac{\tau''+\sum_{i=1}^{\gm'} \tau_i'}{\la_n}
  + \frac{m'+\gm'+\sum_{i=1}^{\gm'} \nu_i'}{\la_{n-1}}
  + \frac{m'' + \sum_{i=1}^{\gm'} \eta_i'}{\la_{n-1}} + \frac{\gm''+ \sum_{i=1}^{\gm'} \si_i'}{2}
  + \frac{\gm'}{2} > 1+ \frac{\gm'}{2}.
\]
On the other hand, by \re{F_der_ind_2} and \re{t_m1_gm_ass}, the quantity on the left-hand above is bounded by
\[
  \frac{t}{\la_n} + \frac{m_0+m_1}{\la_{n-1}} + \frac{\gm}{2} + \frac{\gm'}{2} \leq 1 + \frac{\gm'}{2},
\]
which is a contradiction. This proves \re{F_der_gm'=0}.

In summary, we have shown that when evaluating at $0$, the only terms in the sum \re{F_der_expan} that survive have index
\[
  \gm' = s=0, \quad
  \tau'' = t, \quad m' =  m_0,
  \quad m'' = m_1, \quad \gm'' = \gm.
\]
This proves the identity \re{F_der=r1_der}.
\end{proof}
We can obtain a result of the above result with $L_i = \wti V_{n-1}$ replaced by a fixed vector field in $\Ts_{n-1}$. The proof is similar and we will leave the details to the reader.
\begin{lemma} \label{Lem::F_van_ord_mix}
Let
 \[
  F:= L_{1} \cdots L_{\all_0-1} \ov L_{1} \cdots \ov L_{\beta_0-1}
  \pa r_1([L_{\all_0}, \ov{ L_{\beta_0}}]),
  \]
where each $L_i$ is some fixed vector field in $\Ts_{n-1}$ of the form
\[
  L_i = c_{n-1} \wti V_{n-1}
  + c_n \wti V_n.
\]
Let $m_0 = \all_0 +\beta_0$.
Suppose $t, m_1, \gm$ satisfy
\begin{equation} \label{t_m1_gm_ass_general}
 \frac{t}{\la_n} + \frac{m_0+m_1}{\la_{n-1}} + \frac{\gm}{2} \leq 1.
\end{equation}
Then
\begin{equation} \label{F_der=r1_der_general}
  \frac{\pa F}{\pa \hat z_n^t \pa \hat z_{n-1}^{m_1} \pa \hat z_j^\gm}(0)
  = \sum_{\substack{p_1 + p_2 = \all_0 \\ q_1 + q_2 = \beta_0} }
  C_{p,q} \frac{\pa r_1}{\pa \hat z_n^{t} \pa \hat z_{n-1}^{m_1} \pa \hat z_j^\gm
  \pa z_n^{p_1}\pa \ov z_n^{q_1} \pa z_{n-1}^{p_2}  \pa \ov z_{n-1}^{q_2}}(0).
\end{equation}
In particular,
\[
  \frac{\pa F}{\pa \hat z_n^t \pa \hat z_{n-1}^{m_1} \pa \hat z_j^\gm}(0) \neq 0
   \quad \implies \frac{t}{\la_n} + \frac{m_0+m_1}{\la_{n-1}} + \frac{\gm}{2} \geq 1 \;  (\text{$> 1$ if $\gm >0$}).
\]
\end{lemma}

\begin{prop} \label{Prop::mix_ser}
Let $(\all_0,\beta_0,\all_1, \beta_1)$ be an $(\mf_{n-1}, \mf_n)$-minimal tuple, that is
\begin{equation} \label{all01_beta01_eqn}
    \frac{\all_0 + \beta_0}{\mf _{n-1}}
+ \frac{\all_1 + \beta_1}{\mf _n}
= 1, \quad \all_1 + \beta_1 >0.
\end{equation}
Set
\[
  \Ls \pa r_1(z) =  T_{1} \cdots T_{\all_1} \ov{T_{1}} \cdots \ov{T_{\beta_1}} L_{1} \cdots L_{\all_0-1} \ov L_{1} \cdots \ov L_{\beta_0-1} \pa r([L_{\all_0}, \ov{ L_{\beta_0}}]),
\]
where each $T_i$ is some fixed vector field $L^{[n]}$ in $\Ts_n$, and each $L_j$ is some fixed vector field $L^{[n-1]}$ in $\Ts_{n-1}$. Then
\[
   \Ls \pa r_1 (0)
   = \sum_{\substack{p_0+p_1 = \all_0 \\ q_0+q_1 = \beta_0}} C_{pq}
   \frac{\pa r_1}{\pa z_n^{\all_1+p_1} \pa \ov z_n^{\beta_1+q_1} \pa z_{n-1}^{p_0} \pa \ov z_{n-1}^{q_0}}(0).
\]
\end{prop}
\begin{proof}
For simplicity we will write $\mf_{i} = \mf_{i}(0)$ and $\cf_i= \cf_i(0)$. By \rp{Prop::rank=n-3_n-1_type}, $\mf_{n-1} = \cf_{n-1}$.
We note that since $\Ts_n$ is complex $1$-dimensional, for any fixed choice of $L^{[n-1]} \in \Ts_{n-1}$ and $r_{n-1}$, the vector field $L^{[n]}$ is fixed up to a non-zero factor $u(z)$. Hence, we may assume that $L^{[i]}$ have the form
\[
  L^{[n-1]} = c_{n-1} \wti V_{n-1} + c_n \wti V_n, \qquad
  L^{[n]} = u(z) L^{[n]}_\ast
\]
where $L^{[n]}_\ast$ is given by \rp{Prop::L^[n]}.

In view of \rl{Lem::wgt1_n-adm_bal_term}, there are two possibilities to consider. If $\all_0+\beta_0>0$, then we may take $\all_0, \beta_0 \geq 1$. In this case, we set
\[
 F_{n-1}:= L_{1} \cdots L_{\all_0-1} \ov L_{1} \cdots \ov L_{\beta_0-1} \pa r([L_{\all_0}, \ov{ L_{\beta_0}}]),
\]
where each $L_i$ is $L^{[n-1]}$.
If $\all_0 = \beta_0 = 0$, there is no $L_j$ in the list and the expression reduces to
\[
 \Ls \pa r_1(z) =  T_{1} \cdots T_{\all_1-1} \ov{T_{1}} \cdots \ov{T_{\beta_1-1}} \pa r([T_{\all_1}, \ov{ T_{\beta_1}}]), \qquad T_i = L^{[n]}.
\]
If $\all_0, \beta_0 \geq 1$, we can expand
\begin{equation} \label{mix_ser_sum}
\begin{aligned}
 \Ls \pa r_1 =
\sum
O^{[\mu,\mu',\mu'']}_{n}
\left( \prod^m D a_{n-1} \right)
\left( \prod^\gm D a_{[J]} \right)
\left( \prod^s D a_1 \right)
\frac{\pa F_{n-1}}{\pa \hat z_n^{t} \pa \hat z_{n-1}^{m} \pa \hat z_j^{\gm} \pa \hat z_1^{s}},
\end{aligned}
\end{equation}
with
\begin{equation} \label{a_n-1_der_expan}
  \prod^m D a_{n-1} =
 \frac{\pa a_{n-1}}{\pa \hat z_n^{\tau_1} \pa \hat z_{k_1}^{\mu_1} } \cdots \frac{\pa a_{n-1}}{\pa \hat z_n^{\tau_m} \pa \hat z_{k_m}^{\mu_m}},
\end{equation}
\begin{equation} \label{Oj_der_expan}
  \prod^\gm D a_{[J]} = \pp{a_{j_1}}{\hat z_n^{\tau_1'} \pa \hat z_{l_1}^{\mu_1'} } \cdots \pp{a_{j_\gm}}{\hat z_n^{\tau_\gm'} \pa \hat z_{l_\gm}^{\mu_\gm'}},
\end{equation}
and
\[
 \prod^s D a_1 =
 \frac{\pa a_1}{\pa \hat z_n^{\tau_1''} \pa \hat z_{p_1}^{\mu_1''} } \cdots \frac{\pa a_1}{\pa \hat z_n^{\tau_s''} \pa \hat z_{p_m}^{\mu_s''}}.
\]
Here
\[
  k_i,l_i,p_i \in \{ 1, \dots, n-1 \}.
\]
The indices satisfy
\begin{equation} \label{aof_der_index_cond}
  t + m + \gm + s + \sum_{i=1}^m (\tau_i + \mu_i)
  + \sum_{i=1}^\gm (\tau'_i + \mu'_i)
  + \sum_{i=1}^s (\tau''_i + \mu''_i)
  = \all_1 + \beta_1.
\end{equation}
We may assume all $\mu_i$, $\mu_i'$, $\mu_i''$, are zero, and no $O^{[\mu,\mu',\mu'']}_{n}$ term appears.

If $\all_0 = \beta_0 =0$, we can expand $ \Ls \pa r_1$ as in \re{mix_ser_sum}, with $r_1$ in place of $F_{n-1}$.

We first show that
\begin{equation} \label{F_Ln_der_s=0}
\left( \prod^s D a_1 \right)
\frac{\pa F_{n-1}}{\pa \hat z_n^{t} \pa \hat z_{n-1}^{m} \pa \hat z_j^{\gm} \pa \hat z_1^{s}} (0) \neq 0 \implies
s = 0.
\end{equation}
By \rp{Prop::Ln_coef_vord}.
\[
  \frac{\pa a_1}{\pa \hat z_n^{\tau} }(0) \neq 0 \quad \implies \quad \tau \geq \mf _n-1.
\]
Hence, in order for
\[
  \frac{\pa a_1}{\pa \hat z_n^{\tau_1''} }(0) \cdots \frac{\pa a_1}{\pa \hat z_n^{\tau_s''}}(0) \frac{\pa F_{n-1}}{\pa \hat z_n^{t} \pa \hat z_{n-1}^{m} \pa \hat z_j^{\gm} \pa z_1^{s}}(0) \neq 0,
\]
one must have
\[
  s + \sum_{l=1}^s \tau''_l \geq s + s(\mf _n -1) \geq \mf _n.
\]
In view of \re{all01_beta01_eqn}, this would imply $s=1$, $\all_1 + \beta_1 = \mf _n$ and $\all_0+ \beta_0 = 0$. At least two derivatives must fall onto $r_1$, since
\[
  \pa r_1 \left( \blb L^{[n]}_\ast, \ov{L^{[n]}_\ast} \brb \right)
= \sum_{1 \leq k,l \leq n} a_k \ov{a_l} \frac{\pa^2 r_1}{\pa z_k \pa \ov z_l}.
\]
By the normal form of $r_1$, there is no  quadratic term in $z_1$. Thus
\[
  \frac{\pa r_1}{\pa \hat z_n^{t} \pa \hat z_{n-1}^{m} \pa \hat z_j^{\gm} \pa z_1^{s}}(0) \neq 0, \; s = 1
  \implies t + m + \gm +s \geq 3.
\]
Hence
\[
  \all_1 + \beta_1 \geq t + m + \gm + s + \tau_1 \geq 3 + (\mf _n - 1) = \mf _n + 2,
\]
contradicting \re{all01_beta01_eqn}. This proves \re{F_Ln_der_s=0}.

Next, we show that
\begin{equation} \label{mix_ser_gm=0}
\left( \prod^m D a_{n-1} \right) \left( \prod^\gm D a_{[J]} \right)
\frac{\pa F_{n-1}}{\pa \hat z_n^{t} \pa \hat z_{n-1}^{m} \pa \hat z_j^{\gm}}(0) \neq 0 \implies
m= \gm = 0,
\end{equation}
where
\[
  \prod^m D a_{n-1} =
 \frac{\pa a_{n-1}}{\pa \hat z_n^{\tau_1} } \cdots \frac{\pa a_{n-1}}{\pa \hat z_n^{\tau_m}},
 \qquad
 \prod^\gm D a_{[J]} = \pp{a_{j_1}}{\hat z_n^{\tau_1'}} \cdots \pp{a_{j_\gm}}{\hat z_n^{\tau_\gm'}}.
\]
By \rp{Prop::Ln_coef_vord} non-vanishing of the above two produces imply respectively,
\begin{equation} \label{aof_der_nv_cond}
\frac{\tau_i}{\mf _n} > \frac{1}{\mf_{n-1}} - \frac{1}{\mf_n}, \; 1 \leq i \leq m
\quad \text{and}
\quad
\frac{\tau_i'}{\mf _n} > \frac{1}{2} - \frac{1}{\mf _n}, \; 1 \leq i \leq \gm.
\end{equation}
Moreover, by \rl{Lem::F_van_ord_mix} we have
\[
  \frac{\pa F_{n-1}}{\pa \hat z_n^{t} \pa \hat z_{n-1}^{m} \pa \hat z_j^{\gm}}(0) \neq 0 \implies
  \frac{t}{\mf _n} + \frac{m+\all_0+\beta_0}{\mf _{n-1}} + \frac{\gm}{2} \geq 1.
\]
Hence, non-vanishing of the product in  \re{mix_ser_gm=0} implies
\[
  \frac{t +  \sum_{i=1}^m \tau_i + \sum_{i=1}^\gm \tau_i'}{\mf_n}
 + \frac{m+ \all_0 + \beta_0}{\mf _{n-1}} + \frac{\gm}{2}
  > \frac{m}{\mf_{n-1}} - \frac{m}{\mf_n}
  + \frac{\gm}{2} - \frac{\gm}{\mf _n} + 1.
\]
On the other hand, since $t + \sum_{i=1}^\gm \tau_i' \leq \all_1 + \beta_1 - m - \gm$, the left-hand side above is bounded by
\[
  \frac{\all_1 + \beta_1 - m - \gm}{\mf _n} + \frac{m + \all_0 + \beta_0}{\mf _{n-1}} + \frac{\gm}{2}
  \leq \frac{m}{\mf_{n-1}} - \frac{m}{\mf_n}
  + \frac{\gm}{2} - \frac{\gm}{\mf _n} + 1,
\]
which is a contradiction. This proves \re{mix_ser_gm=0}.

Putting together the results, we have shown that at
$0$, the only surviving term in \re{mix_ser_sum} is when $t = \all_1 + \beta_1$.
By \rl{Lem::F_van_ord_mix},
\[
   \Ls \pa r_1 (0)
   = C_{\all_1,\beta_1} \frac{\pa F_{n-1}}{\pa z_n^{\all_1} \pa \ov z_n^{\beta_1}}(0)
   = C_{\all_1,\beta_1} \sum_{\substack{p_0+p_1 = \all_0 \\ q_0+q_1 = \beta_0}} C_{p,q}
   \frac{\pa r_1}{\pa z_n^{\all_1+p_1} \pa \ov z_n^{\beta_1+q_1} \pa z_{n-1}^{p_0} \pa \ov z_{n-1}^{q_0}}(0). \qedhere
\]
\end{proof}
\begin{cor}\label{Cor::minimal-list}
 There exists an $(\mf_{n-1},\mf_n)$-minimal tuple, $(\all_0, \beta_0, \all_1, \beta_1)$, satisfying the following:
If $\all_0, \beta_0 \geq 1$,  let $\Ls$ be the corresponding list:
\[
  \Ls \pa r_1(z) =  T_{1} \cdots T_{\all_1} \ov{T_{1}} \cdots \ov{T_{\beta_1}} L_{1} \cdots L_{\all_0-1} \ov L_{1} \cdots \ov L_{\beta_0-1} \pa r([L_{\all_0}, \ov{ L_{\beta_0}}]),
\]
where each $T_i$ is some fixed choice $L^{[n]} = u L_\ast^{[n]}$ in $\Ts_n$, and each $L_j$ is some fixed vector field $L^{[n-1]} = c_{n-1} \wti V_{n-1} + c_n \wti V_n $ in $\Ts_{n-1}$. Then
\[
  \Ls \pa r_1(0) = C \frac{\pa r_1}{z_n^{\all_1} \ov z_n^{\beta_1} z_{n-1}^{\all_0} \ov z_{n-1}^{\beta_0} } (0) \neq 0.
\]
If $\all_0 = \beta_0 = 0$, the list
\[
  \Ls \pa r_1(z) =  T_{1} \cdots T_{\all_1-1} \ov{T_{1}} \cdots \ov{T_{\beta_1-1}} \pa r([T_{\all_1}, \ov{T_{\beta_1}}]), \quad T_i = u L^{[n]}_\ast
\]
satisfies
\[
    \Ls \pa r_1(0) = C' \frac{\pa r_1}{z_n^{\all_1} \ov z_n^{\beta_1}} (0) \neq 0.
\]
\end{cor}
\begin{proof}
Assume now that $r_1$ takes the normal form \re{rank_n-3_r1_nf}.
We consider two cases.
\par\smallskip\noindent \textit{Case 1}: $\mf_{n-1} < \mf_n$.
 By \rl{Lem::wgt1_n-adm_bal_term}, there exists a balanced monomial of the form
\[
 c_{ab} |z_{n-1}|^{2a} |z_{n}|^{2b}, \quad
 \frac{2a}{\mf_{n-1}} + \frac{2b}{\mf_n} = 1, \quad b \geq 1.
\]
We set
\[
  \all_0 = \beta_0 = a, \qquad \all_1 = \beta_1 = b.
\]
By the previous proposition,
\[
  \Ls \pa r_1(0) = \sum_{\substack{p_0+p_1 = a \\ q_0+q_1 = a}}
  \frac{\pa r_1}{\pa z_n^b \pa \ov z_n^b \pa z_n^{p_1} \pa \ov z_n^{q_1} \pa z_{n-1}^{p_0} \pa \ov z_{n-1}^{q_0}}(0).
\]
Now, since $\mf_{n-1} < \mf_n$,
\[
  \frac{p_0+q_0}{\mf_{n-1}}
  + \frac{2b+p_1+q_1}{\mf_n}
  <  \frac{2a}{\mf_{n-1}} + \frac{2b}{\mf_n} = 1, \quad \text{if $p_1 +q_1 >0$ }
\]
It follows that the only surviving term in the sum is when $p_1 = q_1 = 0$ and $p_0 = q_0 = a$:
\[
   \Ls \pa r_1(0) = \frac{\pa^{2a + 2b} r_1}{\pa z_n^{a} \pa \ov z_n^a \pa z_{n-1}^b \pa \ov z_{n-1}^{b}} \neq 0.
\]
\par\smallskip\noindent \textit{Case 2}: $\mf_{n-1} = \mf_n$.
 In view of \rl{Lem::n-adm_tuple}, we can choose, among all monomials of weight $1$, one with the largest total power in $z_n, \ov z_n$. Denote it as
\begin{equation} \label{index_rename}
 P(z) = z_{n-1}^{\all_0} \ov z_{n-1}^{\beta_0}
 z_n^{\all_1} \ov z_n^{\beta_1}, \quad
 |P|_{\La} = 1, \quad \all_1 + \beta_1 >0.
\end{equation}
From the previous proposition,
\[
   \Ls \pa r_1 (0)
   = \sum_{\substack{p_0+p_1 = \all_0 \\ q_0+q_1 = \all_1}}  \frac{\pa r_1}{\pa z_n^{\all_1+p_1} \pa \ov z_n^{\beta_1+q_1} \pa z_{n-1}^{p_0} \pa \ov z_{n-1}^{q_0}}(0).
\]
 By our choice of $(\all_0, \beta_0, \all_1, \beta_1)$, the only surviving term in the sum is $p_0 = \all_0$, $q_0 = \all_1$:
\[
 \Ls \pa r_1 (0) = \frac{\pa r_1}{\pa z_n^{\all_1} \pa \ov z_n^{\beta_1} \pa z_{n-1}^{\all_0} \pa \ov z_{n-1}^{\beta_0}}(0) \neq 0. \qedhere
\]
\end{proof}
\begin{prop}
 Let $M \subset \C^n$ be a $C^\infty$-smooth hypersurface near $0$, with locally defining function $r_1$. Suppose $M$ is pseudoconvex near $0$, and that the rank of the Levi form $\Lc r_1$ at $0$ is $n-3$. Then $\cf_{n}(0)$ is a well-defined (rational) number independent of the choice of the boundary system, and $\cf_{n}(0) = \mf_{n}(0)$.
\end{prop}
\begin{proof}
For simplicity we will write $\mf_{i} = \mf_{i}(0)$ and $\cf_i= \cf_i(0)$. By \rc{Cor::minimal-list}, there exists an $(\mf_{n-1},\mf_n)$-minimal tuple $(\all_0,\beta_0,\all_1,\beta_1)$
such that the corresponding list $\Ls$ satisfies
\[
   \Ls \pa r_1(0) = \frac{\pa r_1}{z_n^{\all_1} \ov z_n^{\beta_1} z_{n-1}^{\all_0} \ov z_{n-1}^{\beta_0}} (0) \neq 0.
\]
By \rp{Prop::rank=n-3_n-1_type}, $\cf_{n-1} = \mf_{n-1}$. Hence
\[
  \frac{2a}{\cf_{n-1}} + \frac{2b}{\mf_{n}} = 1, \quad b \geq 1.
\]
By definition of the $n$-th commutator type, $\cf_n \leq \mf_n$.
For the other direction $\cf_n \geq \mf_n$, one can use the the general result proved in Catlin~\cite[Proposition~3.6]{Catlin84}. However, in our case the following simple argument suffices. Any vector field $L \in \Ts_n$ can be written as $uL^{[n]}_\ast$, for $u(z) \neq 0$. Hence by \rp{Prop::Ln_coef_vord}, the coefficient of $\pp{}{w_l}$ in $L$ is in $ \Msc \left( \frac{1}{\mf _l}- \frac{1}{\mf _n} \right)$. Suppose $\cf_n < \mf_n$. Then there is an $(\mf_{n-1},\mf_n)$-minimal tuple with corresponding list $\Ls$ of the form
\[
\Ls = \left\{
\underbrace{L,\ldots,L, \ov L, \dots, \ov L}_{l_n},
\underbrace{L^{[n-1]},\ldots,L^{[n-1]}, \ov {L^{[n-1]}}, \dots, \ov{L^{[n-1]}} }_{l_{n-1}}
\right\}
\]
such that $\Ls \pa r_1 (0) \neq 0$, and a rational number $c'$ with
\[
  \frac{l_{n-1}}{\cf_{n-1}} + \frac{l_n}{c'} = \frac{l_{n-1}}{\mf_{n-1}} + \frac{l_n}{c'} = 1,
  \quad \text{and} \quad
  c' < \mf_n.
\]
Then
\[
  \frac{l_{n-1}}{\mf_{n-1}}
  + \frac{l_n}{\mf_n} < 1.
\]
By the proof of \rp{Prop::mix_ser}, we see that $\Ls \pa r_1(0) = 0$, which is a contradiction. Hence no such $c'$ exists and $\cf_n = \mf_n$.
\end{proof}
\Needspace{10\baselineskip}
\section{The case for infinite multitype}
\begin{prop}
 Let $M \subset \C^n$ be a $C^\infty$-smooth pseudoconvex hypersurface near $0$, with locally defining function $r_1$. Assume that the rank of the Levi form $\Lc r_1$ at $0$ is $n-2$. Then $\cf_n(0) = \infty$ if and only if $\mf_n(0) = \infty$.
\end{prop}
\begin{proof}
This follows from (see \rp{prop:corank-one}, cf.~\re{tiVn_list_reduc_der})
\[
  \Ls_{\all,\beta} \pa r_1 (0) = C \frac{\pa^{\all+\beta} r_1}{\pa z_n^{\all} \ov z_n^\beta}(0) = 0.
\]
for any list $\Ls_{\all,\beta}$ with $\mf_n$-minimal tuple.
\end{proof}
\begin{prop}
 Let $M \subset \C^n$ be a $C^\infty$-smooth pseudoconvex hypersurface near $0$, with locally defining function $r_1$. Assume that the rank of the Levi form $\Lc r_1$ at $0$ is $n-3$. Then for $i=n-1,n$, $\cf_i(0) = \infty$ if and only if $\mf_i(0) = \infty$.
\end{prop}
\begin{proof}
We first show that $\mf_{n-1} = \infty$ if and only if $\cf_{n-1} = \infty$.
Fix a vector $L_\ast$ in $\Ts^{n-1}$ and define the $(n-1)$-admissible list $\Ls_{p,q} \pa r_1$ using $L_\ast$ and $\ov{L_\ast}$.
By \rp{Prop::r_n-1_mix},
\[
  \Ls_{p,q} \pa r_1 (0)
  = \sum_{\substack{p_1 + p_2= p \\ q_1 + q_2= q}} C_{p,q} \frac{\pa^{p+q} r_1}{\pa z_{n-1}^{p_1} \pa \ov z_{n-1}^{q_1} \pa z_n^{p_2} \pa \ov z_n^{q_2} }(0).
\]
If $\mf_{n-1} = \infty$. The right-hand side vanishes identically and $\Ls_{p,q} \pa r_1 (0) = 0$. Since this holds for any such list, we have $\cf_{n-1} = \infty$.

Conversely, suppose $\cf_{n-1} = \infty$. Seeking contradiction, suppose $\mf_{n-1} < \infty$. Then after a holomorphic change of coordinates, there exists a weight $1$ monomial in $r_1$ in $z_{n-1}$ and $\ov z_{n-1}$ only, that is
\[
  c_{a b} z_{n-1}^a \ov z_{n-1}^b, \quad a + b = \mf_{n-1}.
\]
For $L_\ast^{[n-1]} = \wti V_{n-1}$, Define the $(n-1)$-admissible list $\Ls_{\all,\beta} \pa r_1$ using $L^{[n-1]}_\ast$ and $\ov{L^{[n-1]}_\ast}$. By \re{tiV_n-1_list_reduc_der}
\[
 \frac{\pa^{\all+\beta} r_1}{\pa z_{n-1}^{\all} \pa \ov z_{n-1}^{\beta}}(0) =  \Ls_{\all,\beta} \pa r_1 (0).
\]
Now, the right-hand-side vanishes for any $\all,\beta$, so $\pa z_{n-1}^\all \pa \ov z_{n-1}^\beta (0) = 0$, contradicting with the existence of a weight $1$ monomial. Thus $\mf_{n-1} = \infty$.

Next, assume that $\mf_{n-1} = \cf_{n-1} < \infty$. We show that $\mf_n = \infty$ if and only if $\cf_n = \infty$. Suppose first that $\mf_n = \infty$. By \rp{Prop::mix_ser}, for any $n$-admissible list
\[
  \Ls \pa r_1(z) =  T_{1} \cdots T_{\all_1} \ov{T_{1}} \cdots \ov{T_{\beta_1}} L_{1} \cdots L_{\all_0-1} \ov L_{1} \cdots \ov L_{\beta_0-1} \pa r([L_{\all_0}, \ov{ L_{\beta_0}}]),
\]
where each $T_i$ is some fixed choice $L^{[n]}$ in $\Ts_n$, and each $L_j$ is some fixed vector field $L^{[n-1]}$ in $\Ts_{n-1}$, we have
\[
  \Ls \pa r_1 (0)
   = \sum_{\substack{p_0+p_1 = \all_0 \\ q_0+q_1 = \beta_0}}  \frac{\pa r_1}{\pa z_n^{\all_1+p_1} \pa \ov z_n^{\beta_1+q_1} \pa z_{n-1}^{p_0} \pa \ov z_{n-1}^{q_0}}(0) = 0.
\]
Hence $\cf_n = \infty$. Conversely, suppose $\cf_n = \infty$. Fix a rational number $\la_n$ so that $(\mf_{n-1}, \la_n)$ is an admissible weight. Take any tuple $(\all_0,\beta_0,\all_1,\beta_1)$ with
\begin{equation} \label{m_la_wgt<1}
 \frac{\all_0 + \beta_0}{\mf_{n-1}}
  + \frac{\all_1 + \beta_1}{\la_n} < 1.
\end{equation}
We have
\begin{equation} \label{n-adm-list_sum_of_der}
 0 = \Ls \pa r_1 (0)
 = \sum_{\substack{p_0+p_1 = \all_0 \\ q_0+q_1 = \beta_0}}  \frac{\pa r_1}{\pa z_n^{\all_1+p_1} \pa \ov z_n^{\beta_1+q_1} \pa z_{n-1}^{p_0} \pa \ov z_{n-1}^{q_0}}(0).
\end{equation}
There are two cases. If $\mf_{n-1} < \mf_n$, then the only non-vanishing term in the sum is when $p_0 = \all_0$ and $q_0 = \beta_0$, so
\[
  \frac{\pa r_1}{\pa z_n^{\all_1} \pa \ov z_n^{\beta_1} \pa z_{n-1}^{\all_0} \pa \ov z_{n-1}^{\beta_0}}(0) = 0.
\]
Since this holds for an arbitrary tuple satisfying \re{m_la_wgt<1}, $(\mf_{n-1},\la_n)$ is a distinguished weight. As $\la_n$ can be arbitrarily large, this shows that $\mf_n = \infty$.

If $\mf_{n-1} = \mf_n$, then $\mf_n < \infty$. By \rl{Lem::n-adm_tuple}, there exists at least one monomial of $\Mf_0$ weight $1$ involving both $z_{n-1}$ (or $\ov z_{n-1}$) and $z_n$ (or $\ov z_n$) variables. We choose among all such monomials the one with the highest total powers in $z_n$ and $\ov z_n$:
\[
  c z_{n-1}^{a_0} z_{n-1}^{b_0} z_n^{a_1} \ov z_n^{b_1},\quad c \neq 0.
\]
Setting $(\all_0, \beta_0, \all_1, \beta_1) = (a_0, b_0, a_1, b_1)$. Then \re{n-adm-list_sum_of_der} reduces to
\[
  0 = \Ls \pa r_1 (0) = \frac{\pa r_1}{\pa z_n^{a_1} \pa \ov z_n^{b_1} \pa z_{n-1}^{a_0} \pa \ov z_{n-1}^{b_0}}(0),
\]
which is a contradiction. Hence $\mf_n = \infty$.
\end{proof}

\Needspace{10\baselineskip}
\section{An example}\label{sec:example}
Let
\[
  r(z) = 2 \RE z_1 + |z_2|^2 + |z_3^3 + z_4^{18} + \ve z_3 z_4^{13} |^2 + |z_3 z_4^{12} + \eta z_2 z_4|^2 + |z_4^{19} + \thh z_2 z_4|^2.
\]
The domain is pseudoconvex of multitype $\Mf(0) = (1,2,6,36)$.

We can rewrite $r$ in the normal form
\[
  r(z) = 2 \RE z_1 + |z_2|^2 + Q(\hat z_3, \hat z_4) + R_{\La>1}(z, \ov z),
\]
where $Q$ includes exactly the terms of weight $1$ and involving only the weak variables.
\begin{equation}\label{eq:example-Q}
Q(\hat z_3, \hat z_4)
=
|z_3|^6
+
|z_4|^{36}
+
2 \RE \!\left(
z_3^3\overline{z}_4^{\,18}
\right)
+ |z_3|^2|z_4|^{24}.
\end{equation}
\[
R=R_{37/36}+R_{19/18},
\]
where
\[
\begin{aligned}
R_{37/36}
={}&
2\operatorname{Re}\!\left(
\varepsilon z_3\overline{z}_3^{\,3}z_4^{13}
\right)
+
2\operatorname{Re}\!\left(
\varepsilon z_3z_4^{13}\overline{z}_4^{\,18}
\right) +
2\operatorname{Re}\!\left(
\eta z_2\overline{z}_3 z_4\overline{z}_4^{\,12}
\right),
\end{aligned}
\]
and
\[
\begin{aligned}
R_{19/18}
={}&
|\varepsilon|^2|z_3|^2|z_4|^{26}
+
\bigl(|\eta|^2+|\theta|^2\bigr)
|z_2|^2|z_4|^2
\\
&+
|z_4|^{38}
+
2\operatorname{Re}\!\left(
\theta z_2z_4\overline{z}_4^{\,19}
\right).
\end{aligned}
\]
Note that the presence of the balanced, weight $1$ monomials $|z_3|^2 |z_4|^{24}$ and $|z_4|^{36}$ is guaranteed by \re{eq:example-Q} (cf.~\rl{Lem::wgt1_n-adm_bal_term}).

Because the complex Hessian has no $z_1$ terms, the Levi form is
\[
  \Ls_r (V_i, \ov V_j) = r_{z_i \ov z_j}.
\]
Define the block diagonizer
\[
  U_0 = \begin{pmatrix}
      1 & 0 & 0
      \\
      - \ell_3 s^{-1} & 1 & 0
      \\
      - \ell_4 s^{-1} & 0 & 1
  \end{pmatrix}
\]
where
\begin{equation} \label{l3l4}
 s = 1 + \left( |\eta|^2 + |\thh|^2 \right) |z_4|^2,
 \quad
 \ell_3 = \ov \eta z_4^{12} \ov z_4,
\end{equation}
and
\begin{equation}\label{eq:ell4}
  \ell_4 = 12 \ov \eta z_3 z_4^{11} \ov z_4
  + 19 \ov \thh z_4^{18} \ov{z_4} + \left( |\eta|^2 + |\thh|^2 \right) z_2 \ov{z_4}.
\end{equation}
It satisfies
\[
  U_0 A U_0^\ast = D_0 =
  \begin{pmatrix}
      s & 0 & 0
      \\
    0 & d_{33} & d_{34}
    \\
    0 & \ov{d_{34}} & d_{44}
  \end{pmatrix}
\]
Fix $\ka = \ka(z_4, \ov z_4)$
and define
\[
  R_\ka = \begin{pmatrix}
      1 & 0 & 0
      \\
      0 & 1 & 0
      \\
      0 & \ka & 1
  \end{pmatrix}.
\]
Set $U_\ka = R_\ka U_0$. Then
\[
  U_\ka =
  \renewcommand{\arraystretch}{1.7}
  \begin{pmatrix}
      1 & 0 & 0
      \\
      - \ell_3/s & 1 & 0
      \\[1pt]
      \displaystyle - \frac{\ell_4 + \ka \ell_3}{s} & \ka & 1
  \end{pmatrix}
=   \begin{pmatrix}
    U_2^2 & U_2^3 & U_2^4
      \\
    U_3^2 & U_3^3 & U_3^4
      \\[1pt]
    U_4^2 & U_4^3 & U_4^4
  \end{pmatrix}.
\]
As in the proof, we will write
\[
  U_i^j = O_i^j \quad \text{for $i \neq j$}, \qquad \text{and} \qquad
  U_i^i = 1 + O_i.
\]
We have $U_\ka A U^\ast_\ka = R_\ka D_0 R^\ast_\ka = D$, where
\[
  D = \begin{pmatrix}
      s & 0 & 0 \\
      0 & \ast & \ast \\
      0 & \ast & \ast
  \end{pmatrix}
\]
Take $\ka = z_4$, so $\nu_0(\ka) = 1$. Also, $\nu_0(\ell_3) =13$. Since
\[
  O^2_3 = - \frac{\ell_3}{s}, \quad
  O^2_4 = - \frac{\ell_4 + \ka \ell_3}{s}, \quad O^3_4 = \ka,
\]
According to \rp{Prop::L^[n]}, we set the normalized section of with coefficient $1$ in $\Ts^{1,0}_4$ to be
\begin{equation}\label{eq:example-combination}
  L^{[4]}_\ast = \wti V_4 + c_3 \wti V_3,
\end{equation}
where $c_3$ is determined by
\[
  L^{[4]}_\ast r_3 = 0.
\]
Since $\wti V_3 r_3 \neq 0$, we have near $0$
\begin{equation} \label{c3_as_quot}
  c_3(z) = - \frac{\wti V_4 r_3}{\wti V_3 r_3}.
\end{equation}
Using $\wti V = U V$, we obtain
\begin{equation}\label{eq:example-frame}
 \wti V_2 = V_2, \quad \wti V_3 = V_3 - a V_2, \quad \wti V_4 = V_4 + \ka V_3 - (b+\ka a) V_2, \quad a = \frac{\ell_3}{s}, \quad b = \frac{\ell_4}{s}.
\end{equation}
Let $\wti V_{4,0} = V_4 - b V_2$. Then
\[
  \wti V_4 = \wti V_{4,0} + \ka \wti V_3.
\]
Substituting the identities into \re{c3_as_quot}, we get
\[
  c_3(z) = - \frac{\wti V_{4,0} r_3 + \ka \wti V_3 r_3}{\wti V_3 r_3}
  = -\ka - \frac{\wti V_{4,0} r_3}{\wti V_3 r_3}.
\]
Set
\begin{equation} \label{exmp_gm0}
   \gm_0 (z) = - \frac{\wti V_{4,0} r_3}{\wti V_3 r_3} = - \frac{1}{\wti V_3 r_3} (V_4 r_3 - \frac{\ell_4}{s} V_2 r_3).
\end{equation}

Then we can write
\[
  c_3 (z) = \gm_0(z) - \ka .
\]
By \rp{Prop::L^[n]}, $L_\ast^{[4]}$ can be written as
\[
 L^{[4]}_\ast = \sum_{l=1}^4 a_l \pp{}{z_l},
\]
where
\begin{equation}\label{exmp_a1}
\begin{gathered}
a_1  = -a_4 (z) \pp{r_1}{z_4} - a_3 (z) \pp{r_1}{z_3} - a_2(z) \left( \pp{r_1}{z_2} \right)\left( \pp{r_1}{z_1} \right)^{-1}, \quad a_4 = 1 + O(z);
\\
a_2 = c_3(z) O^2_3 + O^2_4,
\quad a_3 (z)= \left[ - (1+O(z)) \pp{r_3}{z_4} - W^\ve(r_3) \right] \left( \pp{r_3}{z_3} \right)^{-1};
\\
W^\ve(z) = \blb c_3(z) O^2_3 + O^2_4 \brb V_2.
\end{gathered}
\end{equation}
The last line is from \re{eq:example-combination} and \re{eq:example-frame}.
We have
\begin{align*}
 c_3(z) O^2_3 + O^2_4 (z)
&= (\gm_0 - \ka) \left( -\frac{\ell_3}{s} \right) - \frac{\ell_4 + \ka \ell_3}{s}
\\ &= - \frac{\gm_0 \ell_3}{s} + \frac{\ka \ell_3}{s} - \frac{\ell_4}{s} - \frac{\ka \ell_3}{s}
= - \frac{\gm_0 \ell_3 + \ell_4}{s}.
\end{align*}
We note the remarkable cancellation of the $\ka \ell_3 \sim \ka z_4^{12} \ov z_4$ term.

We now compute the order of vanishing for the coefficients $a_l$. By \re{l3l4}, \re{eq:ell4} and \re{exmp_gm0},
\[
  \nu_\La (l_3) = \frac{13}{36}, \quad
  \nu_\La (l_4) = \yh, \quad
  \nu_\La (\gm_0) \geq \frac{1}{6} - \frac{1}{36} = \frac{5}{36}.
\]
Hence
\[
  \nu_\La (a_2) \geq \yh, \quad \nu_\La (a_3) = \nu_\La \left(  \pp{r_3}{z_4} \right) \geq \frac{5}{36}.
\]
In fact, \rp{Prop::r_n-1_zn_der_vord} gives the stronger estimate
\[
  \left(  \pp{r_3}{z_4} \right) > \frac{1}{\mf _3} - \frac{1}{\mf _4} = \frac{5}{36}.
\]
Indeed, by \rp{Prop::r_n-1}, we can write
\[
  r_3 = 2 \RE \left[ \frac{\pa^5 Q}{ \pa z_3^{2} \pa \ov z_3^3 }\right] +
  R_{\La > \frac{1}{6} }
= c_0 \RE z_3 +   R_{\La > \frac{1}{6}},
\]
from which the estimate follows. Hence
\[
  a_3 \in \Msc^+ \left( \frac{5}{36}; \La  \right).
\]
From \re{exmp_a1} we obtain the estimates for $a_1$:
\[
  a_1 \in \Msc \left( \frac{35}{36}; \La  \right).
\]
This completes the verification of \rp{Prop::Ln_coef_vord} for this example.
\par\Needspace{12\baselineskip}\smallskip\noindent
By \rp{Prop::mix_ser} and \rc{Cor::minimal-list}, we get
\begin{samepage}
\begin{prop}
 Let $\Ls$ be given by
\[
  \Ls_{\all,\beta} \pa r_1(z) =  T_{1} \cdots T_{\all_1} \ov{T_{1}} \cdots \ov{T_{\beta_1}} L_{1} \cdots L_{\all_0-1} \ov L_{1} \cdots \ov L_{\beta_0-1} \pa r([L_{\all_0}, \ov{ L_{\beta_0}}]),
\]
where each $T_i$ is some vector field $L^{[4]}$ in $\Ts_n$, and each $L_j$ is some vector field $L^{[3]}$ in $\Ts_{3}$. Then
\begin{enumerate}[(i)]
\item
There exists a $4$-admissible tuple $(\ti \all_1, \ti \beta_1, \ti \all_0,  \ti \beta_0)$ such that $\Ls_{\ti \all, \ti \beta} \pa r_1(0) \neq 0$.
\item
For any $\all,\beta$ with
\[
  \frac{l_3}{\mf_3} + \frac{l_4}{\mf_4} < 1, \quad l_i = \all_i + \beta_i
\]
we have $\Ls_{\all,\beta} \pa r_1(0) = 0$.
\end{enumerate}

\end{prop}
\end{samepage}

\begin{ack}
The author thanks Wanke Yin and Dmitri Zaitsev for many helpful
discussions. Special thanks go to John (Nick) Treuer for his
careful reading of the manuscript and his many valuable suggestions
for improving the paper.
\end{ack}

\begin{aistatement}
The author developed the main ideas and the overall strategy of
this paper independently of AI assistance. ChatGPT (models from
the GPT-5 and GPT-6 families) was used to assist in deriving some
of the results in Section~\ref{sec:normalization} concerning the normalization of the
defining function, the example in Section~\ref{sec:example}, as well as in proofreading the manuscript,
preparing the introduction, and identifying relevant references.
ChatGPT also suggested the technique used to normalize $r_{n-1}$.
The underlying normalization method is due to Basyrov, Nicoara
and Zaitsev~\cite[Theorem~1.3]{BNZ18}.
\end{aistatement}
\clearpage

\bibliographystyle{amsplain}
\bibliography{Catlin_Multitype}

\end{document}